\documentclass[10pt]{amsart}
\usepackage[utf8]{inputenc}
\usepackage[T1]{fontenc}\usepackage{ae}
\usepackage[english]{babel}
\usepackage{mathrsfs}
\usepackage{graphicx}
\usepackage{array}
\usepackage{xcolor}
\usepackage{amsmath,amssymb,amsthm}
\usepackage{enumitem}

\theoremstyle{plain}
\newtheorem{theorem}{Theorem}[section]
\newtheorem{proposition}[theorem]{Proposition}
\newtheorem{lemma}[theorem]{Lemma}
\newtheorem{corollary}[theorem]{Corollary}
\newtheorem{rigidityproblem}[theorem]{Problem}
\theoremstyle{definition}
\newtheorem{definition}[theorem]{Definition}
\newtheorem{remark}[theorem]{Remark}
\newtheorem{question}{Question}

\numberwithin{equation}{section}
\newcommand{\R}{\mathbb R}
\newcommand{\C}{\mathbb C}
\newcommand{\Id}{\mathrm{Id}}
\newcommand{\II}{\mathrm{I\!I}}
\newcommand{\ip}[2]{\left\langle #1,#2\right\rangle}
\newcommand{\step}[2]{\smallskip\noindent\textit{Step #1. #2}}

\usepackage[hidelinks]{hyperref}
\usepackage[a4paper,hmargin=1.5in,vmargin=1in]{geometry}
\allowdisplaybreaks[1]

\title[A spectral criterion for local rigidity of nonconvex spheres]{\texorpdfstring{A Spectral Criterion for the Local Rigidity\\ of Nonconvex Spheres of Revolution\\ and Euler's Rigidity Problem}{A Spectral Criterion for the Local Rigidity of Nonconvex Spheres of Revolution and Euler's Rigidity Problem}}
\author{Hil\'ario Alencar}
\address{Instituto de Matem\'atica, Universidade Federal de Alagoas, 57072-900, Macei\'o, AL, Brazil}
\email{hilario@mat.ufal.br}
\author{Harold Rosenberg}
\address{13 rue du Faubourg Montmartre, 75009 Paris, France}
\email{rosenbergharold@gmail.com}
\author{Greg\'orio Silva Neto}
\address{Instituto de Matem\'atica, Universidade Federal de Alagoas, 57072-900, Macei\'o, AL, Brazil}
\email{gregorio@im.ufal.br}
\date{\today}

\begin{document}

\begin{abstract}
We study which nonconvex spheres in $\R^3$ are locally rigid. We prove a spectral criterion for smooth spheres of revolution whose open meridian is a graph over the axis and whose Gauss curvature is positive at the poles: if the distance from zero to the spectrum of the mode operators grows at least linearly in the angular frequency, then the sphere is locally unique, up to rigid motions, among isometric immersions close to it in the $C^{1,1}$ topology. In particular, it admits no nontrivial flex continuous in $C^2$. We apply the criterion to an explicit family of real-analytic nonconvex spheres, with a spectral parameter $\eta$ and two geometric parameters, with or without equatorial symmetry, whose mode operators are P\"oschl--Teller operators. In the nonconvex range the linear gap holds exactly when $\sqrt\eta\in(1,\sqrt3)$ is a quotient of two odd integers, which gives a countable dense set of parameters for which the spheres are locally rigid. For another countable dense set of parameters, namely rational $\eta$ with $\sqrt\eta$ irrational, the spheres of the same family have infinitely many independent infinitesimal bendings modulo rigid motions.
\end{abstract}
\maketitle

\section{Introduction}\label{A1-sec:intro}

In a fragment published posthumously in 1862, Euler wrote three equations expressing that two surfaces have the same line element \cite[\S97, p.~494]{Euler}. In the ensuing remark he wrote \emph{Statim enim atque figura solida undique est clausa, nullam amplius mutationem patitur} \cite[\S97, p.~495]{Euler}, that is, as soon as a solid figure is closed on all sides, it admits no further change. Euler appealed to the regular solids and contrasted the complete sphere with a hemisphere \cite[\S97, pp.~495--496]{Euler}. Maxwell's report of Jellett's theorem on inextensible closed oval surfaces provides another antecedent \cite[Note, pp.~452--453]{Maxwell}.

Let $\Sigma$ be a closed connected oriented surface and let $x\colon\Sigma\to\R^3$ be an immersion of class $C^2$ with induced metric $g=\ip{dx}{dx}$.
\begin{definition}[Flex]\label{A1-def:flex}
A flex of $x$ is a family of $C^2$ immersions $x_t\colon\Sigma\to\R^3$, with $t$ in an interval containing $0$, such that $x_0=x$, the map $t\mapsto x_t$ is continuous in the $C^2$ topology, and every $x_t$ induces $g$. It is trivial if $x_t=A_t\circ x$ for rigid motions $A_t$ of $\R^3$.
\end{definition}
A modern formulation of the rigidity question associated with Euler is the following \cite[Problem~50, p.~680]{Yau1982}, \cite[Problem~1.1, p.~5]{Ghomi}.
\begin{rigidityproblem}[Euler's rigidity problem]\label{A1-conj:euler}
Can a closed surface of class $C^2$ in $\R^3$ admit a nontrivial flex?
\end{rigidityproblem}
A recent preprint of Hu \cite{Hu2026} announces a $C^\infty$ embedded sphere with a smooth periodic family of isometric embeddings that are not all congruent, which would answer Problem~\ref{A1-conj:euler} affirmatively. We are not aware of an independent verification of this claim. Section~\ref{A1-sec:related} compares it with the results below.

If a flex $x_t$ is differentiable in $t$, then differentiating $\ip{dx_t}{dx_t}=g$ at $t=0$ shows that its velocity $\mathcal Z=\partial_tx_t|_{t=0}$ satisfies $\ip{dx}{d\mathcal Z}=0$, and the velocity of a trivial flex has the form $\mathsf v\times x+\mathsf d$ with constant vectors $\mathsf v$ and $\mathsf d$. This leads to the following linearized notion.

\begin{definition}\label{A1-def:bending}
An infinitesimal bending of class $C^2$ of $x$ is a vector field $\mathcal Z\colon\Sigma\to\R^3$ of class $C^2$ such that $\ip{dx}{d\mathcal Z}=0$, that is,
\[
 \ip{\partial_ix}{\partial_j\mathcal Z}+\ip{\partial_jx}{\partial_i\mathcal Z}=0
\]
in every chart. It is called trivial if $\mathcal Z=\mathsf v\times x+\mathsf d$ with constant vectors $\mathsf v,\mathsf d\in\R^3$. The immersion $x$ is said to be infinitesimally rigid if all its infinitesimal bendings of class $C^2$ are trivial.
\end{definition}

Closed surfaces of positive Gauss curvature are rigid: infinitesimal rigidity was proved by Liebmann \cite[\S4]{Liebmann1900}, \cite[\S4, p.~517]{Liebmann1901} and by Blaschke \cite{Blaschke1912}, and rigidity follows from the theorems of Cohn-Vossen, Herglotz and Pogorelov \cite{CohnVossen1927,Herglotz1943,Pogorelov1951}, \cite[Chapter~III, \S6, p.~167]{Pogorelov}. Therefore, any counterexample of class $C^2$ must have points where $K\leq0$.

The regularity class matters in this question. Some closed polyhedra are flexible \cite[p.~337]{Connelly}, although almost all simply connected closed polyhedral surfaces are rigid \cite[Theorem~6.1, p.~237]{Gluck1975}, and certain nonconvex ones are rigid either within a suitable class of polyhedra \cite[Figure~18, p.~158]{Stoker1968} or under small deformations \cite[Theorem~1, p.~482]{RodriguezRosenberg2000}. A flex is constrained in both settings: it preserves the enclosed volume of a closed polyhedral surface \cite{ConnellySabitovWalz1997} and the total mean curvature of a smooth closed surface \cite{AlmgrenRivin1998}. By the Nash--Kuiper theorem, due to Nash in codimension at least two \cite[Theorem~3, p.~395]{Nash} and to Kuiper in codimension one \cite[p.~545]{Kuiper} (see also \cite[Theorem~1.1, p.~194]{Bleecker1997}), a sphere can be deformed continuously through isometric embeddings of class $C^1$, and flexibility persists in the H\"older classes $C^{1,\alpha}$ with $\alpha$ small, locally for analytic metrics \cite[Theorem~2, p.~50]{Borisov2004} and globally \cite[Corollary~2]{CDS2012}, \cite[Theorem~1.1, p.~36]{CaoSzekelyhidi}. For $\alpha>2/3$, isometric embeddings of a closed surface of positive curvature are again rigid \cite[Corollary~3]{CDS2012}, \cite{CDSErrata}.

For nonconvex surfaces, rigidity is known in the class $T$ of Alexandrov, for analytic surfaces \cite[pp.~73 and~76]{Alexandrov1938} and under hypotheses on the closed asymptotic curves \cite{Nirenberg1963}, \cite[Theorems~1 and~2, p.~464]{HanKhuri2011}. Nirenberg's assumption on these curves cannot be removed \cite[Theorem~1.1, p.~1]{GQRZ2026}, and such curves do occur \cite[Theorem~1.1, p.~1]{BGQR2026}. A closed surface of genus zero in the class $T$ is convex, by the Gauss--Bonnet theorem. For surfaces of revolution, Cohn-Vossen and Rembs constructed nonconvex closed examples that are not infinitesimally rigid \cite[pp.~10--11]{CohnVossen}, \cite[\S3, pp.~274--276]{Rembs1952} (on the argument of Rembs, see Remark~\ref{A-rem:infinitesimal}), and Sabitov proved infinitesimal rigidity for ``corrugated'' surfaces \cite[Theorems~1 and~2, p.~854]{Sabitov1973}, obtained rigidity results for analytic surfaces with flattened poles \cite[Theorem~6, p.~1539, and Theorem~11, p.~1545]{Sabitov2013}, and gave a negative answer to Problem~\ref{A1-conj:euler} for surfaces of revolution of genus zero within the class of sliding bendings analytic in the parameter \cite[Corollary~1, p.~1214]{Sabitov2023}. These results leave room for a criterion for closed nonconvex spheres of revolution under continuity in the $C^2$ topology. Section~\ref{A1-sec:related} makes the comparison precise.

\subsection{The spectral criterion and its applications}\label{A1-sec:main}
Our main result gives a spectral criterion for local rigidity of spheres of revolution. It applies to an explicit family of real-analytic nonconvex spheres, including examples without equatorial symmetry. We first introduce the operators that enter the criterion.

\begin{definition}\label{A1-def:potential}
Consider a surface of revolution $\left(f(z)\cos\theta,f(z)\sin\theta,z\right)$ with profile $f>0$, and let a prime denote $d/dz$. Its reciprocal variable is a function $\varsigma$ of $z$ with
\[
 \frac{d\varsigma}{dz}=\frac1{f^2},
\]
its potential is the function
\[
 a=f^3f'',
\]
regarded as a function of $\varsigma$, and its mode operators are the Schr\"odinger operators
\[
 -\partial_\varsigma^2-n^2a,\qquad n\ge1,
\]
acting in $L^2(\R)$.
\end{definition}

The mode operators are the classical modal equations of infinitesimal bendings \cite[\S1, pp.~12--14]{CohnVossen}, written in the reciprocal variable (Lemmas~\ref{A-lem:modal} and~\ref{A-lem:liouville}). Since $a=-K\,f^4\left(1+f'^2\right)^2$, the potential is negative where $K>0$ and positive where $K<0$. Thus $-n^2a$ is a barrier on the convex part and a well on the belt of negative curvature, where the bending equations are hyperbolic. For a sphere whose poles have positive Gauss curvature, the reciprocal variable ranges over $\R$ and the potential is bounded (Lemma~\ref{A-lem:poles}).

By the criterion of Cohn-Vossen \cite[pp.~11 and~15]{CohnVossen}, written in the reciprocal variable (see also Proposition~\ref{A-prop:infinitesimal}), such a sphere is infinitesimally rigid exactly when $0$ is not an eigenvalue of any mode operator with $n\ge2$. Our main result shows that a quantitative form of this linear condition gives local uniqueness for the nonlinear problem.

\begin{theorem}[A criterion for local uniqueness]\label{A1-thm:criterion}
Let $x$ be a smooth embedded sphere of revolution $\left(f(z)\cos\theta,f(z)\sin\theta,z\right)$ with $f>0$ on $(z_-,z_+)$, completed by its two poles, at which the Gauss curvature is positive, and let $a$ be its potential. Thus the open meridian is a graph over the axis. Assume that there is $c>0$ such that
\[
 \operatorname{dist}\left(0,\operatorname{spec}\left(-\partial_\varsigma^2-n^2a\right)\right)\ge c\,n\qquad\text{for every }n\ge1.
\]
Then every $C^{1,1}$ isometric immersion of the metric of $x$ that is sufficiently close to $x$ in the $C^{1,1}$ topology is congruent to $x$. In particular, $x$ is locally unique among $C^2$ isometric immersions sufficiently close in $C^2$ and admits no nontrivial flex.
\end{theorem}

For $n=1$ the hypothesis of Theorem~\ref{A1-thm:criterion} holds automatically, with some constant (Remark~\ref{A-rem:n1}). So it is a condition on the modes $n\ge2$, as is the criterion of Cohn-Vossen.

We now describe the family to which we apply the criterion.

\begin{definition}[The spheres $\Sigma_{\eta,\lambda}$]\label{A1-def:spheres}
For $0\le\eta<3$ let $\Sigma_\eta$ be the surface of revolution
\[
 \left(f_\eta(z)\cos\theta,\ f_\eta(z)\sin\theta,\ z\right),\qquad |z|<z_\eta,
\]
completed by its two poles, where
\[
 f_\eta(z)^2=\left(1+(1+\eta)z^2\right)\cos\left(\frac2{\sqrt{1+\eta}}\arctan\left(\sqrt{1+\eta}\,z\right)\right),\qquad z_\eta=\frac{\tan\left(\frac\pi4\sqrt{1+\eta}\right)}{\sqrt{1+\eta}} .
\]
For $\lambda>0$ let $\Sigma_{\eta,\lambda}$ be the image of $\Sigma_\eta$ under the axial affine map
\[
 (X,Y,Z)\longmapsto\left(\lambda^{-1}X,\ \lambda^{-1}Y,\ \lambda^{-2}Z\right),
\]
so that $\Sigma_{\eta,1}=\Sigma_\eta$.
\end{definition}

\begin{figure}[ht]
\centering
\includegraphics[width=\textwidth]{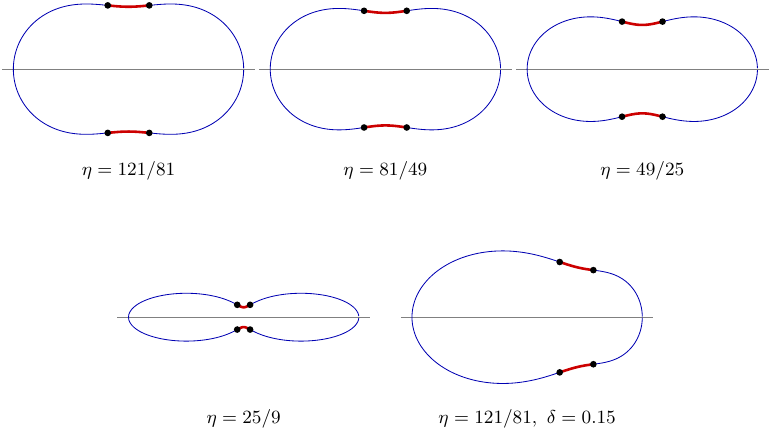}
\caption{Meridian sections of spheres $\Sigma_{\eta,\lambda,\delta}$ with $\eta=(p/q)^2$, $p,q$ odd, which are the parameters of Theorem~\ref{A1-thm:C2}. The first four are $\Sigma_\eta=\Sigma_{\eta,1,0}$ for $(p,q)=(11,9)$, $(9,7)$, $(7,5)$ and $(5,3)$. The last is $\Sigma_{\eta,1,\delta}$ for $\eta=121/81$ and $\delta=0.15$, which has no equatorial symmetry and whose two parabolic parallels have different lengths (Proposition~\ref{A-prop:asym}). Each profile is rescaled so that the poles are at the same distance, and the axis of revolution is horizontal. The thick red arcs indicate $K<0$, and the black dots mark the two parabolic parallels that bound this belt.}
\label{EX-fig:rigid}
\end{figure}

The sphere $\Sigma_0$ is the unit sphere. For $1<\eta<3$ the Gauss curvature of $\Sigma_{\eta,\lambda}$ is negative on a belt around the equator, bounded by two parabolic parallels, and positive elsewhere. Section~\ref{PII-sec:affine} defines, more generally, spheres
\[
 \Sigma_{\eta,\lambda,\delta},\qquad |\delta|<\delta_\eta^{\max}=\left(1-k_\eta\right)\frac\pi2,\qquad k_\eta=\frac12\sqrt{1+\eta},
\]
with $\Sigma_{\eta,\lambda,0}=\Sigma_{\eta,\lambda}$, obtained by shifting the phase of the profile. For $1<\eta<3$ and $\delta\ne0$ these spheres have no reflection symmetry in a plane perpendicular to the axis, and their metrics are not isometric to those of the symmetric spheres. All the spheres $\Sigma_{\eta,\lambda,\delta}$ are real-analytic embedded spheres of revolution, and they are nonconvex for $1<\eta<3$ (Propositions~\ref{PII-thm:eta-family} and~\ref{A-prop:asym}). Figure~\ref{EX-fig:rigid} shows meridians of both kinds, with the belt of negative curvature and the parabolic parallels marked.

For the spheres $\Sigma_{\eta,\lambda,\delta}$ the potential is $a_\eta=-1+\eta\operatorname{sech}^2(2\varsigma)$, with mode operators
\[
 H_n(\eta)=-\partial_\varsigma^2+n^2-\eta n^2\operatorname{sech}^2(2\varsigma).
\]
For $1<\eta<3$ these operators satisfy the hypothesis of Theorem~\ref{A1-thm:criterion} if and only if $\sqrt\eta=p/q$ with $p$ and $q$ odd coprime positive integers (Proposition~\ref{A-thm:gap-class}). This yields the following application.

\begin{theorem}[Rigidity of explicit nonconvex spheres]\label{A1-thm:C2}
Let $\eta=(p/q)^2\in(1,3)$ with $p$ and $q$ odd coprime positive integers, let $\lambda>0$ and $|\delta|<\delta_\eta^{\max}$, and let $x$ be the real-analytic embedded sphere $\Sigma_{\eta,\lambda,\delta}$. Then every isometric immersion of class $C^{1,1}$ of the metric of $x$ that is close enough to $x$ in the $C^{1,1}$ topology is congruent to $x$. In particular:
\begin{enumerate}[label=\textup{(\roman*)}]
\item every isometric immersion of class $C^2$ of the metric of $x$ that is close enough to $x$ in the $C^2$ topology is congruent to $x$, and $x$ admits no nontrivial flex;
\item every family of isometric immersions of class $C^{1,1}$ that starts at $x$ and depends continuously on the parameter in the $C^{1,1}$ topology is trivial.
\end{enumerate}
\end{theorem}

The parameters $\eta$ of Theorem~\ref{A1-thm:C2} are dense in $(1,3)$. The simplest case is $(p,q)=(5,3)$, which gives the sphere $\Sigma_{25/9}$ with profile
\[
f(z)^2=\left(1+\frac{34}9z^2\right)\cos\left(\frac6{\sqrt{34}}\arctan\frac{\sqrt{34}\,z}3\right),\qquad |z|<z_{25/9}.
\]
This set of parameters is of an arithmetic nature: it is countable, its complement is dense, and the neighborhood of uniqueness given by the proof shrinks as $q\to\infty$ (Section~\ref{A1-sec:open}). For $\eta$ outside this set the criterion does not apply, even when $0$ is not an eigenvalue of any $H_n(\eta)$, and local rigidity of these spheres remains open (Question~\ref{A1-q:nogap}).

The arithmetic hypothesis has a geometric meaning. An asymptotic curve that crosses the belt of negative curvature sweeps the angle
\[
 \Theta=\frac{\pi\left(\sqrt\eta-1\right)}2
\]
about the axis, and the hypothesis says that $\Theta=\pi\mathsf A/\mathsf B$ with positive integers $\mathsf A$ and $\mathsf B$, where $\mathsf B$ is odd (Remark~\ref{A-rem:theta}).

This condition has a heuristic origin in quantum mechanics. Along an asymptotic curve $d\theta=\pm\sqrt a\,d\varsigma$, so $\Theta$ is the classical action of a particle of energy $0$ in the potential $-a$, with $1/n$ as the small parameter. The quantization rule of Bohr and Sommerfeld \cite[\S48, Eq.~(48.2), p.~171]{LandauLifshitz}, proved rigorously in dimension one in \cite[Theorem~4.1, p.~1061]{Yafaev2011} by the method of Langer and Olver \cite[Chapter~11]{Olver1974} (see also \cite[Th\'eor\`eme~(3.14), p.~309]{HelfferRobert1984} for a proof by microlocal analysis), predicts a zero mode when $n\Theta$ is close to $\pi\left(j+\frac12\right)$ for an integer $j$, and eigenvalues near $0$ spaced at distance of order $n$. The hypothesis of Theorem~\ref{A1-thm:criterion} asks that $0$ stay at a distance from the spectrum comparable to this spacing. For a potential that is positive on one interval and negative outside its closure, with simple zeros at its ends, the quantization rule yields a precise statement: the hypothesis holds if and only if $\Theta=\pi\mathsf A/\mathsf B$ with $\mathsf B$ odd, as above, and $0$ is not an eigenvalue of any mode operator (Proposition~\ref{A-prop:gap-general}). So the criterion can be applied to profiles whose spectrum is not explicit (Corollary~\ref{A-cor:gap-general}). Arithmetic conditions of this kind are classical in boundary value problems for hyperbolic equations: for the Dirichlet problem for the vibrating string equation in a rectangle, uniqueness depends on the arithmetic nature of the ratio of the sides \cite{BourginDuffin1939}, and, for domains convex in the characteristic directions, on the dynamics of the map of the boundary defined by the characteristics \cite{John1941}. Here the characteristics are the asymptotic curves, continued from one family to the other at the parabolic parallels.

Theorem~\ref{A1-thm:C2} requires no hypothesis on a flex beyond its continuity in $C^2$. In particular, it covers smooth flexes that are flat at the initial parameter, to which linearization does not apply, and the proof controls only the difference of the shape operators in $L^\infty$. A family that is bounded in $C^{1,1}$ and continuous only in $C^1$ is not covered (Section~\ref{A1-sec:open}).

The convex spheres of the family are covered by Theorem~\ref{A1-thm:criterion} as well. For $0\le\eta<1$ one has $H_n(\eta)\ge(1-\eta)n^2$, and the criterion applies with no arithmetic condition, in agreement with the classical rigidity of convex surfaces. For $\eta=1$, where $K=0$ exactly on the parallel $\varsigma=0$, the lowest point of the spectrum of $H_n(1)$ is the eigenvalue $2\left(\sqrt{1+n^2}-1\right)\ge2n/\left(\sqrt2+1\right)$ (Lemma~\ref{A-lem:PT}). So the gap is already only linear at the transition to curvature of variable sign.

The linear gap is only a sufficient condition for local uniqueness. For $\Sigma_{9/4}$, for instance, it fails although no mode is resonant: this sphere is infinitesimally rigid (Proposition~\ref{A-prop:infinitesimal}), and its local uniqueness is open (Question~\ref{A1-q:nogap}). For other parameters infinitesimal rigidity itself fails.

\begin{theorem}[Infinitely many independent infinitesimal bendings]\label{A-thm:pell}
Let $\eta\in(1,3)$ be rational with $\sqrt\eta$ irrational. For every $\lambda>0$ and every admissible $\delta$, the real-analytic closed sphere $\Sigma_{\eta,\lambda,\delta}$ has infinitely many linearly independent real-analytic infinitesimal bendings modulo the trivial ones. For $\Sigma_2$, the resonant frequencies are the integers $n_k=\left(\left(3+2\sqrt2\right)^k-\left(3-2\sqrt2\right)^k\right)/\left(2\sqrt2\right)$, $k\ge1$.
\end{theorem}

The theorem combines the Pell resonances of Proposition~\ref{A-prop:pell} with the extension of the corresponding fields across both poles (Proposition~\ref{A-prop:infinitesimal}). The question of the existence of closed surfaces with several, and even infinitely many, independent infinitesimal bendings goes back to Cohn-Vossen (see \cite[p.~363]{Poznyak1957}). For regular surfaces of revolution with infinitely many of them, it was discussed by Poznyak \cite[Remark~2, p.~184]{Poznyak1959} and left open in \cite[p.~718]{Trotsenko1980}, \cite[p.~1002]{IKS1995} and \cite[Remark~6, p.~1805]{Sabitov2014} (see the end of Section~\ref{A-sec:infinitesimal}).

\subsection{Comparison with earlier results}\label{A1-sec:related}

The notion of flex matters. In \cite[p.~5]{Ghomi} a surface is called flexible if it admits a continuous deformation that preserves its smoothness class and its intrinsic metric, and in \cite[p.~2]{GQRZ2026} if it admits a continuous one-parameter family of noncongruent isometric embeddings. In neither case is the topology in which the deformation is continuous specified. Here a flex is continuous in the $C^2$ topology, and families that are continuous only in a weaker topology are not covered (Section~\ref{A1-sec:open}). Infinitesimal rigidity excludes flexes analytic in the parameter, by Efimov's argument \cite[\S30, Theorem~2, p.~121]{Efimov1948}, \cite[Theorem~3.1 and Corollary~3.2, pp.~194--195]{Sabitov1992}, but this use of linearization does not apply to flexes that are only smooth, or only of class $C^2$. Here the absence of flexes follows from local uniqueness among nearby isometric immersions, which is stronger, and no implication between infinitesimal rigidity and the absence of continuous flexes is used or claimed. Local uniqueness is not automatic in the smooth class: for every genus, Sa Earp and Toubiana constructed a closed surface $M\subset\R^3$ of class $C^\infty$ such that, for every $k$ and every $\varepsilon>0$, there is a closed $C^\infty$ surface that is $\varepsilon$-close to $M$ in the $C^k$ topology, isometric to $M$ and not congruent to it \cite[Theorem~1]{SaEarpToubiana2002}. These surfaces contain a piece of revolution with parallels along which the tangent plane is perpendicular to the axis, and the nearby surface is obtained by reflecting a cap in such a plane. The hypotheses of Theorem~\ref{A1-thm:criterion} exclude such parallels (Section~\ref{A1-sec:open}).

For surfaces of revolution of alternating curvature, the classical criterion of infinitesimal rigidity requires a convex zone whose spherical image is the whole sphere, the rest of the surface being controlled by the lemma of Minagawa and Rad\'o \cite[\S1.2, pp.~151--152, and Lemma~1, p.~155]{MinagawaRado1953}, \cite[\S7.7, pp.~1012--1013]{IKS1995}. The survey \cite[p.~1003]{IKS1995} records that, apart from this criterion and one concerning analytic infinitesimal bendings of analytic surfaces with two flattened poles (for later versions see \cite[Theorem~6, p.~1539, and Theorem~11, p.~1545]{Sabitov2013}), no general sufficient or necessary condition had been obtained for the rigidity of surfaces that are nonconvex as a whole. It also reports no information on any theorem concerning the bendings of closed surfaces of revolution, apart from a result under the additional requirement that the mean curvature be preserved, for surfaces that are star-shaped. The spheres considered here have no such convex zone, since their normal is parallel to the axis only at the two poles, which lie in different components of $\{K>0\}$, and their poles are not flattened. Their parabolic parallels are of the first kind in the classification of Cohn-Vossen \cite[p.~999]{IKS1995}: the meridian has zero curvature there and its tangent is not perpendicular to the axis. This is the case in which, according to \cite[p.~1012]{IKS1995}, the change of sign of the curvature has led to no specific consequence.

Uniqueness among surfaces of revolution is elementary. Let $\tilde x$ be an isometric immersion of the metric $ds^2+R(s)^2d\theta^2$ that is equivariant for the rotations in $\theta$ and the rotations about an axis of $\R^3$. Then the distance from $\tilde x$ to this axis is $R$, and its height $\tilde z$ satisfies $\tilde z_s^2=1-R_s^2>0$ away from the poles, which determines $\tilde x$ up to a reflection and a translation along the axis (compare \cite[Lemma~4.5, p.~444]{Anderson2024}). The criterion of Theorem~\ref{A1-thm:criterion} allows competitors without axial symmetry. For the local isometric embedding of metrics whose curvature changes sign cleanly we refer to the monograph \cite[Chapter~5, pp.~71--86]{HanHong2006}.

The flexible sphere announced by Hu \cite{Hu2026} contains open planar pieces, so it is not real-analytic. It is not a surface of revolution either, so it lies outside the scope of Theorem~\ref{A1-thm:criterion}, and its existence would be compatible with the results of this paper. The preprint reports a formalization of its main theorem in Lean~4. We have checked neither the proof nor the formalization. The linear analysis in \cite[Sections~3.3 and~4.4--4.5]{Hu2026} also uses Schr\"odinger operators in which the frequency enters through a factor $n^2$, and the angle swept by the characteristics, there to construct a flexible surface and here to prove rigidity.

\subsection{Structure of the proofs}\label{A1-sec:proofs}
Theorem~\ref{A1-thm:C2} is the combination of Theorem~\ref{A1-thm:criterion} with the ``if'' part of Proposition~\ref{A-thm:gap-class}(i). The proposition is a computation with the explicit spectrum of the P\"oschl--Teller operators (Section~\ref{A-sec:gap}). The main work of the paper is the proof of Theorem~\ref{A1-thm:criterion} (Section~\ref{PIII-sec:C2-uniqueness}), which we now outline.

Let $\tilde x$ be an isometric immersion close to a sphere $x$ as in Theorem~\ref{A1-thm:criterion}, with shape operator $S$, and let $S_0$ be the shape operator of $x$. Both satisfy the Gauss and Codazzi equations of the same metric, and it suffices to show that $S=S_0$. The linearization of these equations at $S_0$ is elliptic where $K>0$ and hyperbolic where $K<0$. After separation of angular modes, the mode $n$ of the linearized system is governed by the mode operator $-\partial_\varsigma^2-n^2a$, and by hypothesis the distance from $0$ to its spectrum is at least $c|n|$.

This gap is linear in $|n|$, and for the spheres of Theorem~\ref{A1-thm:C2} it is not better (Remark~\ref{A-rem:arith-test}), whereas for an elliptic system it is of order $n^2$. So the inverse of the linearized system is bounded uniformly in $n$, but it gains no regularity in the angle, and the natural unknowns turn out to be antiderivatives in the angle of quantities built from $S-S_0$. A perturbation argument would bound the quadratic terms of the Gauss--Codazzi system by $\varepsilon=\left\|S-S_0\right\|_{L^\infty}$ times the unknowns and absorb them. This fails here, because the antiderivative of a product is not controlled by the antiderivatives of its factors: the antiderivatives of $\varepsilon\cos(N\theta)$ and $\varepsilon\cos\left((N+1)\theta\right)$ are of size $\varepsilon/N$, whereas their product contains the term $\frac{\varepsilon^2}2\cos\theta$, whose antiderivative is of size $\varepsilon^2$.

We overcome this by working with the nonlinear system itself, without a Nash--Moser iteration \cite{Hamilton1982}, in four steps. First, we replace the angle $\theta$ by a coordinate $y$ whose derivative in $\theta$ is the normal curvature of $\tilde x$ along the parallels. In the coordinates $(s,y)$ the Gauss--Codazzi system becomes two conservation laws, with no division by $K$, so they hold across the parabolic parallels, where the type of the system changes (Proposition~\ref{PIII-prop:C2-reciprocal}). Second, we integrate these laws in the angle and take as unknowns the antiderivatives of the differences between the quantities of $\tilde x$ and those of $x$. They satisfy the linearized system of $x$, in an angle that moves with a small velocity depending on $\tilde x$, up to terms bounded by $\varepsilon$ times the unknowns, with one exception: the antiderivative of a quadratic expression, as in the example above, which appears both in the equations and in the velocity. Third, two cancellations remove this term: a correction of one unknown removes it from the equations (Proposition~\ref{PIII-prop:first}), and a small change of the angular coordinate removes it from the velocity (Proposition~\ref{PIII-prop:second}). The averages in the angle, which the antiderivatives do not determine, are controlled by a geometric fact: along a parallel, the moving frame of $\tilde x$ returns to its initial position after one turn (Lemma~\ref{PIII-lem:U-frame}). Fourth, after multiplication by explicit functions on the meridian, each Fourier mode of frequency $n\ne0$ in the angle of the resulting system is equivalent to an equation for the mode operator $-\partial_\varsigma^2-n^2a$ with a right-hand side, and the gap inverts all these modes with bounds uniform in $n$ (Lemma~\ref{PIII-lem:U-inverse}). The mode of frequency zero is estimated separately. For $\varepsilon$ small the remainder is absorbed, so the unknowns vanish and $S=S_0$. Only the size of $S-S_0$ in $L^\infty$ enters the estimates, which is why the argument extends to class $C^{1,1}$. A detailed outline, with the chain of lemmas, is given in Section~\ref{PIII-sec:outline}.

Conservative formulations of the Gauss--Codazzi system are also used in the fluid-dynamical approach to isometric immersion \cite{ChenSlemrodWang2011}. Here the reciprocal variables serve to obtain the estimates on angular primitives and the two cancellations.

\subsection{Organization}
Section~\ref{A-sec:spheres} derives the mode operators and constructs the spheres (Propositions~\ref{PII-thm:eta-family} and~\ref{A-prop:asym}). Section~\ref{A-sec:gap} classifies the linear gap, for the explicit family (Proposition~\ref{A-thm:gap-class}) and for more general potentials (Proposition~\ref{A-prop:gap-general}), and characterizes infinitesimal rigidity (Proposition~\ref{A-prop:infinitesimal}). Section~\ref{PIII-sec:C2-uniqueness} proves Theorem~\ref{A1-thm:criterion}, and with it Theorem~\ref{A1-thm:C2}: local uniqueness in class $C^{1,1}$ is Theorem~\ref{PIII-thm:C11-uniqueness}, and its consequences are Corollaries~\ref{PIII-thm:C2-uniqueness} and~\ref{PIII-cor:C2-euler}. Section~\ref{A1-sec:open} records the limits of the method and poses questions, and Appendix~\ref{PIII-sec:C11} the Gauss and Codazzi equations in class $C^{1,1}$.

\section{The mode operators and the spheres}\label{A-sec:spheres}

The mode operators of Definition~\ref{A1-def:potential} come from the infinitesimal bendings of a surface of revolution. In this section we derive them, show that the profile of the surface is recovered from the potential and one solution of the mode equation of frequency one, and then choose the potential so that both the spectrum and the profile are explicit.

\subsection{Infinitesimal bendings of a surface of revolution}\label{A-sec:modal}

Let $f$ be a smooth positive function on an interval $(z_-,z_+)$, and consider the surface of revolution
\[
 x(z,\theta)=\left(f(z)\cos\theta,f(z)\sin\theta,z\right)=f(z)\,e_r(\theta)+z\,e_z,\qquad z_-<z<z_+,\quad\theta\in\R,
\]
where $e_r=(\cos\theta,\sin\theta,0)$, $e_\theta=(-\sin\theta,\cos\theta,0)$ and $e_z=(0,0,1)$. Since $\partial_\theta e_r=e_\theta$ and $\partial_\theta e_\theta=-e_r$,
\[
 x_z=f'e_r+e_z,\qquad x_\theta=f\,e_\theta ,
\]
where a prime denotes $d/dz$.

A vector field of class $C^2$ on this surface is written as
\[
 \mathcal Z=\alpha\,e_z+\beta\,e_r+\gamma\,e_\theta,
\]
where $\alpha$, $\beta$ and $\gamma$ are functions of $(z,\theta)$ of period $2\pi$ in $\theta$. Then
\[
 \mathcal Z_z=\alpha_z\,e_z+\beta_z\,e_r+\gamma_z\,e_\theta,\qquad \mathcal Z_\theta=\alpha_\theta\,e_z+\left(\beta_\theta-\gamma\right)e_r+\left(\beta+\gamma_\theta\right)e_\theta .
\]
We take the components $(z,z)$, $(\theta,\theta)$ and $(z,\theta)$ of the equation of Definition~\ref{A1-def:bending} in the chart $(z,\theta)$, and divide the first by $2$ and the second by $2f$. So $\mathcal Z$ is an infinitesimal bending if and only if
\begin{equation}\label{A-eq:bending}
 \alpha_z+f'\beta_z=0,\qquad \beta+\gamma_\theta=0,\qquad \alpha_\theta+f'\left(\beta_\theta-\gamma\right)+f\gamma_z=0 .
\end{equation}
The coefficients of this system do not depend on $\theta$, because the rotations about the axis are symmetries of $x$.

The system therefore separates into Fourier modes in $\theta$. For $n\in\mathbb Z$ let
\[
 \alpha_n(z)=\frac1{2\pi}\int_0^{2\pi}\alpha(z,\theta)\,e^{-in\theta}\,d\theta,
\]
and define $\beta_n$ and $\gamma_n$ in the same way. Differentiation under the integral sign shows that $\alpha_n$, $\beta_n$ and $\gamma_n$ are of class $C^2$. Multiplying \eqref{A-eq:bending} by $e^{-in\theta}$ and integrating by parts in $\theta$ in the terms with a derivative in $\theta$, we obtain
\begin{equation}\label{A-eq:modes}
 \alpha_n'+f'\beta_n'=0,\qquad \beta_n+in\gamma_n=0,\qquad in\alpha_n+f'\left(in\beta_n-\gamma_n\right)+f\gamma_n'=0 .
\end{equation}
The functions $\alpha_n$, $\beta_n$ and $\gamma_n$ form the mode of frequency $n$ of $\mathcal Z$. The frequency refers to the components in the frame $e_r$, $e_\theta$, $e_z$, and not to the Cartesian components. If $\mathcal Z$ is real, then $\alpha_{-n}=\overline{\alpha_n}$, and similarly for $\beta$ and $\gamma$.

Eliminating $\alpha_n$ and $\beta_n$ from \eqref{A-eq:modes} leaves a single equation of second order, which goes back to Cohn-Vossen.

\begin{lemma}[Modal equations; cf.\ {\cite[\S1, pp.~12--14]{CohnVossen}}]\label{A-lem:modal}
Let $\mathcal Z$ be a vector field of class $C^2$ on the surface $x$.
\begin{enumerate}[label=\textup{(\roman*)}]
\item The field $\mathcal Z$ is an infinitesimal bending if and only if \eqref{A-eq:modes} holds for every $n\in\mathbb Z$.
\item Let $n\ne0$. The functions $\alpha_n$, $\beta_n$ and $\gamma_n$ satisfy \eqref{A-eq:modes} if and only if
\begin{equation}\label{A-eq:alphabeta}
 \beta_n=-in\gamma_n,\qquad \alpha_n=\frac in\left(\left(n^2-1\right)f'\gamma_n+f\gamma_n'\right),
\end{equation}
and
\begin{equation}\label{A-eq:CV4}
 f\gamma_n''+\left(n^2-1\right)f''\gamma_n=0 .
\end{equation}
\item Conversely, let $n\ne0$ and let $\gamma_n$ be a solution of \eqref{A-eq:CV4}. Then $\gamma_n$ is smooth, and if $\alpha_n$ and $\beta_n$ are given by \eqref{A-eq:alphabeta}, the real part of the field
\[
 e^{in\theta}\left(\alpha_n\,e_z+\beta_n\,e_r+\gamma_n\,e_\theta\right)
\]
is a smooth infinitesimal bending of $x$.
\end{enumerate}
\end{lemma}

\begin{proof}
This is \cite[\S1, pp.~12--14]{CohnVossen}, and we only indicate the computation. The left sides of \eqref{A-eq:bending} are continuous functions of $\theta$ whose Fourier coefficients are the left sides of \eqref{A-eq:modes}, which gives (i). For (ii), the second and third equations of \eqref{A-eq:modes} are equivalent to \eqref{A-eq:alphabeta}, and then
\[
 \alpha_n'+f'\beta_n'=\frac in\left(f\gamma_n''+\left(n^2-1\right)f''\gamma_n\right),
\]
so the first equation is equivalent to \eqref{A-eq:CV4}. For (iii), the solutions of \eqref{A-eq:CV4} are smooth because $f>0$. By (ii) the complex field solves \eqref{A-eq:bending}, and so does its real part, since \eqref{A-eq:bending} has real coefficients.
\end{proof}

The trivial bendings occupy the modes of frequency $0$ and $\pm1$.

\begin{lemma}[Rigid motions; cf.\ {\cite[pp.~13--14]{CohnVossen}}]\label{A-lem:rigid}
Let $\mathcal Z$ be a real infinitesimal bending of class $C^2$ of the surface $x$.
\begin{enumerate}[label=\textup{(\roman*)}]
\item The mode of frequency $0$ of $\mathcal Z$ is $\beta_0=0$, $\alpha_0=c_0$ and $\gamma_0=C_0f$, with real constants $c_0$ and $C_0$. Its mode of frequency $1$ is
\[
 \gamma_1=A+Bz,\qquad \beta_1=-i\gamma_1,\qquad \alpha_1=iBf,
\]
with complex constants $A$ and $B$.
\item The field $\mathcal Z$ is trivial if and only if $\alpha_n=\beta_n=\gamma_n=0$ for every $n$ with $|n|\ge2$.
\end{enumerate}
\end{lemma}

\begin{proof}
This is \cite[pp.~13--14]{CohnVossen}, and we only indicate the argument. For $n=0$ the system \eqref{A-eq:modes} gives $\beta_0=0$, $\alpha_0'=0$ and $\left(\gamma_0/f\right)'=0$. For $n=1$, equation \eqref{A-eq:CV4} reads $f\gamma_1''=0$, and \eqref{A-eq:alphabeta} gives $\beta_1$ and $\alpha_1$. This proves (i).

For (ii), let $\mathsf d=\left(\mathsf d_1,\mathsf d_2,\mathsf d_3\right)$ and $\mathsf v=\left(\mathsf v_1,\mathsf v_2,\mathsf v_3\right)$. The components of the trivial field $\mathsf v\times x+\mathsf d$ in the frame $e_z$, $e_r$, $e_\theta$ are trigonometric polynomials of degree at most $1$ in $\theta$. So its modes vanish for $|n|\ge2$, and a direct computation gives its constants in (i):
\begin{equation}\label{A-eq:rigid-constants}
 c_0=\mathsf d_3,\qquad C_0=\mathsf v_3,\qquad A=\frac{\mathsf d_2+i\mathsf d_1}2,\qquad B=-\frac{\mathsf v_1-i\mathsf v_2}2 .
\end{equation}
Conversely, assume that the modes of $\mathcal Z$ vanish for $|n|\ge2$. By \eqref{A-eq:rigid-constants}, there are $\mathsf v,\mathsf d\in\R^3$ such that the trivial field $\mathsf v\times x+\mathsf d$ has the same constants in (i) as $\mathcal Z$. The difference is an infinitesimal bending all of whose modes vanish, by (i) and by conjugation for the frequency $-1$. So each of its components is a continuous function whose Fourier coefficients all vanish, and $\mathcal Z=\mathsf v\times x+\mathsf d$.
\end{proof}

By \eqref{A-eq:rigid-constants}, the constant $c_0$ is the vertical translation, $C_0$ is the rotation about the axis, $A$ comes from the horizontal translations, and $B$ from the rotations about horizontal axes. In particular, in the mode of frequency $1$, the solutions $\gamma_1=1$ and $\gamma_1=z$ of \eqref{A-eq:CV4} are a horizontal translation and a rotation about a horizontal axis.

For $|n|\ge2$ the problem is thus the linear equation \eqref{A-eq:CV4} on $(z_-,z_+)$. Its coefficient $\left(n^2-1\right)f''/f$ depends on $n$ through $n^2-1$, and it is singular at the poles, where $f$ vanishes.

\subsection{The reciprocal variable}\label{PII-sec:reciprocal}

The reciprocal variable and the potential of Definition~\ref{A1-def:potential},
\begin{equation}\label{A-eq:reciprocal}
 \frac{d\varsigma}{dz}=\frac1{f^2},\qquad a=f^3f'',
\end{equation}
turn all the equations \eqref{A-eq:CV4} into Schr\"odinger equations on one line, with a potential proportional to $n^2$.

\begin{lemma}[The reciprocal variable]\label{A-lem:liouville}
For every $n\in\mathbb Z$ and every function $\gamma=f\psi$ of class $C^2$,
\begin{equation}\label{A-eq:liouville}
 f^2\left(f\gamma''+\left(n^2-1\right)f''\gamma\right)=\ddot\psi+n^2a\,\psi,
\end{equation}
where a dot denotes $d/d\varsigma$. In particular, $\gamma_n$ solves \eqref{A-eq:CV4} if and only if $\psi=\gamma_n/f$ satisfies
\[
 \left(-\partial_\varsigma^2-n^2a\right)\psi=0 .
\]
\end{lemma}

\begin{proof}
Since $d/dz=f^{-2}\,d/d\varsigma$, we have $\gamma'=f'\psi+f^{-1}\dot\psi$ and $\gamma''=f''\psi+f^{-3}\ddot\psi$. Hence
\[
 f\gamma''+\left(n^2-1\right)f''\gamma=f^{-2}\ddot\psi+n^2ff''\psi,
\]
and multiplying by $f^2$ gives \eqref{A-eq:liouville}.
\end{proof}

The change of variables of Lemma~\ref{A-lem:liouville} is a Liouville transformation of \eqref{A-eq:CV4}. The multiplier $f$ is the mode $\gamma_0$ of the rotation about the axis (Lemma~\ref{A-lem:rigid}), and it is the choice for which, on the right side of \eqref{A-eq:liouville}, $n$ enters only through the term $n^2a\,\psi$.

When the surface closes at its poles with positive Gauss curvature, the reciprocal variable sends the poles to infinity and the potential stays bounded. Let $x$ be a smooth sphere of revolution $\left(f(z)\cos\theta,f(z)\sin\theta,z\right)$, $z_-<z<z_+$, completed by its two poles, and assume that the Gauss curvature at the pole $z_+$ is $\kappa_+^2>0$. The tangent plane at this pole is horizontal, so near the pole the sphere is the graph of a smooth function of $(X,Y)$ that is invariant under rotations. Such a function is a smooth function of $X^2+Y^2$. Hence there are $\rho_0>0$ and a smooth function $G$ on $[0,\rho_0)$ with $G(0)=0$ such that, near the pole,
\begin{equation}\label{A-eq:G}
 z=z_+-G\left(X^2+Y^2\right).
\end{equation}
Since $z<z_+$ near the pole and the Gauss curvature there is $4G'(0)^2$, where a prime on $G$ denotes its derivative, we have $G'(0)=\kappa_+/2$.

\begin{lemma}[Behavior at the poles]\label{A-lem:poles}
In this situation $\varsigma\to+\infty$ as $z\to z_+$, the limit of $f\,e^{\varsigma/\kappa_+}$ as $z\to z_+$ exists and is positive, and near the pole
\begin{equation}\label{A-eq:a-pole}
 a=-\frac1{4G'\left(f^2\right)^2}-\frac{f^2\,G''\left(f^2\right)}{2\,G'\left(f^2\right)^3} .
\end{equation}
In particular, $a\to-1/\kappa_+^2$ as $z\to z_+$. The analogous statements hold at the pole $z_-$. Consequently, if the Gauss curvature is positive at both poles, then $\int dz/f^2$ diverges at both ends, the reciprocal variable maps $(z_-,z_+)$ onto $\R$, and the potential $a$ is bounded.
\end{lemma}

\begin{proof}
Put $\rho=f^2$. On the meridian near the pole, $z=z_+-G(\rho)$, so $dz=-G'(\rho)\,d\rho$, with $G'>0$ near $0$. Hence
\[
 d\varsigma=\frac{dz}{f^2}=-\frac{G'(\rho)}\rho\,d\rho=-\frac{\kappa_+}2\,\frac{d\rho}\rho-E(\rho)\,d\rho,
\]
where
\[
 E(\rho)=\frac{G'(\rho)-G'(0)}\rho=\int_0^1G''(t\rho)\,dt
\]
is continuous on $[0,\rho_1]$ for $\rho_1<\rho_0$. Integrating from $\rho_1$ to $\rho$, we obtain
\[
 \varsigma=\varsigma_1-\frac{\kappa_+}2\log\frac\rho{\rho_1}-\int_{\rho_1}^\rho E(t)\,dt,
\]
where $\varsigma_1$ is the value of $\varsigma$ at $\rho=\rho_1$. So $\varsigma\to+\infty$ as $\rho\to0$, and
\[
 f\,e^{\varsigma/\kappa_+}=\rho_1^{1/2}\exp\left(\frac{\varsigma_1}{\kappa_+}-\frac1{\kappa_+}\int_{\rho_1}^\rho E(t)\,dt\right)
\]
has a positive limit as $\rho\to0$.

For the potential, $d/dz=-G'(\rho)^{-1}\,d/d\rho$ and $f=\rho^{1/2}$. So $f'=-1/\left(2\rho^{1/2}G'\right)$ and
\[
 f''=-\frac1{G'}\,\frac d{d\rho}\left(-\frac1{2\rho^{1/2}G'}\right)=-\frac1{4\rho^{3/2}G'^2}-\frac{G''}{2\rho^{1/2}G'^3} .
\]
Multiplying by $f^3=\rho^{3/2}$ gives \eqref{A-eq:a-pole}, and $G'(0)=\kappa_+/2$ gives the limit of $a$. The pole $z_-$ is treated in the same way, with $z=z_-+G_-\left(X^2+Y^2\right)$. If both poles have positive curvature, then $\varsigma\to\pm\infty$ at the two ends, and the potential is continuous on $\R$ with finite limits at $\pm\infty$, so it is bounded.
\end{proof}

\subsection{The profile from the potential}\label{A-sec:profile}

In the variable $\varsigma$, the reciprocal of the distance to the axis solves the mode equation of frequency $1$. This solution determines the profile, and it allows us to construct spheres with a prescribed potential.

\begin{definition}[Reciprocal profile]\label{PII-def:reciprocal}
Since $\varsigma$ is increasing, $z$ is a function $z(\varsigma)$ with $dz/d\varsigma=f^2$. The reciprocal profile of $x$ is
\[
 r(\varsigma)=\frac1{f\left(z(\varsigma)\right)} .
\]
\end{definition}

Since $d/d\varsigma=f^2\,d/dz$,
\[
 \dot r=f^2\,\frac{d}{dz}\left(\frac1f\right)=-f',\qquad \ddot r=-f^2f'' .
\]
Hence
\begin{equation}\label{PII-eq:potential}
 a=f^3f''=-\frac{\ddot r}r,\qquad \dot z=f^2=\frac1{r^2} .
\end{equation}
So $r$ lies in the kernel of the mode operator $-\partial_\varsigma^2-a$ of frequency $1$. By Lemma~\ref{A-lem:liouville}, it is the solution $\psi=\gamma_1/f$ given by the horizontal translation $\gamma_1=1$ of Lemma~\ref{A-lem:rigid}.

Conversely, a potential and a positive solution of the equation of frequency $1$ determine the surface. Let $a$ be a continuous function on an interval containing $0$, and let $r$ be a positive solution of $\ddot r+ar=0$. Then
\begin{equation}\label{def-f-z}
 z(\varsigma)=\int_0^\varsigma\frac{d\tau}{r(\tau)^2},\qquad f\left(z(\varsigma)\right)=\frac1{r(\varsigma)}
\end{equation}
define the profile of a surface of revolution whose reciprocal variable is $\varsigma$ and whose reciprocal profile is $r$. By \eqref{PII-eq:potential}, its potential is $a$. A profile with the same reciprocal profile differs from it by a translation along the axis. By Lemma~\ref{A-lem:poles}, a sphere whose poles have positive Gauss curvature corresponds to a solution $r$ defined on $\R$ with $r\to+\infty$ at both ends. Thus the reciprocal profile of such a sphere is a positive solution of the mode equation of frequency $1$ that tends to $+\infty$ at both ends.

The equation $\ddot r+ar=0$ is linear, and multiplying $r$ by a constant produces an affine image of the surface. Given $\lambda>0$, put $r_\lambda=\lambda r$. Then
\[
 f_\lambda=\frac1{r_\lambda}=\frac f\lambda,\qquad z_\lambda=\int_0^\varsigma\frac{d\tau}{r_\lambda^2}=\frac z{\lambda^2} ,
\]
so the corresponding surface is
\[
 x_\lambda=\left(\lambda^{-1}f\cos\theta,\ \lambda^{-1}f\sin\theta,\ \lambda^{-2}z\right),
\]
the image of $x$ under a linear map of $\R^3$. The variable $\varsigma$ and the potential $a=-\ddot r_\lambda/r_\lambda$ do not depend on $\lambda$. The solutions of $\ddot r+ar=0$ form a space of dimension $2$. So, up to this scaling, a potential leaves one free parameter in the profile.

In terms of the reciprocal profile the curvatures take the following form.

\begin{lemma}[Curvatures in the reciprocal variable]\label{PII-lem:reciprocal}
Let $x(z,\theta)=(f(z)\cos\theta,f(z)\sin\theta,z)$ be a surface of revolution with reciprocal profile $r$ and potential $a$. The principal curvatures, relative to the normal pointing towards the axis, are
\[
 k_1=-\frac{a\,r^3}{\left(1+\dot r^2\right)^{3/2}}\qquad\text{and}\qquad k_2=\frac r{\left(1+\dot r^2\right)^{1/2}} .
\]
In particular, the Gauss curvature of $x$ is
\[
 K=-\frac{a\,r^4}{\left(1+\dot r^2\right)^2},
\]
the sign of $K$ is the sign of $-a$, and the parabolic parallels are the zeros of $a$. Moreover, the distance to the axis is $f=1/r$, and the arclength $s$ of the meridian satisfies
\[
 \frac{ds}{d\varsigma}=\frac{\left(1+\dot r^2\right)^{1/2}}{r^2} .
\]
\end{lemma}

\begin{proof}
Relative to the normal pointing towards the axis, the principal curvatures are classically
\[
 k_1=-\frac{f''}{\left(1+f'^2\right)^{3/2}},\qquad k_2=\frac1{f\left(1+f'^2\right)^{1/2}} .
\]
Since $f''=af^{-3}=ar^3$, $1/f=r$ and $f'=-\dot r$, we obtain the stated expressions for $k_1$ and $k_2$. The expression for $K=k_1k_2$ follows, and with it the statements on the sign of $K$ and on the parabolic parallels. Finally,
\[
 ds=\left(1+f'^2\right)^{1/2}dz=\left(1+\dot r^2\right)^{1/2}f^2\,d\varsigma=\frac{\left(1+\dot r^2\right)^{1/2}}{r^2}\,d\varsigma .\qedhere
\]
\end{proof}

\subsection{The spheres \texorpdfstring{$\Sigma_{\eta,\lambda,\delta}$}{Sigma}}\label{PII-sec:affine}

We now choose the potential. We look for a potential $a$ with the following properties:
\begin{enumerate}[label=\textup{(\alph*)}]
\item It tends to $-1$ at both ends, as for the unit sphere, where $f=\sqrt{1-z^2}$ and $a\equiv-1$. By Lemma~\ref{A-lem:poles}, the poles then have curvature $1$.
\item It is positive on a belt, so that the sphere is nonconvex, by Lemma~\ref{PII-lem:reciprocal}.
\item The mode operators $-\partial_\varsigma^2-n^2a$ have an explicit spectrum for every $n$.
\item The equation $\ddot r+ar=0$ is solvable in elementary functions, so that the profile is explicit.
\end{enumerate}
The P\"oschl--Teller potentials $-1+\eta\operatorname{sech}^2(2\varsigma)$ with $1<\eta<3$ have these properties. Property (c) is Lemma~\ref{A-lem:PT}, and property (d) is Step~1 of the proof of Proposition~\ref{PII-thm:eta-family}.

\begin{definition}\label{PII-def:aeta}
For $0\le\eta<3$, let
\[
\left\{
\begin{aligned}
a_\eta(\varsigma)&=-1+\eta\operatorname{sech}^2(2\varsigma),\\ k_\eta&=\frac{\sqrt{1+\eta}}{2}\in[1/2,1),\\
\delta_\eta^{\max}&=\left(1-k_\eta\right)\frac\pi2\in(0,\pi/4],\\
\phi&=\arctan\left(\sinh2\varsigma\right)\in\left(-\frac\pi2,\frac\pi2\right).
\end{aligned}
\right.
\]
\end{definition}

The angle $\phi$ satisfies
\[
\cos\phi=\operatorname{sech}2\varsigma,\qquad \sin\phi=\tanh2\varsigma,\qquad \frac{d\phi}{d\varsigma}=2\cos\phi .
\]
In particular, $a_\eta=-1+\eta\cos^2\phi$. For $\lambda>0$ and $|\delta|\le\delta_\eta^{\max}$ put
\begin{equation}\label{A-eq:r-eta}
 r_{\eta,\lambda,\delta}=\lambda\,\frac{\cos\left(k_\eta\phi-\delta\right)}{\sqrt{\cos\phi}} .
\end{equation}
For $\eta=0$ one has $k_0=1/2$ and $r_{0,1,0}=\cosh\varsigma$, the reciprocal profile of the unit sphere.

\begin{definition}[The spheres $\Sigma_{\eta,\lambda,\delta}$]\label{PII-def:family}
For $0\le\eta<3$, $\lambda>0$ and $|\delta|<\delta_\eta^{\max}$, the sphere $\Sigma_{\eta,\lambda,\delta}$ is the surface of revolution with reciprocal profile $r_{\eta,\lambda,\delta}$, given by \eqref{def-f-z} and completed by its two poles. We write $\Sigma_{\eta,\lambda}=\Sigma_{\eta,\lambda,0}$.
\end{definition}

The next result shows that these are real-analytic embedded spheres, and that they are all the spheres of revolution with potential $a_\eta$.

\begin{proposition}[The spheres $\Sigma_{\eta,\lambda,\delta}$]\label{PII-thm:eta-family}
Let $0\le\eta<3$.
\begin{enumerate}[label=\textup{(\roman*)}]
\item The positive solutions of $\ddot r+a_\eta r=0$ on $\R$ that tend to $+\infty$ as $\varsigma\to\pm\infty$ are exactly the functions $r_{\eta,\lambda,\delta}$ with $\lambda>0$ and $|\delta|<\delta_\eta^{\max}$. For $|\delta|=\delta_\eta^{\max}$ the function $r_{\eta,\lambda,\delta}$ is positive and tends to $0$ at one end.
\item Let $\lambda>0$ and $|\delta|<\delta_\eta^{\max}$. The profile of $\Sigma_{\eta,\lambda,\delta}$ is
\begin{equation}\label{A-eq:profile-eta}
 z=\frac{\tan\left(k_\eta\phi-\delta\right)+\tan\delta}{2k_\eta\lambda^2},\qquad f^2=\frac{\cos\phi}{\lambda^2\cos^2\left(k_\eta\phi-\delta\right)},
\end{equation}
and $\Sigma_{\eta,\lambda,\delta}$ is a real-analytic embedded sphere whose poles have both principal curvatures equal to $1$.
\item If $1<\eta<3$, the Gauss curvature of $\Sigma_{\eta,\lambda,\delta}$ is negative on the belt $|\phi|<\arccos\left(\eta^{-1/2}\right)$, that is, $|\varsigma|<\frac12\operatorname{arcosh}\left(\sqrt\eta\right)$, vanishes on its two boundary parallels, and is positive outside its closure.
\item If $\delta=0$, then
\[
f(z)^2=\lambda^{-2}f_\eta\left(\lambda^2z\right)^2, \qquad |z|<\lambda^{-2}z_\eta,
\]
where $f_\eta$ and $z_\eta$ are given by Definition~\ref{A1-def:spheres}. So $\Sigma_{\eta,\lambda,0}$ is the sphere $\Sigma_{\eta,\lambda}$ of the Introduction.
\item Let $x$ be a smooth sphere of revolution whose poles have positive Gauss curvature, and assume that, for some choice of the reciprocal variable, its potential is $a_\eta$. Then $x$ is the image of a sphere $\Sigma_{\eta,\lambda,\delta}$ under a translation along the axis.
\end{enumerate}
\end{proposition}

\begin{proof}
\step{1}{The solutions of $\ddot r+a_\eta r=0$.} Since $d\phi/d\varsigma=2\cos\phi>0$, the angle $\phi$ is an increasing function of $\varsigma$ that maps $\R$ onto $\left(-\frac\pi2,\frac\pi2\right)$, with $\phi\to\pm\frac\pi2$ as $\varsigma\to\pm\infty$. Write
\[
 r=(\cos\phi)^{-1/2}\mathsf h(\phi).
\]
As $d/d\varsigma=2\cos\phi\,d/d\phi$, we have
\begin{align*}
 \dot r&=(\cos\phi)^{-1/2}\sin\phi\,\mathsf h+2(\cos\phi)^{1/2}\mathsf h',\\
 \ddot r&=(\cos\phi)^{-1/2}\sin^2\phi\,\mathsf h+2(\cos\phi)^{3/2}\mathsf h+4(\cos\phi)^{3/2}\mathsf h'' ,
\end{align*}
where a prime denotes $d/d\phi$. This gives
\begin{align*}
\ddot r+a_\eta r &=  (\cos\phi)^{-1/2}\sin^2\phi\,\mathsf h+2(\cos\phi)^{3/2}\mathsf h+4(\cos\phi)^{3/2}\mathsf h''\\
&\qquad+\left(-1+\eta\cos^2\phi\right)(\cos\phi)^{-1/2}\mathsf h\\
&=(\cos\phi)^{3/2}\left(4\mathsf h''+(1+\eta)\mathsf h\right).
\end{align*}
Thus $\ddot r+a_\eta r=0$ if and only if $\mathsf h''+k_\eta^2\mathsf h=0$. The solutions of this equation that do not vanish identically are $\mathsf h=\lambda\cos(k_\eta\phi-\delta)$ with $\lambda>0$ and $\delta\in(-\pi,\pi]$.

The function $r$ is positive on $\R$ if and only if $\cos(k_\eta\phi-\delta)>0$ for $|\phi|<\frac\pi2$. As $\phi$ runs over $\left(-\frac\pi2,\frac\pi2\right)$, the number $k_\eta\phi-\delta$ runs over an open interval of length $k_\eta\pi<\pi$ centered at $-\delta\in[-\pi,\pi)$. The cosine is positive on such an interval if and only if the interval is contained in $\left[-\frac\pi2,\frac\pi2\right]$, that is, $-k_\eta\frac\pi2-\delta\ge-\frac\pi2$ and $k_\eta\frac\pi2-\delta\le\frac\pi2$. This means $|\delta|\le\delta_\eta^{\max}$.

If $|\delta|<\delta_\eta^{\max}$, then $\cos(k_\eta\phi-\delta)$ has a positive minimum on $\left[-\frac\pi2,\frac\pi2\right]$, and $r\to+\infty$ as $\phi\to\pm\frac\pi2$. If $\delta=\delta_\eta^{\max}$, then $k_\eta\phi-\delta\to-\frac\pi2$ as $\phi\to-\frac\pi2$. So $\cos(k_\eta\phi-\delta)$ and $\cos\phi$ both have a simple zero at $\phi=-\frac\pi2$, and $r=O\left((\cos\phi)^{1/2}\right)\to0$ as $\varsigma\to-\infty$. The case $\delta=-\delta_\eta^{\max}$ is symmetric. This proves (i).

\step{2}{The profile.} Since $dz/d\varsigma=r^{-2}$ and $d\phi/d\varsigma=2\cos\phi$,
\[
 \frac{dz}{d\phi}=\frac{r^{-2}}{2\cos\phi}=\frac1{2\lambda^2\cos^2\left(k_\eta\phi-\delta\right)} .
\]
Integrating with $z=0$ at $\phi=0$, which is $\varsigma=0$, gives the formula for $z$ in \eqref{A-eq:profile-eta}, and $f^2=r^{-2}$ gives the formula for $f^2$. The function $z$ increases strictly between the finite values $z_\pm$ attained at $\phi=\pm\frac\pi2$.

\step{3}{Analyticity at the poles.} The angle $\phi$ is an analytic function of $z$ with $d\phi/dz=2\lambda^2\cos^2\left(k_\eta\phi-\delta\right)>0$ up to the endpoints. Hence $f^2$ is analytic in $z$ on $[z_-,z_+]$ and positive inside. At $\phi=\pm\frac\pi2$ we have $f^2=0$ and
\[
 \frac{df^2}{dz}=\frac{df^2/d\phi}{dz/d\phi}=\frac{\mp1/\left(\lambda^2\cos^2\left(k_\eta\phi-\delta\right)\right)}{1/\left(2\lambda^2\cos^2\left(k_\eta\phi-\delta\right)\right)}=\mp2 .
\]
Near the north pole, $X^2+Y^2=f^2=2(z_+-z)+O\left((z_+-z)^2\right)$, and the analytic inverse function theorem gives
\[
 z=z_+-\frac12\left(X^2+Y^2\right)+O\left(\left(X^2+Y^2\right)^2\right).
\]
The south pole is analogous. So the poles are analytic points of the surface, with both principal curvatures equal to $1$.

\step{4}{Embeddedness, the sign of $K$, and the formula for $f_\eta$.} Since $z$ is strictly increasing in $\varsigma$, the parallels are disjoint and the sphere is embedded. This proves (ii). By Lemma~\ref{PII-lem:reciprocal} the sign of $K$ is that of $-a_\eta$, and $a_\eta>0$ exactly where $\cos^2\phi=\operatorname{sech}^2(2\varsigma)>1/\eta$. This proves (iii). For $\delta=0$ the formula for $z$ in \eqref{A-eq:profile-eta} gives $\tan\left(k_\eta\phi\right)=2k_\eta\lambda^2z$, so
\[
 \cos^2\left(k_\eta\phi\right)=\frac1{1+4k_\eta^2\lambda^4z^2},\qquad \phi=k_\eta^{-1}\arctan\left(2k_\eta\lambda^2z\right).
\]
Since $4k_\eta^2=1+\eta$, the formula for $f^2$ becomes $f(z)^2=\lambda^{-2}f_\eta\left(\lambda^2z\right)^2$, and $z_\pm=\pm\tan\left(k_\eta\frac\pi2\right)/\left(2k_\eta\lambda^2\right)=\pm\lambda^{-2}z_\eta$. This proves (iv).

\step{5}{Uniqueness.} Let $x$ be as in (v). By Lemma~\ref{A-lem:poles}, $\varsigma$ ranges over $\R$ and $r=1/f\to+\infty$ at both ends. By \eqref{PII-eq:potential}, $r$ is a positive solution of $\ddot r+a_\eta r=0$, so by (i) it is one of the functions $r_{\eta,\lambda,\delta}$ with $|\delta|<\delta_\eta^{\max}$. By \eqref{PII-eq:potential} again, $z$ is determined by $r$ up to an additive constant. This proves (v).
\end{proof}

The bound $\eta<3$ in Proposition~\ref{PII-thm:eta-family} cannot be relaxed.

\begin{remark}[Sharpness of the bound $\eta<3$]\label{A-rem:eta3}
The computation in Step~1 of the proof of Proposition~\ref{PII-thm:eta-family} holds for every $\eta\ge0$, with $k=\sqrt{1+\eta}/2$ in place of $k_\eta$. For $\eta>3$ one has $k>1$, so $k\phi-\delta$ runs over an open interval of length greater than $\pi$, and no solution $\lambda\cos(k\phi-\delta)/\sqrt{\cos\phi}$ is positive on $\R$. For $\eta=3$ one has $k=1$, and the only positive solutions are $\lambda\sqrt{\cos\phi}$, $\lambda>0$, which tend to $0$ at both ends. Since the reciprocal profile of a sphere is positive and, by Lemma~\ref{A-lem:poles}, tends to $+\infty$ at both ends, no sphere of revolution whose poles have positive Gauss curvature has the potential $a_\eta$ with $\eta\ge3$.
\end{remark}

By Proposition~\ref{PII-thm:eta-family} and the affine images of Section~\ref{A-sec:profile}, the potential of $\Sigma_{\eta,\lambda,\delta}$ is $a_\eta$ for every $\lambda$ and $\delta$. So its mode operators are the P\"oschl--Teller operators
\begin{equation}\label{PII-eq:PT}
 H_n(\eta)=-\partial_\varsigma^2-n^2a_\eta=-\partial_\varsigma^2+n^2-\eta n^2\operatorname{sech}^2(2\varsigma),
\end{equation}
which depend neither on $\lambda$ nor on $\delta$.

The phase $\delta$ changes the intrinsic geometry, as the next proposition shows.

\begin{proposition}[Spheres without equatorial symmetry]\label{A-prop:asym}
Let $1<\eta<3$, $\lambda>0$ and $0<|\delta|<\delta_\eta^{\max}$, and put $\phi_0=\arccos\left(\eta^{-1/2}\right)$. The set $\{K=0\}$ of $\Sigma_{\eta,\lambda,\delta}$ consists of the two parabolic parallels $\phi=\pm\phi_0$, of lengths
\[
 \ell_\pm=\frac{2\pi\sqrt{\cos\phi_0}}{\lambda\cos\left(k_\eta\phi_0\mp\delta\right)} ,
\]
and $\ell_+\ne\ell_-$. Consequently, the metric of $\Sigma_{\eta,\lambda,\delta}$ is not isometric to that of any $\Sigma_{\eta',\lambda'}$ with $0\le\eta'<3$ and $\lambda'>0$, and $\Sigma_{\eta,\lambda,\delta}$ has no reflection symmetry in a plane perpendicular to its axis.
\end{proposition}

\begin{proof}
By Lemma~\ref{PII-lem:reciprocal}, $K=0$ exactly where $a_\eta=0$, that is, at $\phi=\pm\phi_0$. The distance to the axis is $R=1/r_{\eta,\lambda,\delta}$, which gives $\ell_\pm=2\pi R(\pm\phi_0)$. Moreover,
\[
 \cos\left(k_\eta\phi_0-\delta\right)-\cos\left(k_\eta\phi_0+\delta\right)=2\sin\left(k_\eta\phi_0\right)\sin\delta\ne0,
\]
since $0<k_\eta\phi_0<\frac\pi2$ and $0<|\delta|<\frac\pi2$. Hence $\ell_+\ne\ell_-$.

An isometry maps $\{K=0\}$ onto $\{K=0\}$ and preserves the lengths of its components. For $\Sigma_{\eta',\lambda'}$ with $\eta'>1$ the profile is even, so the two lengths agree. For $\eta'\le1$ the set $\{K<0\}$ is empty, whereas it is not empty for $\Sigma_{\eta,\lambda,\delta}$. So no isometry exists. Finally, a reflection in a plane perpendicular to the axis would exchange the two parabolic parallels and preserve their lengths.
\end{proof}

\section{The spectral gap of the mode operators}\label{A-sec:gap}

In this section we determine the parameters for which the operators $H_n(\eta)$ of \eqref{PII-eq:PT} have a spectral gap at zero that grows linearly in $n$, which is the hypothesis of Theorem~\ref{A1-thm:criterion}. Lemma~\ref{A-lem:PT} recalls their spectrum, which is explicit. Proposition~\ref{A-thm:gap-class} then expresses the gap as an arithmetic condition on $\sqrt\eta$. Remark~\ref{A-rem:theta} gives its geometric meaning, and Remark~\ref{A-rem:arith-test} gives a computable constant. Section~\ref{A-sec:gap-general} treats potentials whose spectrum is not explicit, and Section~\ref{A-sec:infinitesimal} relates the same operators to infinitesimal bendings.

\subsection{The spectrum and the classification}

The spectrum of $H_n(\eta)$ is classical.

\begin{lemma}[P\"oschl--Teller spectrum]\label{A-lem:PT}
Let $0<\eta<3$ and $n\ge1$, and put
\[
 s_n=\sqrt{1+\eta n^2},\qquad b_j=s_n-1-2j\quad(j=0,1,2,\dots).
\]
The operator $H_n(\eta)$ on $L^2(\R)$ has essential spectrum $[n^2,\infty)$, and its spectrum below $n^2$ consists of the simple eigenvalues
\[
 n^2-b_j^2,\qquad j\ge0,\quad b_j>0 .
\]
\end{lemma}

\begin{proof}
This is classical \cite[Eqs.~(2b), (8b) and~(11), pp.~147--148]{PoschlTeller}, \cite[Problem~39, pp.~99--100]{Flugge}, and we only recall the reduction. In the variable $t=2\varsigma$,
\[
 H_n(\eta)=4L_\nu+n^2,\qquad L_\nu=-\partial_t^2-\nu(\nu+1)\operatorname{sech}^2t,\qquad 2\nu=s_n-1 .
\]
The potential decays exponentially, so the essential spectrum of $L_\nu$ is $[0,\infty)$. With $D_\nu=\partial_t+\nu\tanh t$ one has
\[
 D_\nu^*D_\nu=L_\nu+\nu^2,\qquad D_\nu D_\nu^*=L_{\nu-1}+\nu^2 .
\]
Hence $-\nu^2$ is the lowest eigenvalue of $L_\nu$, with eigenfunction $\operatorname{sech}^\nu t$, which spans the kernel of $D_\nu$, and the other negative eigenvalues of $L_\nu$ are those of $L_{\nu-1}$. Since $L_{\nu-1}\ge0$ when $0<\nu\le1$, induction gives the negative eigenvalues $-(\nu-j)^2$ of $L_\nu$, for the integers $0\le j<\nu$. They are simple, as for every one-dimensional Schr\"odinger operator. Finally, $4(\nu-j)^2=b_j^2$, and the condition $j<\nu$ reads $b_j>0$.
\end{proof}

We single out the modes for which zero is an eigenvalue, and the gap condition of Theorem~\ref{A1-thm:criterion}.

\begin{definition}[Resonant mode, linear gap]\label{A-def:resonant}
Let $0<\eta<3$. The mode $n\ge1$ is \emph{resonant} if $0$ is an eigenvalue of $H_n(\eta)$. The family $H_n(\eta)$, $n\ge1$, has a \emph{linear gap} if there is $c>0$ with
\begin{equation}\label{PIII-eq:U-gap}
 \operatorname{dist}\left(0,\operatorname{spec}H_n(\eta)\right)\ge c\,n\qquad\text{for every }n\ge1 .
\end{equation}
\end{definition}

By Lemma~\ref{A-lem:PT}, the mode $n$ is resonant exactly when $b_j=n$ for some $j\ge0$.

\begin{proposition}[Classification of the linear gap]\label{A-thm:gap-class}
Let $1<\eta<3$.
\begin{enumerate}[label=\textup{(\roman*)}]
\item The family $H_n(\eta)$ has a linear gap if and only if $\sqrt\eta=p/q$ with $p$ and $q$ odd coprime positive integers.
\item If $\sqrt\eta$ is rational, then no mode is resonant.
\item If $\sqrt\eta=p/q$ with $p$ and $q$ coprime positive integers and $p-q$ odd, then along the modes $n=(2l+1)q$, $l\ge0$, the operator $H_n(\eta)$ has an eigenvalue
\[
 E_n=-\frac qp+O\left(n^{-2}\right).
\]
\end{enumerate}
\end{proposition}

\begin{proof}
We use the notation $s_n$ and $b_j$ of Lemma~\ref{A-lem:PT}.

\step{1}{Reduction to the numbers $n-b_j$.} By Lemma~\ref{A-lem:PT}, the essential spectrum is at distance $n^2\ge n$ from $0$, and an eigenvalue below $n^2$ is
\[
 E_j=n^2-b_j^2=\left(n-b_j\right)\left(n+b_j\right).
\]
Since $0<b_j\le s_n-1\le2n$, because $1+3n^2\le(2n+1)^2$, we have $n\le n+b_j\le3n$. So \eqref{PIII-eq:U-gap} holds if and only if there is $c'>0$ with
\begin{equation}\label{A-eq:nbeta}
 \left|n-b_j\right|\ge c'\qquad\text{for all }n\ge1\text{ and all }j\ge0\text{ with }b_j>0 .
\end{equation}

\step{2}{A formula for $n-b_j$.} Put
\[
 e_n=s_n-n\sqrt\eta=\frac1{s_n+n\sqrt\eta},\qquad\text{so that}\qquad0<e_n<\frac1{2n\sqrt\eta} .
\]
Then, for all $n$ and $j$,
\begin{equation}\label{A-eq:exact}
 n-b_j=(1+2j)-n\left(\sqrt\eta-1\right)-e_n .
\end{equation}

\step{3}{Irrational $\sqrt\eta$: the gap fails.} The number $\left(\sqrt\eta-1\right)/2$ is irrational. By Kronecker's theorem \cite[Theorems~438 and~439, pp.~375--376]{HardyWright} its multiples are dense modulo $1$, so there are integers $n_k\to\infty$ and $j_k$ with
\[
 \left|n_k\left(\sqrt\eta-1\right)-\left(1+2j_k\right)\right|\longrightarrow0 .
\]
For large $k$ we have $j_k\ge0$. By \eqref{A-eq:exact} and $e_{n_k}\to0$, we get $n_k-b_{j_k}\to0$. In particular, $b_{j_k}>0$ for large $k$, and \eqref{A-eq:nbeta} fails.

\step{4}{Rational $\sqrt\eta=p/q$ with $p$ and $q$ coprime: an integer numerator.} In this case $e_n<q/(2pn)$, and \eqref{A-eq:exact} reads
\begin{equation}\label{A-eq:M}
 n-b_j=\frac{M_{n,j}}q-e_n,\qquad M_{n,j}=q(1+2j)-(p-q)n\in\mathbb Z .
\end{equation}

\step{5}{The case $p$ and $q$ odd: the bound for large modes.} Then $q(1+2j)$ is odd and $(p-q)n$ is even, so $M_{n,j}$ is odd. If $M_{n,j}\ge1$, then $n-b_j\ge\frac1q-e_n$. If $M_{n,j}\le-1$, then $n-b_j\le-\frac1q$. For $n\ge q^2/p$ we have $e_n<q/(2pn)\le\frac1{2q}$, and in both cases
\[
 \left|n-b_j\right|\ge\frac1{2q}\qquad\text{for all }n\ge\frac{q^2}p .
\]

\step{6}{The case $p-q$ odd: the gap fails.} Let $l\ge0$, $n=(2l+1)q$, and let $j\ge0$ be defined by $1+2j=(2l+1)(p-q)$, which is an odd positive integer. Then $M_{n,j}=0$, so $n-b_j=-e_n$ and $b_j=n+e_n>0$. The corresponding eigenvalue is
\[
 E_n=-e_n\left(2n+e_n\right).
\]
Since $s_n=pn/q+e_n$, we have $2ne_n=2n/\left(2pn/q+e_n\right)=q/p+O\left(n^{-2}\right)$ and $e_n^2=O\left(n^{-2}\right)$. Hence $E_n=-q/p+O\left(n^{-2}\right)$, which proves (iii), and \eqref{PIII-eq:U-gap} fails.

\step{7}{No resonance when $\sqrt\eta$ is rational.} Let $\sqrt\eta=p/q$ and suppose that $b_j=n$. Then $m=n+1+2j\ge2$ is an integer with $m=s_n$, so
\[
 m^2-1=\eta n^2=\left(\frac{pn}q\right)^2 .
\]
An integer that is the square of a rational number is the square of an integer. This is impossible, because $(m-1)^2<m^2-1<m^2$. This proves (ii).

\step{8}{Conclusion.} Steps~3 and~6 show that the linear gap fails unless $\sqrt\eta=p/q$ with $p$ and $q$ odd. Conversely, let $p$ and $q$ be odd. By Step~5, \eqref{A-eq:nbeta} holds for $n\ge q^2/p$ with $c'=\frac1{2q}$. For each of the finitely many modes $n<q^2/p$, only finitely many $j$ satisfy $b_j>0$, and $n-b_j\ne0$ by Step~7. So \eqref{A-eq:nbeta} holds for all $n$, with a smaller $c'>0$. By Step~1 this proves (i).
\end{proof}

\begin{figure}[ht]
\centering
\includegraphics[width=0.78\textwidth]{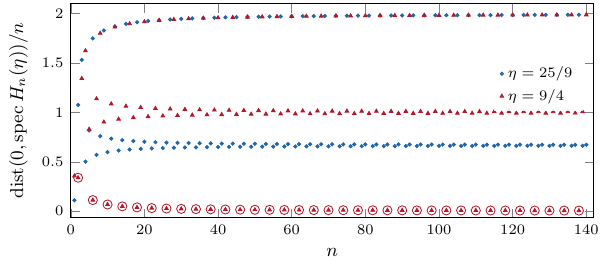}
\caption{The normalized distance $\operatorname{dist}\left(0,\operatorname{spec}H_n(\eta)\right)/n$ for $1\le n\le140$, computed from the spectrum given by Lemma~\ref{A-lem:PT}. For $\eta=25/9=(5/3)^2$ the ratio stays above a positive constant. For $\eta=9/4=(3/2)^2$ the ratio tends to $0$ along the modes $n\equiv2\pmod4$ (circled), where $H_n(\eta)$ has an eigenvalue close to $-q/p=-\frac23$. The figure illustrates Proposition~\ref{A-thm:gap-class}.}
\label{A-fig:gaps}
\end{figure}

Figure~\ref{A-fig:gaps} illustrates the two behaviors of Proposition~\ref{A-thm:gap-class} for $\eta=25/9$ and $\eta=9/4$. The parameters for which the gap holds are dense in $(1,3)$, as noted after Theorem~\ref{A1-thm:C2}.

\subsection{Geometric meaning and resonances}

The arithmetic condition of Proposition~\ref{A-thm:gap-class} is a condition on the asymptotic curves.

\begin{remark}[The angle of the asymptotic curves]\label{A-rem:theta}
Let $x$ be a sphere of revolution as in Section~\ref{A-sec:profile}, with potential $a$, let $s$ be the arclength of the meridian, and let $R=1/r$ be the distance to the axis.

In the meridian--parallel frame the second fundamental form is $k_1\,ds^2+k_2R^2\,d\theta^2$. So on $\{K<0\}=\{a>0\}$ the asymptotic curves satisfy
\[
 \frac{d\theta}{ds}=\pm\frac1R\sqrt{-\frac{k_1}{k_2}} .
\]
By Lemma~\ref{PII-lem:reciprocal}, $k_1=-ak_2^3$ and $d\varsigma/ds=k_2/R$. Hence, along an asymptotic curve,
\[
 d\theta=\pm\sqrt a\,d\varsigma .
\]
If $\{a>0\}$ is an interval $(\varsigma_-,\varsigma_+)$, then
\[
 \Theta=\int_{\varsigma_-}^{\varsigma_+}\sqrt a\,d\varsigma
\]
is the angle about the axis swept by an asymptotic curve between the two parabolic parallels. Following a curve of one family across the belt and returning along a curve of the other family rotates the starting parallel by $2\Theta$.

For $a=a_\eta$ with $1<\eta<3$, the substitution $u=\sinh(2\varsigma)$ gives $a=\left(\tau^2-u^2\right)/\left(1+u^2\right)$ with $\tau=\sqrt{\eta-1}$, and then $u=\tau\sin t$ gives
\[
 \Theta=\frac12\int_{-\tau}^{\tau}\frac{\sqrt{\tau^2-u^2}}{1+u^2}\,du
 =\frac12\int_{-\pi/2}^{\pi/2}\left(\frac{1+\tau^2}{1+\tau^2\sin^2t}-1\right)dt
 =\frac{\pi\left(\sqrt\eta-1\right)}2 .
\]
Since $\sqrt\eta-1=2\Theta/\pi$, formula \eqref{A-eq:exact} becomes
\[
 n-b_j=2\left(j+\frac12-\frac{n\Theta}\pi\right)-\frac1{s_n+n\sqrt\eta} .
\]
So the eigenvalues of $H_n(\eta)$ near $0$ are governed by the distance from $n\Theta/\pi$ to $\mathbb Z+\frac12$. The equation $M_{n,j}=0$ of \eqref{A-eq:M} reads $n\Theta=\pi\left(j+\frac12\right)$, which has the form of the quantization rule of Bohr and Sommerfeld \cite[\S48, Eq.~(48.2), p.~171]{LandauLifshitz} for the level $0$ of $-\partial_\varsigma^2-n^2a$.

In terms of $\Theta$, the linear gap holds if and only if $\Theta/\pi=\mathsf A/\mathsf B$ with positive integers $\mathsf A$ and $\mathsf B$, where $\mathsf B$ is odd. Indeed, if $\sqrt\eta=p/q$ with $p$ and $q$ odd, then
\[
 \frac\Theta\pi=\frac{(p-q)/2}q
\]
with $(p-q)/2$ an integer. Conversely, if $\Theta/\pi=\mathsf A/\mathsf B$ with $\mathsf B$ odd, then $\sqrt\eta=\left(\mathsf B+2\mathsf A\right)/\mathsf B$ is a quotient of two odd integers. For example, $\Theta=\pi/3$ for $\Sigma_{25/9}$, $\Theta=\pi/4$ for $\Sigma_{9/4}$, and $\Theta=\pi\left(\sqrt2-1\right)/2$ for $\Sigma_2$.

On the spheres of this paper no asymptotic curve is closed, since each one ends on the two parabolic parallels. The number $\Theta/\pi$ is rational exactly when the broken curves obtained by following the two families alternately close up.
\end{remark}

The resonant parameters can be listed explicitly.

\begin{remark}[Resonant parameters]\label{A-rem:irrational-res}
By Lemma~\ref{A-lem:PT}, the mode $n$ is resonant exactly when $\sqrt{1+\eta n^2}=n+1+2j$ for some integer $j\ge0$, that is,
\begin{equation}\label{A-eq:res}
 \eta=\frac{(n+1+2j)^2-1}{n^2} .
\end{equation}
In particular, such $\eta$ are rational, and no mode is resonant when $\eta$ is irrational, as for $\sqrt\eta=\left(1+\sqrt5\right)/2$. For $j=0$ the formula gives $\eta=1+\frac2n$, which lies in $(1,3)$ for $n\ge2$. The first of these parameters is $\eta=2$, with $n=2$.

The resonant parameters are dense in $(1,3)$. Indeed, let $1<\eta_0<3$, and for $n$ large let $j_n\ge0$ be the integer part of $\left(n\left(\sqrt{\eta_0}-1\right)-1\right)/2$. Then $(n+1+2j_n)/n$ differs from $\sqrt{\eta_0}$ by at most $2/n$, so the resonant parameters $\eta_n=\left((n+1+2j_n)^2-1\right)/n^2$ tend to $\eta_0$.

Thus, in the family $\eta\mapsto\Sigma_{\eta,\lambda,\delta}$, $1<\eta<3$, the spheres that are not infinitesimally rigid correspond to a countable dense set of rational parameters (Proposition~\ref{A-prop:infinitesimal}), and the spheres of Theorem~\ref{A1-thm:C2} to another countable dense set, disjoint from it.
\end{remark}

When $\eta$ is rational and $\sqrt\eta$ is irrational, resonances occur in infinitely many modes.

\begin{proposition}[Infinitely many resonant modes]\label{A-prop:pell}
Let $\eta=P/Q\in(1,3)$ be rational, with $P,Q$ coprime positive integers, and with $\sqrt\eta$ irrational.
\begin{enumerate}[label=\textup{(\roman*)}]
\item For every solution $(X,Y)$ in positive integers of
\[
 X^2-PQ\,Y^2=1
\]
with $Y$ even, the mode $n=QY$ is resonant, with $\sqrt{1+\eta n^2}=X$.
\item There are infinitely many such solutions. Hence infinitely many modes are resonant.
\item For $\eta=2$ the resonant modes are exactly the integers $n_k$, $k\ge1$, defined by
\[
 n_k=\frac{\left(3+2\sqrt2\right)^k-\left(3-2\sqrt2\right)^k}{2\sqrt2},\qquad k\ge1 .
\]
The first of them is $n_1=2$.
\end{enumerate}
\end{proposition}

Together with Remark~\ref{A-rem:irrational-res} and Proposition~\ref{A-thm:gap-class}(ii), the proposition gives the number of resonant modes for every $\eta\in(1,3)$: it is zero when $\eta$ is irrational, infinite when $\eta$ is rational and $\sqrt\eta$ is irrational, and zero when $\sqrt\eta$ is rational.

\begin{proof}
\step{1}{A criterion for resonance.} By Remark~\ref{A-rem:irrational-res}, the mode $n$ is resonant if and only if $1+\eta n^2=m^2$ for an integer $m$ such that $m-n-1$ is even and nonnegative.

\step{2}{Proof of (i).} Let $(X,Y)$ be a solution with $Y$ even, and put $n=QY$. Then
\[
 1+\eta n^2=1+\frac PQ\,(QY)^2=1+PQ\,Y^2=X^2 .
\]
Since $Y$ is even, $X^2$ is odd, so $X$ is odd. Since $n$ is even, $X-n-1$ is even. Moreover,
\[
 X^2-(n+1)^2=QY\left((P-Q)Y-2\right)\ge0,
\]
because $P>Q$, as $\eta>1$, and $Y\ge2$. So $X-n-1\ge0$, and by Step~1 the mode $n$ is resonant, with $\sqrt{1+\eta n^2}=X$.

\step{3}{Proof of (ii).} Since $P$ and $Q$ are coprime and $\sqrt{P/Q}$ is irrational, $P$ and $Q$ are not both squares, so $D=PQ$ is not a square. By the classical theorem on Pell's equation, $X^2-DY^2=1$ has a solution $(X_1,Y_1)$ in positive integers. For $l\ge1$ define the positive integers $X_l$ and $Y_l$ by
\[
 X_l+Y_l\sqrt D=\left(X_1+Y_1\sqrt D\right)^l .
\]
Since $X_{l+1}=X_1X_l+DY_1Y_l$ and $Y_{l+1}=Y_1X_l+X_1Y_l$, both sequences increase strictly. The square
\[
 \left(X_l+Y_l\sqrt D\right)^2=X_l^2+DY_l^2+2X_lY_l\sqrt D
\]
gives the pair $\left(X_l^2+DY_l^2,\,2X_lY_l\right)$, which is a solution because the norm $X^2-DY^2$ is multiplicative. Its second entry is even and increases strictly with $l$. By (i), the modes $n=2QX_lY_l$, $l\ge1$, are distinct and resonant.

\step{4}{Proof of (iii).} Let $\eta=2$, so that $P=2$ and $Q=1$. If the mode $n$ is resonant, then by Step~1 the pair $(m,n)$ is a solution in positive integers of $m^2-2n^2=1$. Conversely, let $(m,n)$ be such a solution. Then $m$ is odd, so $8$ divides $m^2-1=2n^2$, and $n$ is even. By (i), the mode $n$ is resonant. Hence the resonant modes are the second entries of the solutions of $m^2-2n^2=1$ in positive integers. The smallest of these solutions is $(3,2)$, so, by the classical theorem on Pell's equation, they are given by $m+n\sqrt2=\left(3+2\sqrt2\right)^k$, $k\ge1$. Then $m-n\sqrt2=\left(3-2\sqrt2\right)^k$, and subtracting the two identities gives the stated formula.
\end{proof}

The proof of Proposition~\ref{A-thm:gap-class} also gives an explicit value of the constant in the gap, and it shows that the linear order of the gap cannot be improved.

\begin{remark}[The constant in the gap]\label{A-rem:arith-test}
Let $\sqrt\eta=p/q$ with $p$ and $q$ odd and coprime, and put $N_*=\left\lceil q^2/p\right\rceil$. By Steps~1 and~5 of the proof of Proposition~\ref{A-thm:gap-class}, for $n\ge N_*$ we have $\left|n-b_j\right|\ge\frac1{2q}$ and $n+b_j\ge n$, and the essential spectrum is at distance $n^2\ge n$ from $0$. Hence
\[
 \frac{\operatorname{dist}\left(0,\operatorname{spec}H_n(\eta)\right)}n\ge\frac1{2q}\qquad\text{for }n\ge N_* .
\]
One may therefore take in \eqref{PIII-eq:U-gap}
\[
 c=\min\left\{\frac1{2q},\ \min_{1\le n<N_*}\frac{\operatorname{dist}\left(0,\operatorname{spec}H_n(\eta)\right)}n\right\},
\]
the finitely many quotients being given by Lemma~\ref{A-lem:PT}, including the threshold $n^2$. For example, for $\eta=\frac{25}9$ one has $N_*=2$ and $\frac1{2q}=\frac16$. For the mode $n=1$ one has $s_1=\sqrt{34}/3$, the only eigenvalue below $1$ is $1-(s_1-1)^2=2s_1-s_1^2>\frac1{10}$, and the essential spectrum starts at $1$. So \eqref{PIII-eq:U-gap} holds with $c=\frac1{10}$.

Because of the small modes, the constant $\frac1{2q}$ alone is not admissible in general: for $\sqrt\eta=\frac{19}{11}$ and $n=1$ one has $s_1=\sqrt{482}/11$, and the eigenvalue $2s_1-s_1^2$ of $H_1(\eta)$ is less than $\frac1{121}<\frac1{22}$.

The gap is never better than linear. Let $\sqrt\eta=p/q$ with $p$ and $q$ coprime positive integers, fix $n_0\ge1$, $j_0\ge0$, and put $M_0=M_{n_0,j_0}$ in the notation of \eqref{A-eq:M}. Then $M_{n,j}=M_0$ for
\[
 n=n_0+2ql,\qquad j=j_0+(p-q)l,\qquad l\ge0,
\]
and $b_j=n-M_0/q+e_n>0$ for $l$ large. Along these modes $H_n(\eta)$ has the eigenvalue
\[
 \left(n-b_j\right)\left(n+b_j\right)=\left(\frac{M_0}q-e_n\right)\left(2n-\frac{M_0}q+e_n\right),
\]
of absolute value at most $2|M_0|n/q+O(1)$. Thus $\operatorname{dist}\left(0,\operatorname{spec}H_n(\eta)\right)\le Cn$ along an arithmetic progression of modes, in contrast with the bound $H_n(\eta)\ge(1-\eta)n^2$ of the convex case $\eta<1$.

When $p$ and $q$ are odd this bounds the best constant in \eqref{PIII-eq:U-gap}. Since $\gcd(p-q,2q)=2$, the equation $q(1+2j)-(p-q)n=1$ has solutions with $n$ and $j$ arbitrarily large. Taking $M_0=1$ above gives eigenvalues $E_n$ with $|E_n|/n\to2/q$. Hence every constant in \eqref{PIII-eq:U-gap} satisfies $c\le2/q$.
\end{remark}

\subsection{The linear gap for general potentials}\label{A-sec:gap-general}

The classification of Proposition~\ref{A-thm:gap-class} uses the explicit spectrum of the operators $H_n(\eta)$. We now show that it depends only on the angle $\Theta$ of Remark~\ref{A-rem:theta} and on the absence of resonant modes. For a sphere of revolution with potential $a$ we write
\[
 H_n(a)=-\partial_\varsigma^2-n^2a,\qquad n\ge1,
\]
and, as in Definition~\ref{A-def:resonant}, we say that the mode $n$ is \emph{resonant} if $0$ is an eigenvalue of $H_n(a)$, and that the family $H_n(a)$ has a \emph{linear gap} if there is $c>0$ with
\begin{equation}\label{A-eq:gap-general}
 \operatorname{dist}\left(0,\operatorname{spec}H_n(a)\right)\ge c\,n\qquad\text{for every }n\ge1 .
\end{equation}
This is the hypothesis of Theorem~\ref{A1-thm:criterion}.

\begin{proposition}[The linear gap and the angle $\Theta$]\label{A-prop:gap-general}
Let $x$ be a smooth embedded sphere of revolution $\left(f(z)\cos\theta,f(z)\sin\theta,z\right)$ with $f>0$ on $(z_-,z_+)$, completed by its two poles, at which the Gauss curvature is positive, and let $a$ be its potential. Assume that there are $\varsigma_-<\varsigma_+$ such that
\[
 a>0\ \text{ on }(\varsigma_-,\varsigma_+),\qquad a<0\ \text{ outside }[\varsigma_-,\varsigma_+],\qquad \dot a(\varsigma_-)>0>\dot a(\varsigma_+),
\]
and let
\[
 \Theta=\int_{\varsigma_-}^{\varsigma_+}\sqrt a\,d\varsigma .
\]
Then the family $H_n(a)$ has a linear gap if and only if the following two conditions hold:
\begin{enumerate}[label=\textup{(\roman*)}]
\item $\Theta/\pi=\mathsf A/\mathsf B$ with positive integers $\mathsf A$ and $\mathsf B$, where $\mathsf B$ is odd.
\item No mode $n\ge1$ is resonant.
\end{enumerate}
Moreover, if \textup{(i)} holds, then only finitely many modes can be resonant.
\end{proposition}

In geometric terms, the hypothesis says that the Gauss curvature is negative on a single belt and positive outside its closure, and that the potential has simple zeros on the two parabolic parallels that bound the belt.

The mode $n=1$ is never resonant, so \textup{(ii)} is a condition on the modes $n\ge2$. Indeed, for $n=1$ equation \eqref{A-eq:CV4} reads $\gamma''=0$, so by Lemma~\ref{A-lem:liouville} the solutions of $H_1(a)\psi=0$ are $\psi=\left(c_1+c_2z\right)/f$ with constants $c_1$ and $c_2$. Since $f\to0$ at the poles, which correspond to $\varsigma\to\pm\infty$ by Lemma~\ref{A-lem:poles}, a solution in $L^2(\R)$ satisfies $c_1+c_2z_+=c_1+c_2z_-=0$, and it vanishes identically.

\begin{proof}
Put $\hbar=1/n$ and
\[
 P_\hbar=-\hbar^2\partial_\varsigma^2-a,\qquad\text{so that}\qquad H_n(a)=n^2P_{1/n} .
\]
We apply to $P_\hbar$ the form of the quantization rule of Bohr and Sommerfeld proved in \cite[Theorem~4.1, p.~1061]{Yafaev2011}, with the potential $-a$ and at the energy $0$.

\step{1}{The hypotheses of the quantization rule.} The function $a$ is smooth on $\R$, since $a=f^3f''$ is smooth on $(z_-,z_+)$ and $\varsigma$ is a smooth function of $z$ with positive derivative. By Lemma~\ref{A-lem:poles}, $a\to-1/\kappa_\pm^2$ as $\varsigma\to\pm\infty$, where $\kappa_\pm^2>0$ are the Gauss curvatures at the two poles. Hence
\[
 \liminf_{|\varsigma|\to\infty}\left(-a\right)=\min\left\{\kappa_+^{-2},\kappa_-^{-2}\right\}>0 .
\]
By hypothesis the equation $a=0$ has exactly the two solutions $\varsigma_\pm$, which are simple zeros, with $-a<0$ between them and $-a>0$ outside $[\varsigma_-,\varsigma_+]$. This is \cite[Assumption~2.2]{Yafaev2011} at the energy $0$.

It remains to control the derivatives of $a$ at infinity. Near the pole $z_+$, put $\rho=f^2$. By \eqref{A-eq:a-pole}, $a$ is a smooth function of $\rho$ on an interval $[0,\rho_1]$, and by the proof of Lemma~\ref{A-lem:poles}, $d\rho/d\varsigma=-\rho/G'(\rho)$ with $G'>0$ on $[0,\rho_1]$. Therefore
\[
 \dot a=-\frac{\rho}{G'(\rho)}\,\frac{da}{d\rho},\qquad
 \ddot a=\frac{\rho}{G'(\rho)}\,\frac{d}{d\rho}\left(\frac{\rho}{G'(\rho)}\,\frac{da}{d\rho}\right),
\]
so that $|\dot a|+|\ddot a|\le C\rho$ with a constant $C$. Since $f\,e^{\varsigma/\kappa_+}$ has a positive limit, $\rho\le Ce^{-2\varsigma/\kappa_+}$, and $\dot a$ and $\ddot a$ decay exponentially as $\varsigma\to+\infty$. The same holds as $\varsigma\to-\infty$. Since $-a$ has positive limits at $\pm\infty$, this implies \cite[Assumption~2.1]{Yafaev2011}, as observed after that assumption.

\step{2}{The quantization rule.} For $E$ near $0$ let
\[
 \Theta(E)=\int_{\{a>-E\}}\sqrt{E+a}\,d\varsigma,\qquad\text{so that}\qquad\Theta(0)=\Theta .
\]
By \cite[Formula~(4.7)]{Yafaev2011}, the function $\Theta(E)$ is of class $C^1$ near $0$ and
\[
 \Theta'(E)=\frac12\int_{\{a>-E\}}\frac{d\varsigma}{\sqrt{E+a}}>0 .
\]
Hence there are constants $E_*\in\left(0,\min\left\{\kappa_+^{-2},\kappa_-^{-2}\right\}\right)$ and $C_*\ge1$ such that $1/C_*\le\Theta'(E)\le C_*$ for $|E|<E_*$. Then
\begin{equation}\label{A-eq:Theta-bilipschitz}
 \frac{|E|}{C_*}\le\left|\Theta(E)-\Theta\right|\le C_*\,|E|\qquad\text{for }|E|<E_* .
\end{equation}
The essential spectrum of $P_\hbar$ is contained in $\left[\min\left\{\kappa_+^{-2},\kappa_-^{-2}\right\},\infty\right)$, so the spectrum of $P_\hbar$ in $(-E_*,E_*)$ consists of eigenvalues.

After decreasing $E_*$ and increasing $C_*$, \cite[Theorem~4.1 and Remark~4.3]{Yafaev2011} give an integer $N_0\ge1$ such that the following hold for $\hbar=1/n$ with $n\ge N_0$:
\begin{enumerate}[label=\textup{(\alph*)}]
\item If $E\in(-E_*,E_*)$ is an eigenvalue of $P_\hbar$, then there is an integer $j$ with
\[
 \left|\Theta(E)-\pi\left(j+\tfrac12\right)\hbar\right|\le C_*\hbar^2 .
\]
\item For every integer $j$ with $\left|\pi\left(j+\frac12\right)\hbar-\Theta\right|\le\pi\hbar$ there is an eigenvalue $E\in(-E_*,E_*)$ of $P_\hbar$ that satisfies the same inequality.
\end{enumerate}

\step{3}{Two-sided bound for the distance to the spectrum.} For $n\ge1$ let
\[
 \Delta_n=\operatorname{dist}\left(\frac{n\Theta}\pi,\ \mathbb Z+\frac12\right)\in\left[0,\tfrac12\right] .
\]
We claim that, for $n\ge N_0$,
\begin{equation}\label{A-eq:two-sided}
 \min\left\{E_*n^2,\ \frac{\pi\Delta_nn-C_*}{C_*}\right\}\le\operatorname{dist}\left(0,\operatorname{spec}H_n(a)\right)\le C_*\left(\pi\Delta_nn+C_*\right).
\end{equation}
Since $\operatorname{spec}H_n(a)=n^2\operatorname{spec}P_{1/n}$, it is enough to prove, with $\hbar=1/n$,
\[
 \min\left\{E_*,\ \frac{\pi\Delta_n\hbar-C_*\hbar^2}{C_*}\right\}\le\operatorname{dist}\left(0,\operatorname{spec}P_\hbar\right)\le C_*\left(\pi\Delta_n\hbar+C_*\hbar^2\right).
\]
For the lower bound, let $E\in(-E_*,E_*)$ belong to the spectrum of $P_\hbar$. It is an eigenvalue, and with $j$ as in (a),
\[
 \left|\Theta(E)-\Theta\right|\ge\left|\Theta-\pi\left(j+\tfrac12\right)\hbar\right|-C_*\hbar^2=\pi\hbar\left|\frac{n\Theta}\pi-\left(j+\tfrac12\right)\right|-C_*\hbar^2\ge\pi\Delta_n\hbar-C_*\hbar^2 .
\]
By \eqref{A-eq:Theta-bilipschitz}, $|E|\ge\left(\pi\Delta_n\hbar-C_*\hbar^2\right)/C_*$. For the upper bound, choose an integer $j$ with $\left|n\Theta/\pi-\left(j+\frac12\right)\right|=\Delta_n\le\frac12$. Then $\left|\pi\left(j+\frac12\right)\hbar-\Theta\right|=\pi\Delta_n\hbar\le\pi\hbar$, and (b) gives an eigenvalue $E\in(-E_*,E_*)$ with
\[
 \left|\Theta(E)-\Theta\right|\le\pi\Delta_n\hbar+C_*\hbar^2 .
\]
By \eqref{A-eq:Theta-bilipschitz}, $|E|\le C_*\left(\pi\Delta_n\hbar+C_*\hbar^2\right)$. This proves \eqref{A-eq:two-sided}.

\step{4}{Conditions \textup{(i)} and \textup{(ii)} imply the linear gap.} Let $\Theta/\pi=\mathsf A/\mathsf B$ as in (i). For integers $n\ge1$ and $k$,
\[
 \frac{n\mathsf A}{\mathsf B}-\left(k+\frac12\right)=\frac{2n\mathsf A-(2k+1)\mathsf B}{2\mathsf B},
\]
and the numerator is an odd integer, because $\mathsf B$ is odd. Hence $\Delta_n\ge1/(2\mathsf B)$ for every $n$. By \eqref{A-eq:two-sided} there is $N_1\ge N_0$ such that
\[
 \operatorname{dist}\left(0,\operatorname{spec}H_n(a)\right)\ge\frac{\pi n}{4\mathsf BC_*}\qquad\text{for }n\ge N_1 .
\]
In particular, no mode $n\ge N_1$ is resonant, which is the last assertion of the proposition. For $n<N_1$, condition \textup{(ii)} says that $0$ is not an eigenvalue of $H_n(a)$. Since the essential spectrum of $H_n(a)$ is contained in $\left[n^2\min\left\{\kappa_+^{-2},\kappa_-^{-2}\right\},\infty\right)$, the point $0$ is not in the spectrum, which is closed, so $\operatorname{dist}\left(0,\operatorname{spec}H_n(a)\right)>0$. Taking the minimum over these finitely many modes gives \eqref{A-eq:gap-general}.

\step{5}{The linear gap implies \textup{(i)} and \textup{(ii)}.} Assume \eqref{A-eq:gap-general}. Then \textup{(ii)} holds. By the upper bound in \eqref{A-eq:two-sided}, $c\,n\le C_*\left(\pi\Delta_nn+C_*\right)$ for $n\ge N_0$, and therefore
\begin{equation}\label{A-eq:Delta-liminf}
 \liminf_{n\to\infty}\Delta_n\ge\frac c{\pi C_*}>0 .
\end{equation}
If $\Theta/\pi$ were irrational, then by Kronecker's theorem \cite[Theorems~438 and~439, pp.~375--376]{HardyWright} there would be integers $n_l\to\infty$ with $\Delta_{n_l}\to0$, which contradicts \eqref{A-eq:Delta-liminf}. So $\Theta/\pi=\mathsf A/\mathsf B$ with $\mathsf A$ and $\mathsf B$ coprime positive integers. If $\mathsf B$ were even, then $\mathsf A$ would be odd, and for $n=(2l+1)\mathsf B/2$, $l\ge0$, the number $n\Theta/\pi=(2l+1)\mathsf A/2$ would belong to $\mathbb Z+\frac12$. Then $\Delta_n=0$ for infinitely many $n$, which again contradicts \eqref{A-eq:Delta-liminf}. Hence $\mathsf B$ is odd, and \textup{(i)} holds.
\end{proof}

\begin{remark}[Agreement with the explicit family]\label{A-rem:gap-general-check}
For $a=a_\eta$ with $1<\eta<3$, Remark~\ref{A-rem:theta} gives $\Theta/\pi=\left(\sqrt\eta-1\right)/2$, and it shows that condition \textup{(i)} holds if and only if $\sqrt\eta$ is a quotient of two odd positive integers. By Proposition~\ref{A-thm:gap-class}\textup{(ii)} no mode is resonant when $\sqrt\eta$ is rational. So Proposition~\ref{A-prop:gap-general} is consistent with Proposition~\ref{A-thm:gap-class}\textup{(i)}. The bound \eqref{A-eq:two-sided} is also consistent with Proposition~\ref{A-thm:gap-class}\textup{(iii)}: if $\sqrt\eta=p/q$ with $p$ and $q$ coprime positive integers and $p-q$ odd, then $\Delta_n=0$ along the modes $n=(2l+1)q$, and $H_n(\eta)$ has an eigenvalue that stays bounded.
\end{remark}

\begin{corollary}[Local rigidity beyond the explicit family]\label{A-cor:gap-general}
Let $x$ be a sphere of revolution as in Proposition~\ref{A-prop:gap-general}. If conditions \textup{(i)} and \textup{(ii)} of that proposition hold, then every isometric immersion of class $C^{1,1}$ of the metric of $x$ that is close enough to $x$ in the $C^{1,1}$ topology is congruent to $x$. In particular, $x$ admits no nontrivial flex.
\end{corollary}

\begin{proof}
By Proposition~\ref{A-prop:gap-general} the hypothesis of Theorem~\ref{A1-thm:criterion} holds.
\end{proof}

By Remark~\ref{A-rem:theta}, condition \textup{(i)} says that an asymptotic curve sweeps an angle $\pi\mathsf A/\mathsf B$, with $\mathsf B$ odd, between the two parabolic parallels. Condition \textup{(ii)} is the criterion of Cohn-Vossen for infinitesimal rigidity, and under \textup{(i)} it involves only finitely many modes. The number of these modes depends on the constants of the quantization rule and is not explicit.

\subsection{Infinitesimal bendings}\label{A-sec:infinitesimal}
By Lemma~\ref{A-lem:modal} and \eqref{A-eq:liouville}, the mode operators $-\partial_\varsigma^2-n^2a$ are the modal equations of Cohn-Vossen written in the reciprocal variable. The next proposition characterizes infinitesimal rigidity by them.

\begin{proposition}[Infinitesimal rigidity]\label{A-prop:infinitesimal}
Let $x$ be a smooth embedded sphere of revolution $\left(f(z)\cos\theta,f(z)\sin\theta,z\right)$, completed by its two poles, at which the Gauss curvature is positive, and let $a$ be its potential. Then $x$ admits a nontrivial infinitesimal bending of class $C^2$ if and only if $0$ is an eigenvalue of $-\partial_\varsigma^2-n^2a$, acting in $L^2(\R)$, for some integer $n\ge2$. Consequently:
\begin{enumerate}[label=\textup{(\roman*)}]
\item Every sphere that satisfies the hypotheses of Theorem~\ref{A1-thm:criterion}, in particular every sphere of Theorem~\ref{A1-thm:C2}, is infinitesimally rigid.
\item If $0<\eta<3$ and some mode $n\ge1$ of $H_n(\eta)$ is resonant, then $\eta>1$, and the spheres $\Sigma_{\eta,\lambda,\delta}$ are real-analytic nonconvex spheres that are not infinitesimally rigid.
\item For every integer $n\ge2$, the function $\operatorname{sech}^{n/2}(2\varsigma)$ lies in the kernel of $H_n\left(1+\frac2n\right)$. The simplest example is $\Sigma_2$, where $\operatorname{sech}(2\varsigma)$ lies in the kernel of $H_2(2)$.
\end{enumerate}
\end{proposition}

\begin{proof}
We use the notation of Section~\ref{A-sec:modal}, with a prime denoting $d/dz$ on functions of $z$ and the derivative on the function $G$ of \eqref{A-eq:G}.

\step{1}{The regular solution at a pole.} Let $n\ge2$. In the variable $f$, a pole is a regular singular point of \eqref{A-eq:CV4} with exponents $1\pm n$ \cite[p.~14]{CohnVossen}. We show that, near each pole, there is a solution
\[
 \gamma^{\mathrm{reg}}=f^{1+n}\left(1+o(1)\right),
\]
unique up to a factor, and that every solution that is not a multiple of it is unbounded, of order $f^{1-n}$.

Near the pole $z_+$ we write $z=z_+-G(\rho)$ with $\rho=f^2$, as in the proof of Lemma~\ref{A-lem:poles}, and we write $\gamma_\rho$ and $\mathcal U_\rho$ for derivatives in $\rho$. In the variable $\rho$, equation \eqref{A-eq:CV4} reads
\[
 \rho^2\gamma_{\rho\rho}-\rho^2\,\frac{G''}{G'}\,\gamma_\rho-\left(n^2-1\right)\left(\frac14+\frac{\rho\,G''}{2G'}\right)\gamma=0 ,
\]
with a regular singular point at $\rho=0$ and exponents $(1\pm n)/2$. Put $\gamma=\rho^{(n+1)/2}\mathcal U$ and $\mathsf m=G''/G'$, which is smooth on $[0,\rho_0)$. The equation becomes
\[
 \rho\,\mathcal U_{\rho\rho}+(n+1)\mathcal U_\rho=\rho\,\mathsf m\,\mathcal U_\rho+\frac{n(n+1)}2\,\mathsf m\,\mathcal U ,
\]
and, multiplied by $\rho^n/G'$, it reads
\[
 \left(\frac{\rho^{n+1}\mathcal U_\rho}{G'}\right)_\rho=\frac{n(n+1)}2\,\frac{\rho^n\,\mathsf m\,\mathcal U}{G'} .
\]
If $\mathcal U$ is of class $C^1$ on $[0,\rho_1]$, the function $\rho^{n+1}\mathcal U_\rho/G'$ vanishes at $\rho=0$, because $G'(0)>0$. Integrating from $0$ to $\rho$ and substituting $t=\rho\tau$ gives
\[
 \mathcal U_\rho(\rho)=\frac{n(n+1)}2\,G'(\rho)\int_0^1\tau^n\,\frac{\mathsf m(\rho\tau)\,\mathcal U(\rho\tau)}{G'(\rho\tau)}\,d\tau .
\]
So a function $\mathcal U$ of class $C^1$ on $[0,\rho_1]$ with $\mathcal U(0)=1$ is a solution if and only if
\[
 \mathcal U(\rho)=1+\frac{n(n+1)}2\int_0^\rho G'(t)\int_0^1\tau^n\,\frac{\mathsf m(t\tau)\,\mathcal U(t\tau)}{G'(t\tau)}\,d\tau\,dt .
\]
The right side is a map of the continuous functions on $[0,\rho_1]$ into themselves whose Lipschitz constant in the uniform norm is at most a constant times $\rho_1$. For $\rho_1$ small it is a contraction, and there is exactly one such $\mathcal U$. The formula for $\mathcal U_\rho$ involves only $\mathcal U$ and smooth coefficients. If $\mathcal U$ is of class $C^l$ on $[0,\rho_1]$, then differentiation under the integral sign shows that $\mathcal U_\rho$ is of class $C^l$ as well. Hence $\mathcal U$ is smooth on $[0,\rho_1]$, by induction. When $G$ is real-analytic, $\mathcal U$ is real-analytic, by the theory of regular singular points. Thus
\[
 \gamma^{\mathrm{reg}}=\rho^{(n+1)/2}\mathcal U(\rho)=f^{n+1}\mathcal U\left(f^2\right).
\]
Equation \eqref{A-eq:CV4} has no term of first order, so the Wronskian of two of its solutions is constant in $z$. Since $dz=-2fG'\left(f^2\right)df$, a second solution is $\gamma^{\mathrm{reg}}\int dz/\left(\gamma^{\mathrm{reg}}\right)^2$, which is of order $f^{n+1}\cdot f^{-2n}=f^{1-n}$ and is unbounded.

\step{2}{The regular solution gives a smooth bending near the pole.} Since $f'=-1/\left(2fG'\left(f^2\right)\right)$, the formulas \eqref{A-eq:alphabeta} with $\gamma_n=\gamma^{\mathrm{reg}}$ give $\beta_n=-in\gamma^{\mathrm{reg}}$ and $\alpha_n=f^nV\left(f^2\right)$, with
\[
 V=-\frac i{2nG'}\left(n(n+1)\mathcal U+2\rho\,\mathcal U_\rho\right)
\]
smooth on $[0,\rho_1]$. Let $w=X+iY=fe^{i\theta}$. Then $(X,Y)$ is a smooth chart of the sphere near the pole. The components of the complex field $e^{in\theta}\left(\alpha_n\,e_z+\beta_n\,e_r+\gamma^{\mathrm{reg}}e_\theta\right)$ along the axes $X$ and $Y$ and along $e_z$ are
\begin{gather*}
 -\frac i2\left[(n-1)w^{n+1}+(n+1)w^{n-1}|w|^2\right]\mathcal U\left(|w|^2\right),\\
 \frac12\left[(1-n)w^{n+1}+(n+1)w^{n-1}|w|^2\right]\mathcal U\left(|w|^2\right),\qquad
 w^nV\left(|w|^2\right).
\end{gather*}
These are smooth functions of $(X,Y)$, and real-analytic ones when the sphere is real-analytic. By Lemma~\ref{A-lem:modal}(iii), the real part of this field is an infinitesimal bending on a punctured neighborhood of the pole, hence, by continuity, on a neighborhood of the pole. Compare \cite[p.~15]{CohnVossen}.

\step{3}{Regularity and square integrability.} Let $\gamma$ be a solution of \eqref{A-eq:CV4} and put $\psi=\gamma/f$. By \eqref{A-eq:liouville}, $\left(-\partial_\varsigma^2-n^2a\right)\psi=0$. By Lemma~\ref{A-lem:poles}, $f\,e^{\varsigma/\kappa_+}$ has a positive limit as $\varsigma\to+\infty$, where $\kappa_+^2$ is the Gauss curvature at the pole $z_+$. By Step~1, if $\gamma$ is a multiple of $\gamma^{\mathrm{reg}}$ near $z_+$, then $\psi=O\left(f^n\right)$ is square integrable near $+\infty$. Otherwise $|\psi|$ is of order $f^{-n}$, and $\psi$ is not square integrable near $+\infty$. The same holds at the pole $z_-$ and at $-\infty$. A solution $\psi\in L^2(\R)$ satisfies $\ddot\psi=-n^2a\psi\in L^2(\R)$, because $a$ is bounded by Lemma~\ref{A-lem:poles}, so it lies in the domain $H^2(\R)$ of $-\partial_\varsigma^2-n^2a$. Thus \eqref{A-eq:CV4} has a nontrivial solution that is a multiple of $\gamma^{\mathrm{reg}}$ near both poles if and only if $0$ is an eigenvalue of $-\partial_\varsigma^2-n^2a$.

\step{4}{Sufficiency.} If $0$ is an eigenvalue for some $n\ge2$, then by Step~3 the corresponding solution $\gamma_n$ of \eqref{A-eq:CV4} is a multiple of $\gamma^{\mathrm{reg}}$ near each pole. By Lemma~\ref{A-lem:modal}(iii) and Step~2 it gives an infinitesimal bending of the whole sphere, which is smooth and in particular of class $C^2$. It is nontrivial by Lemma~\ref{A-lem:rigid}, because its mode of frequency $n\ge2$ does not vanish.

\step{5}{Necessity.} Let $\mathcal Z$ be an infinitesimal bending of class $C^2$ of $x$. By Lemma~\ref{A-lem:modal}, each $\gamma_n$ solves \eqref{A-eq:CV4}, and $\gamma_n$ is bounded because $\mathcal Z$ is bounded. Assume first that $\gamma_n\not\equiv0$ for some $n$ with $|n|\ge2$. Since \eqref{A-eq:CV4} depends on $n$ only through $n^2$, Step~1 applies with $|n|$, and $\gamma_n$ is a multiple of $\gamma^{\mathrm{reg}}$ near each pole. By Step~3, $0$ is an eigenvalue of $-\partial_\varsigma^2-n^2a$. Otherwise $\gamma_n\equiv0$ for all $|n|\ge2$, and \eqref{A-eq:alphabeta} gives $\alpha_n\equiv\beta_n\equiv0$ for these $n$. By Lemma~\ref{A-lem:rigid}, $\mathcal Z$ is trivial on the open surface, and by continuity on the sphere.

\step{6}{The consequences.} (i) Under the hypotheses of Theorem~\ref{A1-thm:criterion}, $0$ is not in the spectrum of $-\partial_\varsigma^2-n^2a$ for any $n\ge1$.

(ii) By Lemma~\ref{A-lem:PT}, a resonance in the mode $n=1$ would require $b_j=1$, that is, $\eta=(2+2j)^2-1\ge3$. So the resonant mode satisfies $n\ge2$, and the first part applies. Moreover, \eqref{A-eq:res} gives $\eta\ge\left((n+1)^2-1\right)/n^2=1+\frac2n>1$. The spheres are real-analytic and nonconvex by Proposition~\ref{PII-thm:eta-family}.

(iii) For $\eta=1+\frac2n$ one has $s_n=\sqrt{1+\eta n^2}=n+1$ and $b_0=n$. So $n^2-b_0^2=0$ is the lowest eigenvalue of $H_n(\eta)$, and by the proof of Lemma~\ref{A-lem:PT} its eigenfunction is $\operatorname{sech}^\nu(2\varsigma)$ with $\nu=(s_n-1)/2=n/2$. One can check the case $n=2$ directly: $\psi=\operatorname{sech}(2\varsigma)$ satisfies $\ddot\psi=4\psi-8\psi^3$, and
\[
 -\ddot\psi-4a_2\psi=-4\psi+8\psi^3+4\psi-8\psi^3=0 .\qedhere
\]
\end{proof}

\begin{remark}[The mode $n=1$]\label{A-rem:n1}
Let $x$ be as in Proposition~\ref{A-prop:infinitesimal}. Then $0$ does not belong to the spectrum of the mode operator $-\partial_\varsigma^2-a$ of frequency $1$. Indeed, for $n=1$ equation \eqref{A-eq:CV4} reads $\gamma''=0$, so by Lemma~\ref{A-lem:liouville} the solutions of $\left(-\partial_\varsigma^2-a\right)\psi=0$ are the functions
\[
 \psi=\frac{c_1+c_2z}f,\qquad c_1,c_2\in\C .
\]
Near the pole $z_+$ the function $z_+-z$ is a positive multiple of $f^2\left(1+O\left(f^2\right)\right)$, and $f$ decays exponentially in $\varsigma$, by Lemma~\ref{A-lem:poles}. If $c_1+c_2z_+\ne0$, then $|\psi|$ is of order $1/f$, and $\psi$ is not square integrable near $+\infty$. If $c_1+c_2z_+=0$, then $\psi=-c_2\left(z_+-z\right)/f$ is of order $f$, and it is square integrable near $+\infty$. The same holds at the pole $z_-$. So a solution in $L^2(\R)$ satisfies $c_1+c_2z_+=c_1+c_2z_-=0$, and it vanishes identically. Thus $0$ is not an eigenvalue. Moreover, $a\to-1/\kappa_\pm^2$ as $\varsigma\to\pm\infty$ by Lemma~\ref{A-lem:poles}, where $\kappa_\pm^2$ are the Gauss curvatures at the poles, so the essential spectrum is $\left[\min\left\{\kappa_+^{-2},\kappa_-^{-2}\right\},\infty\right)$, which does not contain $0$.

Consequently, the hypothesis of Theorem~\ref{A1-thm:criterion} is equivalent to the same linear bound for the modes $n\ge2$ only, with a possibly smaller constant. These are the modes of the criterion of Cohn-Vossen, in agreement with the fact that the modes of frequency $0$ and $\pm1$ carry the trivial bendings (Lemma~\ref{A-lem:rigid}).
\end{remark}

\begin{remark}[Comparison with the classical criteria]\label{A-rem:infinitesimal}
The criterion of Proposition~\ref{A-prop:infinitesimal} is that of Cohn-Vossen \cite[pp.~11 and~15]{CohnVossen} (see also \cite[p.~718]{Trotsenko1980}), written in the reciprocal variable. Cohn-Vossen uses meridians with the same boundary form, namely a square root of the product of the distances to the two endpoints times a positive factor of class $C^2$, after normalizing the height interval \cite[Eq.~(7), p.~15]{CohnVossen}.

Real-analytic closed surfaces of revolution that are not infinitesimally rigid were obtained by Rembs \cite[\S3, pp.~274--276]{Rembs1952}. By a continuity argument, the family of surfaces with meridians
\[
 \left(\varrho^2+z^2\right)^2+2\mathsf c^2\left(\varrho^2-z^2\right)=1-2\mathsf c^2,
\]
where $\varrho$ is the distance to the axis, contains countably many of them, for modes $n$ chosen large and values of the parameter $\mathsf c$ that are not determined. In the families of this paper the resonant parameters are given by the formula \eqref{A-eq:res}, and for $\eta=1+\frac2n$, $n\ge2$, the kernel is the explicit function $\operatorname{sech}^{n/2}(2\varsigma)$. Sabitov gives an explicit real-analytic sphere of revolution with a real-analytic infinitesimal bending of frequency $2$ \cite[\S4, p.~748]{Sabitov2024}. He does not regard the argument of \cite{Rembs1952} as fully convincing, and he objects that \cite{Trotsenko1980} asserts the existence of regular bending fields without specifying the notion of regularity \cite[pp.~745--746]{Sabitov2024}. Parts \textup{(ii)} and \textup{(iii)} of Proposition~\ref{A-prop:infinitesimal} give an independent proof of the existence of real-analytic nonconvex spheres of revolution that are not infinitesimally rigid.
\end{remark}

We can now prove Theorem~\ref{A-thm:pell}.

\begin{proof}[Proof of Theorem~\ref{A-thm:pell}]
By Proposition~\ref{A-prop:infinitesimal}, each resonant mode $n$ gives a nontrivial infinitesimal bending of angular frequency $n$, regular at both poles. In the terminology of \cite[pp.~998 and~1002]{IKS1995} it is a regular fundamental harmonic. It is real-analytic: near the poles by Step~2 of the proof of that proposition, and elsewhere because the coefficients of \eqref{A-eq:CV4} are real-analytic. Bendings of different frequencies are linearly independent modulo the trivial ones. Thus, for every rational $\eta\in(1,3)$ with $\sqrt\eta$ irrational, the spheres $\Sigma_{\eta,\lambda,\delta}$ are real-analytic closed surfaces of revolution, with poles of positive curvature, whose space of infinitesimal bendings of class $C^2$, modulo the trivial ones, has infinite dimension. The simplest one is $\Sigma_2$, with the frequencies $n_k$ of Proposition~\ref{A-prop:pell}(iii).
\end{proof}

The number of independent infinitesimal bendings was a question of Cohn-Vossen \cite{CohnVossen}. Reshetnyak constructed smooth compact surfaces of revolution with an arbitrary finite number of independent infinitesimal bendings \cite[p.~591]{Reshetnyak1962}, and Trotsenko stated the corresponding theorem for analytic surfaces \cite[Theorem~1 and discussion, p.~718]{Trotsenko1980} (see Remark~\ref{A-rem:infinitesimal}). Poznyak proved that a closed surface of revolution with nonparabolic poles and finitely many independent infinitesimal bendings is not rigid to second order, and observed that regular closed surfaces with infinitely many of them would therefore exist if some closed surface of revolution were rigid to second order, which he left open \cite[Theorem~A, p.~179, and Remark~2, p.~184]{Poznyak1959}. His example with a complete system has a singular pole \cite[\S3, pp.~365--366]{Poznyak1957}. The spheres of Theorem~\ref{A-thm:pell} are regular at both poles.

\section{Local uniqueness in classes \texorpdfstring{$C^{1,1}$ and $C^2$}{C1,1 and C2}}\label{PIII-sec:C2-uniqueness}

\subsection{Hypotheses and statements}
Throughout this section $x$ satisfies the hypotheses of Theorem~\ref{A1-thm:criterion}. Thus $x$ is a smooth embedded sphere of revolution $\left(f(z)\cos\theta,f(z)\sin\theta,z\right)$, completed by its two poles, at which the Gauss curvature is positive, and its potential $a=-\ddot r/r$ in the reciprocal variable $\varsigma$ (Sections~\ref{PII-sec:reciprocal} and~\ref{A-sec:profile}) satisfies
\begin{equation}\label{PIII-eq:U-gap-a}
 \operatorname{dist}\left(0,\operatorname{spec}\left(-\partial_\varsigma^2-n^2a\right)\right)\ge c\,n\qquad\text{for every }n\ge1
\end{equation}
for some $c\in(0,1]$. We write $g$ for the induced metric, $S_0$ for the shape operator and $N$ for the unit normal of $x$. Three consequences of these hypotheses are used:
\begin{enumerate}[label=\textup{(H\arabic*)}]
\item\label{PIII-H1} Since the Gauss curvature at the poles is positive, $f^2$, as a function of $z$, has a simple zero at each pole. So $\varsigma=\int dz/f^2$ maps the open meridian onto $\R$.
\item\label{PIII-H2} The principal curvature $k_2$ along the parallels (Lemma~\ref{PII-lem:reciprocal}) is positive on the open meridian. Each pole is an umbilic point, and with the orientation of Lemma~\ref{PII-lem:reciprocal}, $k_2$ tends there to $\sqrt K>0$. So $k_2$ is bounded and has a positive minimum.
\item\label{PIII-H3} The Gauss curvature $K$ is bounded, so $a=-K/k_2^4$ is bounded. We put $A_0=\max\left\{\sup a,0\right\}$.
\end{enumerate}
The spheres $\Sigma_{\eta,\lambda,\delta}$ of Theorem~\ref{A1-thm:C2} satisfy these hypotheses, with $a=a_\eta$, $A_0=\eta-1$ and \eqref{PIII-eq:U-gap-a} given by \eqref{PIII-eq:U-gap}, by Propositions~\ref{PII-thm:eta-family} and~\ref{A-thm:gap-class}. This includes the spheres without equatorial symmetry, since the hypotheses involve only the potential, and the phase $\delta$ does not change it.

The main result of this section is the following.

\begin{theorem}[Local uniqueness in class $C^{1,1}$]\label{PIII-thm:C11-uniqueness}
Let $x$ be a sphere satisfying the hypotheses of Theorem~\ref{A1-thm:criterion}. Then there is $\varepsilon_0>0$ with the following property. Let $\tilde x$ be an isometric immersion of $g$ of class $C^{1,1}$, with unit normal $\tilde N$ and shape operator $S$ computed with $\tilde N$, such that
\[
 \sup\left|\tilde N-N\right|<2\qquad\text{and}\qquad\left\|S-S_0\right\|_{L^\infty}<\varepsilon_0 .
\]
Then
\[
 \tilde x=A\circ x+\mathsf d\qquad\text{for some }A\in SO(3)\text{ and }\mathsf d\in\R^3 .
\]
In particular, there is a neighborhood of $x$ in the $C^{1,1}$ topology such that every isometric immersion of $g$ of class $C^{1,1}$ in that neighborhood is congruent to $x$.
\end{theorem}

The last assertion follows from the first. Closeness in the $C^{1,1}$ topology, that is, in the norm of $W^{2,\infty}$, gives both hypotheses: the unit normal, taken with the orientation of $N$, depends on first derivatives, and the second fundamental form $\widetilde{\II}_{ij}=\ip{\partial_i\partial_j\tilde x}{\tilde N}$ on second derivatives, whose $L^\infty$ norm is controlled by the $W^{2,\infty}$ norm in every chart. The proof of the first assertion occupies Sections~\ref{PIII-sec:C11short}--\ref{PIII-sec:polar}. We first record its consequences, which complete the proof of Theorem~\ref{A1-thm:criterion} and of Theorem~\ref{A1-thm:C2}.

\begin{corollary}[Local uniqueness in class $C^2$]\label{PIII-thm:C2-uniqueness}
Let $x$ be as in Theorem~\ref{PIII-thm:C11-uniqueness}. Then there is a neighborhood of $x$ in the $C^2$ topology such that every isometric immersion of $g$ of class $C^2$ in that neighborhood is congruent to $x$.
\end{corollary}
\begin{proof}
An immersion of class $C^2$ is of class $C^{1,1}$, and $C^2$-closeness implies $C^{1,1}$-closeness.
\end{proof}

\begin{corollary}[Flexes of spheres with a linear gap]\label{PIII-cor:C11-flex}\label{PIII-cor:C2-euler}
Let $x$ be as in Theorem~\ref{PIII-thm:C11-uniqueness}, and let $x_t$, with $t$ in an interval containing $0$, be isometric immersions of $g$ of class $C^{1,1}$, depending continuously on $t$ in the $C^{1,1}$ topology, with $x_0=x$. Then
\[
 x_t=A_t\circ x+\mathsf d_t\qquad\text{with }A_t\in SO(3)\text{ and }\mathsf d_t\in\R^3
\]
for every $t$. In particular, $x$ admits no nontrivial flex.
\end{corollary}
\begin{proof}
Let $\mathcal T$ be the set of parameters $t$ for which $x_t=A\circ x+\mathsf d$ with $A\in SO(3)$ and $\mathsf d\in\R^3$. It contains $0$.

The set $\mathcal T$ is open. Indeed, let $t_1\in\mathcal T$, with $x_{t_1}=A_{t_1}\circ x+\mathsf d_{t_1}$. For $t$ near $t_1$ the immersion $A_{t_1}^{-1}\circ\left(x_t-\mathsf d_{t_1}\right)$ is an isometric immersion of $g$ that is $C^{1,1}$-close to $x$. By Theorem~\ref{PIII-thm:C11-uniqueness} it is congruent to $x$ by a rotation and a translation, and hence so is $x_t$.

The set $\mathcal T$ is closed. Indeed, let $t_k\to t_*$ with $x_{t_k}=A_k\circ x+\mathsf d_k$ and $A_k\in SO(3)$. By compactness of $SO(3)$ a subsequence of $A_k$ converges to some $A\in SO(3)$, and $\mathsf d_k=x_{t_k}(p_0)-A_kx(p_0)$ converges for a fixed point $p_0$. Hence $x_{t_*}=A\circ x+\mathsf d$.

Since the parameter interval is connected, $\mathcal T$ is the whole interval. Finally, a flex in the sense of Definition~\ref{A1-def:flex} is a family of this kind.
\end{proof}

\subsection{Outline of the proof}\label{PIII-sec:outline}

The proof of Theorem~\ref{PIII-thm:C11-uniqueness} makes precise the four steps of Section~\ref{A1-sec:proofs}, and it rests on two results, Proposition~\ref{PIII-prop:reduction} and Lemma~\ref{PIII-lem:U-inverse}. For a competitor $\tilde x$ with $\varepsilon=\left\|S-S_0\right\|_{L^\infty}$ small, Proposition~\ref{PIII-prop:reduction} builds from $S-S_0$ a field $Y$ with values in $\C^2$, defined on $\R\times\mathbb S^1$ in the reciprocal variable $\varsigma$ of \eqref{A-eq:reciprocal} and in an angle $\zeta$ on the parallels. The field $Y$ vanishes only if $S=S_0$, and its Fourier coefficients $Y_m$ in $\zeta$ satisfy
\begin{equation}\label{PIII-eq:outline-modal}
 \partial_\varsigma Y_m=m\begin{pmatrix}0&1\\-a&0\end{pmatrix}Y_m+F_m\qquad\text{for every }m\in\mathbb Z,
\end{equation}
where $a$ is the potential of $x$, and the source $F$ satisfies
\begin{equation}\label{PIII-eq:outline-est}
 \left\|F\right\|\le C\varepsilon\left\|Y\right\|,\qquad\left\|Y_0\right\|\le C\varepsilon^2\left\|Y\right\| ,
\end{equation}
with the norms of $L^2(d\varsigma\,d\zeta)$ and $L^2(d\varsigma)$. Lemma~\ref{PIII-lem:U-inverse} does not involve $\tilde x$. It uses only the linear gap \eqref{PIII-eq:U-gap-a}, and it gives $\left\|Y_m\right\|\le\left(C_0/c\right)\left\|F_m\right\|$ for every $m\ne0$, with a constant independent of $m$. Summing over $m$, we obtain $\left\|Y\right\|\le C\left(\varepsilon/c+\varepsilon^2\right)\left\|Y\right\|$. So $Y=0$ for $\varepsilon$ small, and then $S=S_0$. The first estimate in \eqref{PIII-eq:outline-est} bounds $F$ by $Y$ itself, without derivatives of $Y$, and this is what the absorption requires. By Section~\ref{A1-sec:proofs}, the inverse in Lemma~\ref{PIII-lem:U-inverse} is bounded uniformly in $m$ but gains no derivative in $\zeta$. A source bounded only in terms of $\partial_\zeta Y$ could not be absorbed, and would lead to a Nash--Moser iteration.

\begin{figure}[ht]
\centering
\includegraphics[width=\textwidth]{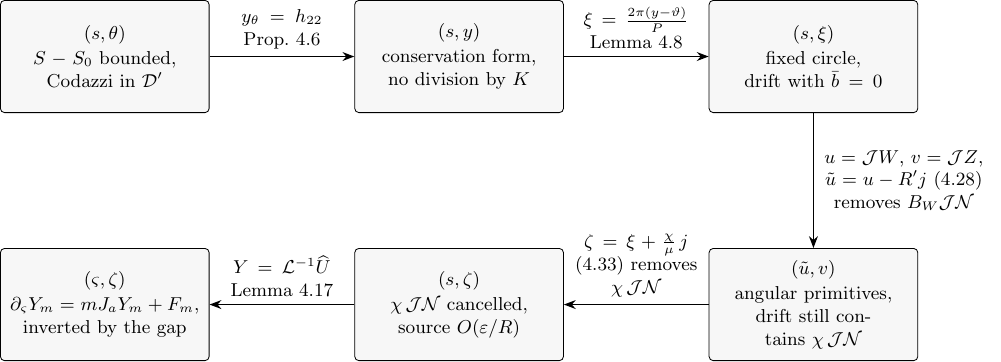}
\caption{The successive variables in the proof of Theorem~\ref{PIII-thm:C11-uniqueness}, with what each step achieves. The two cancellations are those of \eqref{PIII-eq:U-tilde} and \eqref{PIII-eq:U-sigma}, and the spectral gap enters only in the last box, through Lemma~\ref{PIII-lem:U-inverse}. The angular mean of $W$, which the primitives do not see, is controlled separately by Lemmas~\ref{PIII-lem:U-frame} and~\ref{PIII-lem:U-meanW}.}
\label{A-fig:scheme}
\end{figure}

The field $Y$ is reached through a chain of changes of unknowns, each followed by estimates. The size of the unknowns is measured by the sectional $L^2$ norm $\mathfrak p$ of their angular primitives (Definition~\ref{PIII-def:uv}), and the goal is a source bounded by $C\left(\varepsilon/R\right)\mathfrak p$. The chain is the following:
\begin{enumerate}[label=\textup{(\arabic*)}]
\item Proposition~\ref{PIII-prop:C2-reciprocal} writes the Gauss--Codazzi equations of $\tilde x$ in conservation form, in reciprocal coordinates adapted to $\tilde x$, and Lemma~\ref{PIII-lem:circle} moves them to a circle of fixed period. The unknowns are two fields of size $\varepsilon$ that vanish when $\tilde x=x$ (Definition~\ref{PIII-def:WZ}).
\item Lemma~\ref{PIII-lem:U-regularity} gives the equations of the angular primitives of these fields. All their terms are linear in the primitives or bounded by $C\left(\varepsilon/R\right)\mathfrak p$, except the primitive of a quadratic expression, which is of size $\varepsilon^2$ but not proportional to $\mathfrak p$.
\item Lemma~\ref{PIII-lem:U-j} writes this quadratic term as a transport derivative of a quadratic primitive $j$, up to terms bounded by $C\left(\varepsilon/R\right)\mathfrak p$. In the first cancellation, Proposition~\ref{PIII-prop:first}, correcting the first primitive by a multiple of $j$ removes the quadratic term.
\item The same quadratic term appears in the drift of the transport equations. In the second cancellation, Proposition~\ref{PIII-prop:second}, a change of angle built from $j$ removes it. The resulting system is the linearization of the Gauss--Codazzi system at $S_0$ (Remark~\ref{PIII-rem:linear}), up to a source bounded by $C\left(\varepsilon/R\right)\mathfrak p$.
\item Lemma~\ref{PIII-lem:conj} conjugates this linear system, mode by mode, to \eqref{PIII-eq:outline-modal}, and Definition~\ref{PIII-def:Y} defines $Y$.
\end{enumerate}
The primitives do not see the angular mean of the unknowns, and Lemma~\ref{PIII-lem:U-inverse} does not cover the mode $m=0$. The mean is controlled by the periodicity of the frame of $\tilde x$ along each parallel, which bounds it by $C\varepsilon\,\mathfrak p$ (Lemmas~\ref{PIII-lem:U-frame} and~\ref{PIII-lem:U-meanW}). This bound is used twice, in the estimate of the source in Proposition~\ref{PIII-prop:second} and in the recovery of $S$ from $Y=0$ in Proposition~\ref{PIII-prop:reduction}. The mode $Y_0$ is small for a different reason: the primitives have zero mean, and the change of angle is close to the identity. Figure~\ref{A-fig:scheme} summarizes the successive variables of the proof.

\subsection{Regularity conventions}\label{PIII-sec:C11short}

The competitor $\tilde x$ is an isometric immersion of $g$ of class $C^{1,1}$, that is, $W^{2,\infty}$, and its second fundamental form is only bounded. The estimates of this section use only the size of $S-S_0$ in $L^\infty$. Its regularity statements are made with the following conventions:

\begin{enumerate}[label=\textup{(C\arabic*)},leftmargin=*]
\item\label{PIII-C1} \emph{Lipschitz functions and distributions.} ``Lipschitz'' means locally Lipschitz on the open cylinder $(0,\ell)\times\mathbb S^1$ over the open meridian, or on its universal cover. Identities between functions hold almost everywhere, and equations in conservation form hold in the sense of distributions, with bounded densities and fluxes. Lipschitz functions with compact support are admissible test functions for such equations, by mollification and dominated convergence.
\item\label{PIII-C2} \emph{Changes of variables.} A bi-Lipschitz change of variables preserves null sets, satisfies the area formula, and maps Lipschitz test functions to Lipschitz test functions. So it transforms equations in conservation form as a $C^1$ change of variables does. Moreover, let $\Psi$ be a bi-Lipschitz map between open sets of the plane and $F$ a Lipschitz function on the image. Then $F\circ\Psi$ is differentiable, with $D(F\circ\Psi)=\left(DF\circ\Psi\right)D\Psi$, at every point $p$ at which $\Psi$ is differentiable and such that $F$ is differentiable at $\Psi(p)$. By Rademacher's theorem the exceptional set is null, because $\Psi^{-1}$ maps null sets to null sets. The changes of variables below depend on the competitor, but only through Lipschitz functions, and the chain rule is applied to them in this form. Applied to $\Psi^{-1}\circ\Psi=\mathrm{id}$, it also gives the derivatives of the inverse map almost everywhere.
\item\label{PIII-C3} \emph{Sections.} The shape operator $S$ of Definition~\ref{PIII-def:components} and the fields $W$ and $Z$ of Section~\ref{PIII-sec:rec} are bounded measurable functions on the cylinder. By Fubini's theorem their sections at fixed $s$ are defined, bounded and measurable for almost every $s$, and the sectional norms are measurable functions of $s$. Sectional statements hold for almost every $s$. Every sectional inequality is used only after integration along the meridian, in \eqref{PIII-eq:U-global}, so this is sufficient. Some coefficients are only bounded in $s$, and their derivatives in the angle are sectional derivatives, defined almost everywhere on almost every section. If a bounded function is Lipschitz in the angle on almost every section, with bounded sectional derivative, then by Fubini's theorem its distributional derivative in the angle is this sectional derivative.
\item\label{PIII-C4} \emph{Localization.} The regularity statements are local in $s$. We fix a compact interval $I\subset(0,\ell)$, on which the distance $R$ to the axis has a positive minimum, and work on $I\times\R$, the universal cover in the angle. The coordinate $y$ of Proposition~\ref{PIII-prop:C2-reciprocal} is not Lipschitz on the whole of $I\times\R$, because $y_s$ contains a term that grows linearly with $|\theta|$. We therefore work on the compact strips $I\times[\theta_0-L,\theta_0+L]$. On every such strip the coordinates $y$, $\xi$ and $\zeta$ of Sections~\ref{PIII-sec:rec}, \ref{PIII-sec:circle} and~\ref{PIII-sec:second} are Lipschitz, and the maps
\[
 (s,\theta)\longmapsto(s,y)\longmapsto(s,\xi)\longmapsto(s,\zeta)
\]
are bi-Lipschitz onto their images, with constants depending on $I$ and $L$. The equations in distributions are local identities. In the variables $(s,\theta)$ and $(s,y)$ they are tested against Lipschitz functions with compact support in the interior of a strip or of its image. Every compact set in the variables $(s,\xi)$ is the image of a compact subset of some strip, and the equations in $(s,\xi)$ and $(s,\zeta)$ are $2\pi$-periodic. So they hold on $I\times\mathbb S^1$ by a partition of unity, and on the whole open cylinder by exhaustion of $(0,\ell)$. In particular, they may be tested against functions of $s$ alone, which gives the equations for the angular means.
\item\label{PIII-C5} \emph{Constants.} The letter $C$ denotes constants that depend only on $x$, and its value may change from one line to the next. The thresholds $\varepsilon_1\ge\varepsilon_2\ge\varepsilon_3$ for $\varepsilon$, introduced in Lemma~\ref{PIII-lem:U-frame} and Propositions~\ref{PIII-prop:first} and~\ref{PIII-prop:second}, also depend only on $x$. The Lipschitz constants of \ref{PIII-C4} depend on $I$ and may grow near the poles. They do not enter the estimates, which use only sectional bounds with constants $C$ uniform in $s$.
\end{enumerate}
The Gauss and Codazzi equations and the congruence theorem in class $C^{1,1}$ are recalled in Lemma~\ref{PIII-lem:C11-GC}. On a first reading one may take $\tilde x$ smooth.

\subsection{Setting and notation}\label{PIII-sec:setting}

Let $\ell$ be the length of the meridian. On the open meridian $0<s<\ell$ write
\[
 g=ds^2+R(s)^2d\theta^2,\qquad \chi=\frac{R'}R,
\]
with $R>0$ the distance to the axis, where $'=d/ds$ in this section, subscripts such as $F_s$ and $F_\theta$ denote partial derivatives of a scalar function $F$, and $\partial_s$, $\partial_\theta$ are used for vector-valued functions, for longer expressions and for functions that already carry an index, such as $h_{12}$. We orient the normal of $x$ towards the axis, as in Lemma~\ref{PII-lem:reciprocal}, so that $k_2>0$.

\begin{definition}[Components of the shape operators]\label{PIII-def:components}
In the orthonormal meridian--parallel frame $\left(\partial_s,R^{-1}\partial_\theta\right)$ we write
\[
 S_0=\begin{pmatrix}k_1&0\\0&k_2\end{pmatrix},\qquad
 S=\begin{pmatrix}h_{11}&h_{12}\\h_{12}&h_{22}\end{pmatrix},
\]
and we put
\[
 \tau=h_{22}-k_2,\qquad V=-K=-k_1k_2,\qquad \varepsilon=\left\|S-S_0\right\|_{L^\infty} .
\]
\end{definition}

Thus $h_{11}$ and $h_{22}$ are the normal curvatures of $\tilde x$ along the meridians and along the parallels.

The sphere $x$ enters the proof through the following identities. With $r=1/R$, Lemma~\ref{PII-lem:reciprocal} gives $k_2=r/\left(1+\dot r^2\right)^{1/2}$, $k_1=-ak_2^3$ and $ds/d\varsigma=\left(1+\dot r^2\right)^{1/2}/r^2$. Hence
\begin{equation}\label{PIII-eq:ref1}
 \frac{d\varsigma}{ds}=\frac{k_2}R,\qquad V=a\,k_2^4 .
\end{equation}
Moreover, $R'=dR/ds=-\dot r/\left(1+\dot r^2\right)^{1/2}$, so that
\begin{equation}\label{PIII-eq:ref2}
 R'^2+R^2k_2^2=1,\qquad R''=VR,\qquad \frac{k_2'}{k_2}=-\chi\left(1+\frac V{k_2^2}\right).
\end{equation}
The second identity is the Gauss equation of the metric $ds^2+R^2d\theta^2$, and the third is the Codazzi equation $k_2'=\chi\left(k_1-k_2\right)$ of $x$. In particular, $|R'|\le1$, and $R''$ is bounded. By \ref{PIII-H2}, $k_2$ is bounded and has a positive minimum.

From here to the end of Section~\ref{PIII-sec:polar}, the competitor $\tilde x$ satisfies the following condition:
\begin{enumerate}[label=\textup{(I)}]
\item\label{PIII-I} $\tilde x$ is an isometric immersion of $g$ of class $C^{1,1}$, with unit normal $\tilde N$ satisfying $\sup\left|\tilde N-N\right|<2$ and with shape operator $S$ computed with $\tilde N$, and
\[
 \varepsilon=\left\|S-S_0\right\|_{L^\infty}\le\frac12\min k_2 .
\]
\end{enumerate}
Since $\left|h_{22}-k_2\right|\le\varepsilon$, condition \ref{PIII-I} gives $h_{22}\ge\frac12\min k_2>0$ almost everywhere. Further smallness conditions on $\varepsilon$ are stated where they are used. The constant $c$ of \eqref{PIII-eq:U-gap-a} enters only in Lemma~\ref{PIII-lem:U-inverse}.

By Lemma~\ref{PIII-lem:C11-GC}(i), the Gauss equation holds almost everywhere and the Codazzi equations in the sense of distributions. In the coordinates $(s,\theta)$ the nonzero Christoffel symbols are $\Gamma^s_{\theta\theta}=-RR'$ and $\Gamma^\theta_{s\theta}=R'/R$, and the second fundamental form has the components $\widetilde{\II}_{ss}=h_{11}$, $\widetilde{\II}_{s\theta}=Rh_{12}$, $\widetilde{\II}_{\theta\theta}=R^2h_{22}$. The equations of Lemma~\ref{PIII-lem:C11-GC}(i) then read
\begin{equation}\label{PIII-eq:U-gc}
 \begin{gathered}
 h_{11}h_{22}-h_{12}^2=-V,\\
 \partial_s h_{12}=\frac{\partial_\theta h_{11}}R-2\chi h_{12},\qquad \partial_s h_{22}=\frac{\partial_\theta h_{12}}R+\chi\left(h_{11}-h_{22}\right).
 \end{gathered}
\end{equation}

These equations are periodic in $\theta$, and we split functions into their mean and their oscillating part in the angle. For a bounded measurable function $F$ on the open cylinder and almost every $s$, the bar denotes the angular mean,
\begin{equation}\label{PIII-eq:mean}
 \bar F(s)=\frac1{2\pi}\int_0^{2\pi}F(s,\theta)\,d\theta ,
\end{equation}
and we let $\mathcal J_\theta F(s,\cdot)$ be the $2\pi$-periodic function with zero mean whose derivative in $\theta$ is $F(s,\cdot)-\bar F(s)$. In terms of the Fourier coefficients
\[
 F_n(s)=\frac1{2\pi}\int_0^{2\pi}F(s,\theta)\,e^{-in\theta}\,d\theta,\qquad n\in\mathbb Z,
\]
for which $F_0=\bar F$, this means
\begin{equation}\label{PIII-eq:Jdef}
 \mathcal J_\theta F(s,\theta)=\sum_{n\ne0}\frac{F_n(s)}{in}\,e^{in\theta} .
\end{equation}
The same formula defines $\mathcal J_\theta$ on derivatives in $\theta$ of bounded functions, with
\[
 \mathcal J_\theta\partial_\theta F=F-\bar F ,
\]
and $\mathcal J_\theta$ commutes with $\partial_s$. We write $\left\|F(s,\cdot)\right\|_2$ for the norm of $F(s,\cdot)$ in $L^2(0,2\pi)$, also for vector-valued $F$ with the Euclidean norm, and call it the sectional $L^2$ norm. By Parseval's identity, $\left\|F(s,\cdot)\right\|_2^2=2\pi\sum_n\left|F_n(s)\right|^2$, so \eqref{PIII-eq:Jdef} gives
\begin{equation}\label{PIII-eq:J-parseval}
 \left\|\mathcal J_\theta F(s,\cdot)\right\|_2^2=2\pi\sum_{n\ne0}\frac{\left|F_n(s)\right|^2}{n^2}\le\left\|F(s,\cdot)\right\|_2^2 .
\end{equation}

The angular mean of the off-diagonal entry $h_{12}$ of $S$ vanishes on almost every parallel:
\begin{equation}\label{PIII-eq:bbar}
 \bar h_{12}=0 .
\end{equation}
Indeed, we multiply the first Codazzi equation in \eqref{PIII-eq:U-gc} by $R^2$. Since $\chi=R'/R$, it becomes
\[
 \partial_s\left(R^2h_{12}\right)=R\,\partial_\theta h_{11} .
\]
We integrate in $\theta$ over $[0,2\pi]$. The right side gives zero, because $h_{11}$ is $2\pi$-periodic in $\theta$, so
\[
 \left(R^2\bar h_{12}\right)'=0\qquad\text{on }(0,\ell) .
\]
Since $h_{11}$ and $h_{12}$ are only bounded, these identities hold in distributions, and the integration in $\theta$ amounts to testing with functions $\psi(s)$ with compact support in $(0,\ell)$, which are test functions on the cylinder $(0,\ell)\times\mathbb S^1$. A function on an interval whose derivative in distributions vanishes is equal almost everywhere to a constant. So $R^2\bar h_{12}$ is equal almost everywhere to a constant. This constant is bounded in absolute value by $R^2\left\|h_{12}\right\|_\infty$, and $R\to0$ at the poles, so it vanishes.

\subsection{The periodicity of the frame}\label{PIII-sec:frame}

The primitives used below do not see the angular mean of $\tau$. The next lemma controls it. Its proof uses the fact that the moving frame of $\tilde x$ closes up after one turn around a parallel.

\begin{lemma}[Periodicity of the frame]\label{PIII-lem:U-frame}
Let $\tilde x$ satisfy \ref{PIII-I}. Then there are constants $\varepsilon_1>0$ and $C$, depending only on $x$, such that, if $\varepsilon\le\varepsilon_1$, then
\[
 \left|\bar\tau(s)\right|\le C\varepsilon\left(\left\|\mathcal J_\theta h_{12}(s,\cdot)\right\|_2+\left\|\mathcal J_\theta\tau(s,\cdot)\right\|_2\right)\qquad\text{for almost every }s\in(0,\ell).
\]
\end{lemma}
\begin{proof}
\step{1}{The frame along a parallel.} The frame of the competitor,
\[
 E=\left(\tilde x_s,\ \frac{\tilde x_\theta}R,\ \tilde N\right),
\]
is Lipschitz and orthonormal, and the formulas of Gauss and Weingarten hold almost everywhere (see the proof of Lemma~\ref{PIII-lem:C11-GC}). Writing $E=(e_1,e_2,e_3)$, they give
\[
 \partial_\theta e_1=R'e_2+Rh_{12}\,e_3,\qquad \partial_\theta e_2=-R'e_1+Rh_{22}\,e_3,\qquad \partial_\theta e_3=-Rh_{12}\,e_1-Rh_{22}\,e_2 .
\]
We regard $E$ as the $3\times3$ matrix with columns $e_1,e_2,e_3$, which is orthogonal. The three formulas say that the $i$-th column of $\partial_\theta E$ is $E$ times the $i$-th column of
\[
 \Omega=\begin{pmatrix}0&-R'&-Rh_{12}\\ R'&0&-Rh_{22}\\ Rh_{12}&Rh_{22}&0\end{pmatrix}.
\]
Hence, for almost every $s$, the restriction of $E$ to the parallel is Lipschitz and satisfies
\[
 \partial_\theta E=E\,\Omega\qquad\text{for almost every }\theta .
\]
The matrix $\Omega$ is bounded and antisymmetric. Its axial vector, that is, the vector $\omega$ with $\Omega\,w=\omega\times w$ for every $w\in\R^3$, is
\[
 \omega=\left(Rh_{22},\,-Rh_{12},\,R'\right).
\]
We fix such an $s$. For $x$ the same computation gives a matrix $\Omega_0$ that is constant in $\theta$, with axial vector
\[
 \omega_0=\left(Rk_2,\,0,\,R'\right),\qquad \left|\omega_0\right|=1
\]
by \eqref{PIII-eq:ref2}. So $e^{\theta\Omega_0}$ is the rotation of angle $\theta$ about $\omega_0$, and $e^{2\pi\Omega_0}=\Id$.

\step{2}{Comparison with the frame of $x$.} Put
\[
 \mathsf M(\theta)=E(0)^{-1}E(\theta)\,e^{-\theta\Omega_0},\qquad
 \mathcal K(\theta)=e^{\theta\Omega_0}\left(\Omega-\Omega_0\right)e^{-\theta\Omega_0} .
\]
Then $\mathsf M$ is orthogonal and Lipschitz, and
\[
 \partial_\theta\mathsf M=E(0)^{-1}E\left(\Omega-\Omega_0\right)e^{-\theta\Omega_0}=\mathsf M\,\mathcal K .
\]
Clearly $\mathsf M(0)=\Id$, and $\mathsf M(2\pi)=\Id$ because $E$ is $2\pi$-periodic in $\theta$ and $e^{2\pi\Omega_0}=\Id$.

We estimate $\mathcal K$ in the operator norm $|\cdot|$. An antisymmetric matrix with axial vector $v$ acts by $w\mapsto v\times w$, so its norm is $|v|$. The axial vector of $\Omega-\Omega_0$ is
\[
 \omega-\omega_0=R\left(h_{22}-k_2,\,-h_{12},\,0\right)=R\left(\tau,\,-h_{12},\,0\right).
\]
The vector $\left(h_{12},\tau\right)$ is the second column of $S-S_0$, so its length is at most $\varepsilon$. Since $\mathcal K(\theta)$ is conjugate to $\Omega-\Omega_0$ by the rotation $e^{\theta\Omega_0}$, it has the same norm, and
\[
 \left|\mathcal K\right|=R\left(h_{12}^2+\tau^2\right)^{1/2}\le R\varepsilon .
\]
Since $\mathsf M$ is orthogonal, $\left|\partial_\theta\mathsf M\right|=\left|\mathsf M\,\mathcal K\right|=\left|\mathcal K\right|\le R\varepsilon$. Integrating from $\theta=0$, where $\mathsf M=\Id$, we obtain
\[
 \left|\mathsf M(\theta)-\Id\right|\le\int_0^\theta\left|\partial_\theta\mathsf M\right|\le2\pi R\varepsilon\qquad\text{for }0\le\theta\le2\pi .
\]

\step{3}{An identity for the mean of $\mathcal K$.} Write
\[
 \mathcal K=\overline{\mathcal K}+\partial_\theta\Phi_{\mathcal K},\qquad \Phi_{\mathcal K}=\mathcal J_\theta\mathcal K,
\]
with $\Phi_{\mathcal K}$ periodic and Lipschitz. Integrating $\partial_\theta\mathsf M=\mathsf M\,\overline{\mathcal K}+\mathsf M\,\partial_\theta\Phi_{\mathcal K}$ over a period, the left side gives $\mathsf M(2\pi)-\mathsf M(0)=0$. Integrating the last term by parts, with no boundary term by periodicity, we get
\[
 \left(\int_0^{2\pi}\mathsf M\,d\theta\right)\overline{\mathcal K}=\int_0^{2\pi}\partial_\theta\mathsf M\,\Phi_{\mathcal K}\,d\theta .
\]
By Step~2 the matrix in parentheses differs from $2\pi\Id$ by at most $4\pi^2R\varepsilon$, so it is invertible with uniformly bounded inverse for $\varepsilon$ small, and $\left|\partial_\theta\mathsf M\right|\le R\varepsilon$. Hence
\begin{equation}\label{PIII-eq:Kbar}
 \left|\overline{\mathcal K}\right|\le CR\varepsilon\left\|\Phi_{\mathcal K}\right\|_2 .
\end{equation}

\step{4}{The mean of $\mathcal K$ contains $\bar\tau$.} Conjugation by a rotation rotates the axial vector: if $Q$ is a rotation and $A$ is antisymmetric with axial vector $v$, then $QAQ^{-1}$ has axial vector $Qv$. So the axial vector of $\mathcal K(\theta)$ is
\[
 \mathsf k(\theta)=e^{\theta\Omega_0}\,\mathsf w(\theta),\qquad \mathsf w=R\left(\tau,-h_{12},0\right).
\]
We take the inner product of $\mathbb R^3$ with $\omega_0=\left(Rk_2,0,R'\right)$. The rotation $e^{\theta\Omega_0}$ is orthogonal and fixes $\omega_0$, so
\[
 \ip{\omega_0}{\mathsf k(\theta)}=\ip{e^{-\theta\Omega_0}\omega_0}{\mathsf w(\theta)}=\ip{\omega_0}{\mathsf w(\theta)}=R^2k_2\,\tau(\theta).
\]
The vector $\omega_0$ depends only on $s$, and the axial vector of $\overline{\mathcal K}$ is $\overline{\mathsf k}$. Taking the mean in $\theta$, we get $\ip{\omega_0}{\overline{\mathsf k}}=R^2k_2\,\bar\tau$. Since $\left|\omega_0\right|=1$ and $\left|\overline{\mathsf k}\right|=\left|\overline{\mathcal K}\right|$, as in Step~2,
\[
 R^2k_2\left|\bar\tau\right|\le\left|\overline{\mathcal K}\right| .
\]

\step{5}{The primitive of $\mathcal K$.} The axial vector depends linearly on the matrix and has the same norm, as in Step~2. So $\Phi_{\mathcal K}=\mathcal J_\theta\mathcal K$ has axial vector $\mathcal J_\theta\mathsf k$, and $\left\|\Phi_{\mathcal K}\right\|_2=\left\|\mathcal J_\theta\mathsf k\right\|_2$. For a vector $w$, with component $w_\perp$ orthogonal to $\omega_0$,
\[
 e^{\theta\Omega_0}w=\ip{w}{\omega_0}\,\omega_0+\cos\theta\,w_\perp+\sin\theta\,\omega_0\times w_\perp .
\]
So the rotation has only the frequencies $0$ and $\pm1$. The coefficient of frequency $0$ is $\ip{w}{\omega_0}\,\omega_0$, and the coefficient of $e^{\pm i\theta}$ is $\frac12\left(w_\perp\mp i\,\omega_0\times w_\perp\right)$, of norm at most $\left|w_\perp\right|$. All three have norm at most $|w|$, and therefore the Fourier coefficients in $\theta$ of $\mathsf k=e^{\theta\Omega_0}\mathsf w$ and of $\mathsf w$ satisfy
\[
 \left|\mathsf k_l\right|\le\left|\mathsf w_{l-1}\right|+\left|\mathsf w_l\right|+\left|\mathsf w_{l+1}\right|\qquad\text{for every }l\in\mathbb Z .
\]
By Parseval's identity in the form \eqref{PIII-eq:J-parseval}, and the Cauchy--Schwarz inequality,
\[
 \left\|\mathcal J_\theta\mathsf k\right\|_2^2=2\pi\sum_{l\ne0}\frac{\left|\mathsf k_l\right|^2}{l^2}\le6\pi\sum_{l\ne0}\frac{\left|\mathsf w_{l-1}\right|^2+\left|\mathsf w_l\right|^2+\left|\mathsf w_{l+1}\right|^2}{l^2} .
\]
We collect the terms with the same $\mathsf w_m$ in the last sum. For $m\ne0$, the term $\left|\mathsf w_m\right|^2$ occurs at most three times, once for each $l\in\{m-1,m,m+1\}$ with $l\ne0$, each time with the factor $1/l^2$. For these $l$ we have $|l|\ge|m|/2$, because $|l|\ge|m|-1\ge|m|/2$ if $|m|\ge2$ and $|l|\ge1=|m|$ if $|m|=1$. So $1/l^2\le4/m^2$, and the total factor of $\left|\mathsf w_m\right|^2$ is at most $12/m^2$. The term $\left|\mathsf w_0\right|^2$ occurs only for $l=1$ and $l=-1$, each time with the factor $1$, so its total factor is $2$. Hence, by \eqref{PIII-eq:J-parseval} applied to $\mathsf w$,
\[
 \left\|\mathcal J_\theta\mathsf k\right\|_2^2\le6\pi\left(12\sum_{m\ne0}\frac{\left|\mathsf w_m\right|^2}{m^2}+2\left|\mathsf w_0\right|^2\right)=36\left\|\mathcal J_\theta\mathsf w\right\|_2^2+12\pi\left|\mathsf w_0\right|^2 .
\]
Since $\sqrt{12\pi}<7$,
\[
 \left\|\Phi_{\mathcal K}\right\|_2=\left\|\mathcal J_\theta\mathsf k\right\|_2\le6\left\|\mathcal J_\theta\mathsf w\right\|_2+7\left|\mathsf w_0\right| .
\]
Finally, $\mathsf w=R\left(\tau,-h_{12},0\right)$ and $\mathsf w_0=R\left(\bar\tau,-\bar h_{12},0\right)=R\left(\bar\tau,0,0\right)$ by \eqref{PIII-eq:bbar}. Therefore
\[
 \left\|\Phi_{\mathcal K}\right\|_2\le7R\left(\left\|\mathcal J_\theta h_{12}\right\|_2+\left\|\mathcal J_\theta\tau\right\|_2+\left|\bar\tau\right|\right).
\]

\step{6}{Conclusion.} By Steps~4 and~5 and \eqref{PIII-eq:Kbar},
\[
 R^2k_2\left|\bar\tau\right|\le CR^2\varepsilon\left(\left\|\mathcal J_\theta h_{12}\right\|_2+\left\|\mathcal J_\theta\tau\right\|_2+\left|\bar\tau\right|\right).
\]
We divide by $R^2k_2$, which cancels the factor $R^2$, and use that $k_2$ has a positive minimum. For $\varepsilon\le\varepsilon_1$ small the term $C\varepsilon\left|\bar\tau\right|$ is absorbed by the left side. The resulting constant is uniform up to the poles.
\end{proof}

\subsection{Reciprocal coordinates on the open meridian}\label{PIII-sec:rec}

The coordinate $y$ with $y_\theta=h_{22}$ puts the Gauss--Codazzi system in conservation form.

\begin{proposition}[The system in reciprocal coordinates]\label{PIII-prop:C2-reciprocal}
Let $\tilde x$ satisfy \ref{PIII-I}. Then the following hold:
\begin{enumerate}[label=\textup{(\roman*)}]
\item The mean $\bar h_{22}$ is locally Lipschitz on $(0,\ell)$, with $\bar h_{22}'=\overline{\chi\left(h_{11}-h_{22}\right)}$.
\item On the universal cover $(0,\ell)\times\R$ of the open cylinder, the function
\[
 y=\bar h_{22}\,\theta+\mathcal J_\theta\tau
\]
is Lipschitz on every compact strip $I\times[\theta_0-L,\theta_0+L]$, and
\[
 y_\theta=h_{22},\qquad y_s=\frac{h_{12}}R+\mathcal H,\qquad\text{where}\qquad\mathcal H=\bar h_{22}'\theta+\mathcal J_\theta\left(\chi\left(h_{11}-h_{22}\right)\right)
\]
satisfies $\mathcal H_\theta=\chi\left(h_{11}-h_{22}\right)$. The map $(s,\theta)\mapsto(s,y)$ is bi-Lipschitz from each compact strip onto its image.
\item In the coordinates $(s,y)$, the functions $w=1/h_{22}$, $Z=h_{12}/h_{22}$ and $\mathcal H$ satisfy
\begin{equation}\label{PIII-eq:wz}
 \left\{
 \begin{aligned}
 w_s&=-\partial_y\left(\frac ZR+\mathcal Hw\right),\\
 Z_s&=-\partial_y\left(\frac{Vw}R+\mathcal HZ\right)-2\chi Z,\\
 \mathcal H_y&=\chi\left(Z^2-Vw^2-1\right),
 \end{aligned}
 \right.
\end{equation}
the first two in the sense of distributions and the third almost everywhere.
\end{enumerate}
\end{proposition}
\begin{proof}
\step{1}{The mean $\bar h_{22}$.} The angular mean of the last equation of \eqref{PIII-eq:U-gc} gives $\bar h_{22}'=\overline{\chi\left(h_{11}-h_{22}\right)}$ in distributions. The right side is bounded on compact subintervals of $(0,\ell)$, so $\bar h_{22}$ is locally Lipschitz. This proves (i).

\step{2}{The derivatives of $y$.} By the definition of $\mathcal J_\theta$, the derivative in $\theta$ of $\mathcal J_\theta\tau$ is $\tau-\bar\tau$. Since $\tau=h_{22}-k_2$ and $k_2$ depends only on $s$, we have $\tau-\bar\tau=h_{22}-\bar h_{22}$. Hence
\[
 y_\theta=\bar h_{22}+\left(h_{22}-\bar h_{22}\right)=h_{22} .
\]
The operator $\mathcal J_\theta$ commutes with $\partial_s$, and $\partial_s\tau=\partial_s h_{22}-k_2'$ has the same mean-free part as $\partial_s h_{22}$. The last equation of \eqref{PIII-eq:U-gc} gives $\partial_s h_{22}=\partial_\theta h_{12}/R+\chi\left(h_{11}-h_{22}\right)$, and $\bar h_{12}=0$ by \eqref{PIII-eq:bbar}, so that $\mathcal J_\theta\partial_\theta h_{12}=h_{12}-\bar h_{12}=h_{12}$. Hence
\[
 \partial_s\mathcal J_\theta\tau=\mathcal J_\theta\left(\partial_s h_{22}\right)=\frac{h_{12}}R+\mathcal J_\theta\left(\chi\left(h_{11}-h_{22}\right)\right)
\]
in distributions. So $y_s=\bar h_{22}'\theta+h_{12}/R+\mathcal J_\theta\left(\chi\left(h_{11}-h_{22}\right)\right)=h_{12}/R+\mathcal H$. Moreover, by Step~1,
\[
 \mathcal H_\theta=\bar h_{22}'+\chi\left(h_{11}-h_{22}\right)-\overline{\chi\left(h_{11}-h_{22}\right)}=\chi\left(h_{11}-h_{22}\right).
\]

\step{3}{The change of variables.} Both derivatives of $y$ are bounded on every compact strip, so $y$ is Lipschitz there, after modification on a null set. Since $y_\theta=h_{22}\ge\frac12\min k_2>0$, the map $(s,\theta)\mapsto(s,y)$ is bi-Lipschitz onto its image. This proves (ii). Its inverse $(s,y)\mapsto\left(s,\theta(s,y)\right)$ is Lipschitz. For each $s$, the function $\theta(s,\cdot)$ is the inverse of the increasing function $y(s,\cdot)$. In (iii), a function $F$ of $(s,\theta)$, such as $h_{12}$, $h_{22}$ or $\mathcal H$, is written in the coordinates $(s,y)$ as $F\left(s,\theta(s,y)\right)$. By \ref{PIII-C2}
\[
 \theta_y=\frac1{y_\theta}=w,\qquad \theta_s=-\frac{y_s}{y_\theta}=-\frac ZR-\mathcal Hw\qquad\text{almost everywhere}.
\]

\step{4}{The first equation.} The mixed distributional derivatives of the Lipschitz function $\theta(s,y)$ commute. So $\partial_s\theta_y=\partial_y\theta_s$, which is
\[
 w_s=-\partial_y\left(\frac ZR+\mathcal Hw\right).
\]

\step{5}{The second equation.} Let $\varphi$ be Lipschitz with compact support in the variables $(s,y)$, and put $\tilde\varphi(s,\theta)=\varphi\left(s,y(s,\theta)\right)$, which is an admissible test function by \ref{PIII-C1} and \ref{PIII-C2}. The weak form of the first Codazzi equation $\partial_s h_{12}-\partial_\theta\left(h_{11}/R\right)=-2\chi h_{12}$ is
\[
 \iint\left(h_{12}\,\tilde\varphi_s-\frac{h_{11}}R\,\tilde\varphi_\theta\right)ds\,d\theta=\iint2\chi h_{12}\,\tilde\varphi\,ds\,d\theta .
\]
By the chain rule, $\tilde\varphi_s=\varphi_s+\varphi_y\,y_s$ and $\tilde\varphi_\theta=\varphi_y\,h_{22}$. Since $ds\,d\theta=w\,ds\,dy$, the identity becomes
\[
 \iint\left[\frac{h_{12}}{h_{22}}\,\varphi_s+\left(\frac{h_{12}}{h_{22}}\left(\frac{h_{12}}R+\mathcal H\right)-\frac{h_{11}}R\right)\varphi_y\right]ds\,dy=\iint2\chi\,\frac{h_{12}}{h_{22}}\,\varphi\,ds\,dy .
\]
By the Gauss equation $h_{11}h_{22}-h_{12}^2=-V$,
\[
 \frac{h_{12}}{h_{22}}\cdot\frac{h_{12}}R-\frac{h_{11}}R=\frac{h_{12}^2-h_{11}h_{22}}{h_{22}R}=\frac{Vw}R .
\]
So the new density is $Z=h_{12}/h_{22}$ and the new flux is $Vw/R+\mathcal HZ$, which is the second equation of \eqref{PIII-eq:wz}.

\step{6}{The third equation.} By Step~2 and the Gauss equation,
\[
 \mathcal H_y=\frac{\mathcal H_\theta}{h_{22}}=\chi\left(\frac{h_{11}}{h_{22}}-1\right)=\chi\left(\frac{h_{12}^2-V}{h_{22}^2}-1\right)=\chi\left(Z^2-Vw^2-1\right).\qedhere
\]
\end{proof}

We now pass to the deviation of $\tilde x$ from $x$.

\begin{definition}[Reciprocal perturbation fields]\label{PIII-def:WZ}
As functions of $(s,y)$, put
\[
 w_0=\frac1{k_2},\qquad W=w-w_0=\frac1{h_{22}}-\frac1{k_2},\qquad Z=\frac{h_{12}}{h_{22}},\qquad \mathcal N=Z^2-VW^2 .
\]
\end{definition}

The fields $W$ and $Z$ vanish when $\tilde x=x$, and they are of order $\varepsilon$. Indeed,
\[
 W=\frac{k_2-h_{22}}{k_2h_{22}}=-\frac\tau{k_2h_{22}},\qquad Z=\frac{h_{12}}{h_{22}} .
\]
The functions $\tau$ and $h_{12}$ are entries of $S-S_0$, so $|\tau|\le\varepsilon$ and $\left|h_{12}\right|\le\varepsilon$. Moreover $k_2\ge\min k_2$, and $h_{22}\ge\frac12\min k_2$ by \ref{PIII-I}. Hence
\[
 \left\|W\right\|_\infty+\left\|Z\right\|_\infty\le\left(\frac2{\left(\min k_2\right)^2}+\frac2{\min k_2}\right)\varepsilon .
\]
Since $w_0$ and $V/R$ depend only on $s$, and $w_0'=-w_0k_2'/k_2$ by \eqref{PIII-eq:ref2}, the system \eqref{PIII-eq:wz} gives, in the sense of distributions,
\begin{equation}\label{PIII-eq:WZy}
 W_s+\partial_y\left(\frac ZR+\mathcal HW\right)=-w_0\left(\mathcal H_y-\frac{k_2'}{k_2}\right),\qquad
 Z_s+\partial_y\left(\frac{VW}R+\mathcal HZ\right)=-2\chi Z .
\end{equation}
Moreover, expanding $w^2=\left(w_0+W\right)^2$ in the third equation of \eqref{PIII-eq:wz} and using $k_2'/k_2=-\chi\left(1+Vw_0^2\right)$, we obtain
\begin{equation}\label{PIII-eq:Hy}
 \mathcal H_y=\frac{k_2'}{k_2}+\chi\left(\mathcal N-2Vw_0W\right).
\end{equation}
No division by $V$ occurs, so these equations hold on both sides of the parabolic parallels.

\subsection{The fixed circle}\label{PIII-sec:circle}

Since $\mathcal J_\theta\tau$ is $2\pi$-periodic in $\theta$, the coordinate $y=\bar h_{22}\,\theta+\mathcal J_\theta\tau$ satisfies
\[
 y(s,\theta+2\pi)=y(s,\theta)+2\pi\bar h_{22}(s) .
\]
So one turn around the parallel increases $y$ by $P(s)=2\pi\bar h_{22}(s)$, and the fields $W$ and $Z$ are $P(s)$-periodic in $y$. This period depends on $s$. We rescale $y$ so that the period becomes $2\pi$ for every $s$, and we choose the origin of the new angle so that the drift has zero mean.

\begin{lemma}[Equations on the fixed circle]\label{PIII-lem:circle}
Let $\tilde x$ satisfy \ref{PIII-I}. Then the function $P=2\pi\bar h_{22}$ is locally Lipschitz and positive, and $y(s,\theta+2\pi)=y(s,\theta)+P(s)$. Moreover, there is a locally Lipschitz function $\vartheta$ on $(0,\ell)$ such that the angle $\xi$, the coefficient $\mu$ and the drift $b$, defined by
\[
 \xi=\frac{2\pi\left(y-\vartheta(s)\right)}{P(s)},\qquad \mu=\frac{2\pi}{RP},\qquad
 b=\frac{2\pi}P\,\mathcal H-\xi\,\frac{P'}P-\frac{2\pi\vartheta'}P ,
\]
have the following properties:
\begin{enumerate}[label=\textup{(\roman*)}]
\item The function $\xi$ is Lipschitz on every compact strip, it increases by $2\pi$ when $\theta$ does, and $(s,y)\mapsto(s,\xi)$ is bi-Lipschitz on the image of each compact strip.
\item The drift $b$ is $2\pi$-periodic in $\xi$, and its mean $\bar b$ in $\xi$ vanishes for almost every $s$.
\item In the sense of distributions on the open cylinder, in the variables $(s,\xi)$,
\begin{align}
 W_s+\partial_\xi\left(bW+\mu Z\right)&=a_WW-\chi w_0\,\mathcal N,\qquad
 Z_s+\partial_\xi\left(bZ+\mu VW\right)=a_ZZ,\label{PIII-eq:U-rec}\\
 a_W&=2\chi Vw_0^2-\frac{P'}P,\qquad a_Z=-2\chi-\frac{P'}P .\label{PIII-eq:aWaZ}
\end{align}
\item Let $\bar F$ and $\mathcal JF$ denote the mean and the primitive \eqref{PIII-eq:mean} and \eqref{PIII-eq:Jdef}, taken in the variable $\xi$ in place of $\theta$. Then there is a constant $C>0$, depending only on $x$, such that
\begin{equation}\label{PIII-eq:U-h}
 \begin{gathered}
 \frac{P'}P-\frac{k_2'}{k_2}=\chi\left(\bar{\mathcal N}-2Vw_0\bar W\right),\qquad b=\chi\,\mathcal J\mathcal N-2\chi Vw_0\,\mathcal JW,\\
 \left\|b\right\|_\infty+\left\|b_\xi\right\|_\infty\le\frac{C\varepsilon}R .
 \end{gathered}
\end{equation}
\end{enumerate}
\end{lemma}
\begin{proof}
\step{1}{The period.} By Proposition~\ref{PIII-prop:C2-reciprocal}, $y=\bar h_{22}\,\theta+\mathcal J_\theta\tau$ with $\mathcal J_\theta\tau$ periodic, so $y$ increases by $P=2\pi\bar h_{22}$ over a period, and $P$ is locally Lipschitz with
\[
 \frac{P'}P=\frac{\bar h_{22}'}{\bar h_{22}}=\frac{\overline{\chi\left(h_{11}-h_{22}\right)}}{\bar h_{22}},
\]
which is bounded on compact subintervals of $(0,\ell)$. Similarly $\mathcal H=\bar h_{22}'\theta+\mathcal J_\theta\left(\chi\left(h_{11}-h_{22}\right)\right)$ gives
\[
 \mathcal H(s,y+P)=\mathcal H(s,y)+2\pi\bar h_{22}'=\mathcal H(s,y)+P' .
\]
Hence, for every Lipschitz $\vartheta$, the function $b$ is $2\pi$-periodic in $\xi$: when $\xi$ increases by $2\pi$, the first term of $b$ increases by $2\pi P'/P$ and the second decreases by the same amount.

\step{2}{The choice of $\vartheta$.} Let $\xi_0=2\pi y/P$ and let $b^{(0)}$ be the drift obtained with $\vartheta=0$. Its mean $\overline{b^{(0)}}(s)$ is bounded on compact subintervals, since $\mathcal H$ and $P'/P$ are. For a general $\vartheta$ we have $\xi=\xi_0-2\pi\vartheta/P$ at the same point, and a direct substitution gives
\[
 b=b^{(0)}-2\pi\left(\frac\vartheta P\right)' .
\]
The mean over a period does not depend on the origin of the angle. So $\bar b=\overline{b^{(0)}}-2\pi\left(\vartheta/P\right)'$, and $\bar b=0$ for almost every $s$ as soon as
\[
 \left(\frac\vartheta P\right)'=\frac{\overline{b^{(0)}}}{2\pi},\qquad\text{that is,}\qquad\vartheta'=\frac P{2\pi}\,\overline{b^{(0)}}+\frac{P'}P\,\vartheta .
\]
This linear equation with locally bounded coefficients has a locally Lipschitz solution. This proves (ii). Then $\xi$ is Lipschitz on every compact strip, and $(s,y)\mapsto(s,\xi)$ is bi-Lipschitz there, since $\xi_y=2\pi/P$ is positive and depends only on $s$. This proves (i).

\step{3}{A conservation law on the fixed circle.} Write $y=\vartheta(s)+\alpha(s)\,\xi$ with $\alpha=P/(2\pi)$, which is positive and Lipschitz. Let $\rho,\Phi,\mathcal G$ be bounded functions with
\[
 \rho_s+\partial_y\left(\mathcal H\rho+\Phi\right)=\mathcal G\qquad\text{in distributions in }(s,y).
\]
We claim that, in distributions in $(s,\xi)$,
\begin{equation}\label{PIII-eq:claw}
 \rho_s+\partial_\xi\left(b\rho+\frac{2\pi}P\,\Phi\right)=\mathcal G-\frac{P'}P\,\rho .
\end{equation}
Indeed, let $\psi$ be Lipschitz with compact support in the variables $(s,\xi)$, and test the equation in $(s,y)$ with the composition of $\psi$ with $(s,y)\mapsto(s,\xi)$. We have $dy=\alpha\,d\xi$ at fixed $s$, $\partial_y=\alpha^{-1}\partial_\xi$, and $\partial_s\xi$ at fixed $y$ equals $-\left(\vartheta'+\alpha'\xi\right)/\alpha$. With all functions composed with the inverse map, we get
\[
 \partial_s\left(\alpha\rho\right)+\partial_\xi\left[\left(\mathcal H-\vartheta'-\alpha'\xi\right)\rho+\Phi\right]=\alpha \mathcal G
\]
in distributions in $(s,\xi)$. Testing this with $\psi/\alpha$, which is admissible because $\alpha$ is Lipschitz and positive, and using $\alpha'/\alpha=P'/P$, we obtain \eqref{PIII-eq:claw}, because
\[
 \frac{\mathcal H-\vartheta'-\alpha'\xi}\alpha=\frac{2\pi}P\,\mathcal H-\frac{2\pi\vartheta'}P-\xi\,\frac{P'}P=b .
\]

\step{4}{The equations \eqref{PIII-eq:U-rec}.} Apply Step~3 to the two equations \eqref{PIII-eq:WZy}. For the first, $\rho=W$, $\Phi=Z/R$ and $\mathcal G=-w_0\left(\mathcal H_y-k_2'/k_2\right)$. By \eqref{PIII-eq:Hy},
\[
 \mathcal G=-\chi w_0\,\mathcal N+2\chi Vw_0^2\,W,
\]
and $2\pi\Phi/P=\mu Z$. This gives the first equation of \eqref{PIII-eq:U-rec}. For the second, $\rho=Z$, $\Phi=VW/R$ and $\mathcal G=-2\chi Z$, which gives the second equation.

\step{5}{The drift.} Since $\partial_\xi=\alpha\,\partial_y$, the definition of $b$ gives
\[
 b_\xi=\mathcal H_y-\frac{P'}P\qquad\text{almost everywhere on almost every section}.
\]
The mean of $b_\xi$ over a period vanishes, by periodicity. Taking the mean in $\xi$ and using \eqref{PIII-eq:Hy}, we get the first identity of \eqref{PIII-eq:U-h}. Subtracting it from the identity for $b_\xi$, we obtain
\[
 b_\xi=\chi\left(\mathcal N-\bar{\mathcal N}\right)-2\chi Vw_0\left(W-\bar W\right).
\]
Since $\bar b=0$, applying $\mathcal J$ gives the formula for $b$. Finally, $\left\|W\right\|_\infty\le C\varepsilon$, $\left\|\mathcal N\right\|_\infty\le C\varepsilon^2$ and $|\chi|\le1/R$ give the bound.
\end{proof}

From here on, for fields in the variables $(s,\xi)$, the bar and the primitive $\mathcal J$ are defined by \eqref{PIII-eq:mean} and \eqref{PIII-eq:Jdef}, and the sectional $L^2$ norm as in Section~\ref{PIII-sec:setting}, with $\xi$ in place of $\theta$. The fields $W$ and $Z$ are measured through their angular primitives.

\begin{definition}[Angular primitives]\label{PIII-def:uv}
The \emph{angular primitives} of the reciprocal fields are
\[
 u=\mathcal JW,\qquad v=\mathcal JZ,
\]
and their sectional size is
\[
 \mathfrak p(s)=\left\|u(s,\cdot)\right\|_2+\left\|v(s,\cdot)\right\|_2 .
\]
\end{definition}

The next lemma transfers Lemma~\ref{PIII-lem:U-frame} to these variables.

\begin{lemma}[The angular mean]\label{PIII-lem:U-meanW}
If $\tilde x$ satisfies \ref{PIII-I}, then
\begin{equation}\label{PIII-eq:Wbar}
 \bar Z=0,\qquad\bar W=\frac1{\bar h_{22}}-\frac1{k_2}=-\frac{\bar\tau}{\bar h_{22}\,k_2},\qquad \mu=\frac{w_0+\bar W}R .
\end{equation}
Moreover, there is a constant $C>0$, depending only on $x$, such that, if $\varepsilon\le\varepsilon_1$, where $\varepsilon_1$ is the constant of Lemma~\ref{PIII-lem:U-frame}, then for almost every $s$,
\begin{equation}\label{PIII-eq:U-mean}
 \left|\bar W\right|\le C\left|\bar\tau\right|\le C\varepsilon\,\mathfrak p .
\end{equation}
\end{lemma}
\begin{proof}
\step{1}{The means.} On a section, $d\xi=(2\pi/P)\,dy=(2\pi/P)\,h_{22}\,d\theta$. Hence
\[
 w\,d\xi=\frac{2\pi}P\,d\theta,\qquad Z\,d\xi=\frac{2\pi}P\,h_{12}\,d\theta .
\]
Integrating over a period gives $\bar w=2\pi/P=1/\bar h_{22}$ and $\bar Z=(2\pi/P)\,\bar h_{12}=0$, by \eqref{PIII-eq:bbar}. So $\bar W=\bar w-w_0=1/\bar h_{22}-1/k_2$, and $\bar h_{22}-k_2=\bar\tau$ gives the second formula. Finally, $\mu=2\pi/(RP)=\bar w/R$.

\step{2}{The geometric primitives in terms of $u$ and $v$.} On a section, regard $\theta$ as a function of $\xi$, with $d\theta/d\xi=(P/2\pi)\,w$. Since $\partial_\theta\mathcal J_\theta h_{12}=h_{12}$ and $\partial_\theta\mathcal J_\theta\tau=\tau-\bar\tau=h_{22}-\bar h_{22}$,
\begin{align*}
 \partial_\xi\left(\left(\mathcal J_\theta h_{12}\right)\circ\theta\right)&=\frac P{2\pi}\,w\,h_{12}=\frac P{2\pi}\,Z,\\
 \partial_\xi\left(\left(\mathcal J_\theta\tau\right)\circ\theta\right)&=\frac P{2\pi}\left(1-\bar h_{22}\,w\right)=-\left(\frac P{2\pi}\right)^2\left(W-\bar W\right),
\end{align*}
where we used $\bar h_{22}=P/2\pi$ and $w-1/\bar h_{22}=W-\bar W$. Therefore, there are constants $c_1(s)$, $c_2(s)$ with
\[
 \left(\mathcal J_\theta h_{12}\right)\circ\theta=\frac P{2\pi}\,v+c_1,\qquad\left(\mathcal J_\theta\tau\right)\circ\theta=-\left(\frac P{2\pi}\right)^2u+c_2 .
\]

\step{3}{Comparison of norms.} A function with zero mean has the smallest $L^2$ norm among its translates by constants. Hence
\[
 \left\|\mathcal J_\theta h_{12}\right\|_{L^2(d\theta)}\le\left\|\mathcal J_\theta h_{12}-c_1\right\|_{L^2(d\theta)}=\frac P{2\pi}\left\|v\right\|_{L^2(d\theta)}\le C\left\|v\right\|_{L^2(d\xi)},
\]
because $d\theta/d\xi=\bar h_{22}/h_{22}$ is bounded above and below, and $P$ is bounded. In the same way $\left\|\mathcal J_\theta\tau\right\|_{L^2(d\theta)}\le C\left\|u\right\|_{L^2(d\xi)}$. Now \eqref{PIII-eq:Wbar} gives $\left|\bar W\right|\le C\left|\bar\tau\right|$, and Lemma~\ref{PIII-lem:U-frame} gives \eqref{PIII-eq:U-mean}.
\end{proof}

\subsection{The angular primitives}\label{PIII-sec:prim}

We now derive the equations satisfied by the primitives $u$ and $v$ of Definition~\ref{PIII-def:uv}. We write
\[
 D_b=\partial_s+b\,\partial_\xi
\]
for the transport operator with the drift $b$ of Lemma~\ref{PIII-lem:circle}. It is applied only to Lipschitz functions. The primitive $\mathcal J$ is the convolution in $\xi$
\[
 \mathcal JF(s,\xi)=\frac1{2\pi}\int_0^{2\pi}(\pi-t)\,F(s,\xi-t)\,dt ,
\]
since the kernel $\pi-t$ on $(0,2\pi)$, extended with period $2\pi$, has the Fourier coefficients $1/(in)$ for $n\ne0$ and $0$ for $n=0$. So $\mathcal J$ acts on distributions in $(s,\xi)$, commutes with $\partial_s$ and with the removal of the mean, and satisfies
\begin{equation}\label{PIII-eq:J}
 \mathcal J\partial_\xi F=F-\bar F,\qquad \left\|\mathcal JF\right\|_2\le\left\|F\right\|_2,\qquad\left\|\mathcal JF\right\|_\infty\le\frac\pi2\left\|F\right\|_\infty ,
\end{equation}
where the second inequality follows from Parseval's identity, as in \eqref{PIII-eq:J-parseval} with $\xi$ in place of $\theta$, and the last constant is $\frac1{2\pi}\int_0^{2\pi}|\pi-t|\,dt$.

The next lemma gives the equations of the primitives and the sizes of their coefficients.

\begin{lemma}[The system for the primitives]\label{PIII-lem:U-regularity}
Let $\tilde x$ satisfy \ref{PIII-I}. Then the primitives $u=\mathcal JW$ and $v=\mathcal JZ$ are locally Lipschitz on the open cylinder $(0,\ell)\times\mathbb S^1$ in the variables $(s,\xi)$, with $u_\xi=W-\bar W$ and $v_\xi=Z$. They satisfy, almost everywhere,
\begin{align}
 D_bu+\mu Z&=A_Wu+B_W\,\mathcal J\mathcal N+C_W,\qquad
 D_bv+\mu Vu_\xi=a_Zv+C_Z,\label{PIII-eq:U-pr}
\end{align}
where $a_W$ and $a_Z$ are given by \eqref{PIII-eq:aWaZ}, and
\begin{align*}
 A_W&=a_W+2\chi Vw_0\bar W,& B_W&=-\chi\left(w_0+\bar W\right),\\
  C_W&=\overline{bW}=-\overline{b_\xi u},& C_Z&=\overline{bZ}=-\overline{b_\xi v}.
\end{align*}
Moreover, there is a constant $C>0$, depending only on $x$, such that, for almost every $s\in(0,\ell)$,
\begin{equation}\label{PIII-eq:U-pr-size}
 \left|A_W\right|+\left|a_Z\right|+\left|B_W\right|\le\frac CR,\qquad\left|C_W\right|+\left|C_Z\right|\le C\,\frac\varepsilon R\,\mathfrak p,\qquad\left\|B_W\,\mathcal J\mathcal N\right\|_\infty\le C\,\frac{\varepsilon^2}R .
\end{equation}
\end{lemma}
\begin{proof}
\step{1}{Applying $\mathcal J$.} The mean in $\xi$ of the equations \eqref{PIII-eq:U-rec} is $\bar W_s=a_W\bar W-\chi w_0\bar{\mathcal N}$ and $0=0$, since $\bar Z=0$ by \eqref{PIII-eq:Wbar}. Subtracting the means and applying $\mathcal J$, with \eqref{PIII-eq:J} and the fact that $\mu$ and $V$ depend only on $s$, we get in distributions
\[
 u_s+bW-\overline{bW}+\mu Z=a_Wu-\chi w_0\,\mathcal J\mathcal N,\qquad
 v_s+bZ-\overline{bZ}+\mu V\left(W-\bar W\right)=a_Zv .
\]

\step{2}{Regularity.} In these two identities all terms except $u_s$ and $v_s$ are bounded on compact sets. So $u_s$ and $v_s$ are bounded there. Together with $u_\xi=W-\bar W$ and $v_\xi=Z$, which are bounded, this shows that $u$ and $v$ are locally Lipschitz.

\step{3}{Rewriting.} Write $bW=b\bar W+bu_\xi$ and $bZ=bv_\xi$. By \eqref{PIII-eq:U-h}, $b=\chi\,\mathcal J\mathcal N-2\chi Vw_0u$, so
\[
 -b\bar W=-\chi\bar W\,\mathcal J\mathcal N+2\chi Vw_0\bar W\,u .
\]
Moving this term to the right side of the first identity of Step~1 gives the first equation of \eqref{PIII-eq:U-pr}, with $C_W=\overline{bW}$. The second equation follows in the same way, with $C_Z=\overline{bZ}$ and $W-\bar W=u_\xi$. Finally, since $\bar b=0$, an integration by parts on the circle gives
\[
 \overline{bW}=\overline{bu_\xi}=-\overline{b_\xi u},\qquad \overline{bZ}=\overline{bv_\xi}=-\overline{b_\xi v}.
\]

\step{4}{The sizes.} We have $|\chi|=|R'|/R\le1/R$, and $V$ and $w_0$ are bounded by \ref{PIII-H2} and \ref{PIII-H3}. By \eqref{PIII-eq:ref2}, $k_2'/k_2=-\chi\left(1+V/k_2^2\right)$ is bounded by $C/R$, and so is $P'/P$, by \eqref{PIII-eq:U-h}. Together with $\left|\bar W\right|\le C\varepsilon$, which follows from \eqref{PIII-eq:Wbar} and $|\bar\tau|\le\varepsilon$, this gives the bounds on $A_W$, $a_Z$ and $B_W$. Since $\left\|b_\xi\right\|_\infty\le C\varepsilon/R$ by \eqref{PIII-eq:U-h}, the Cauchy--Schwarz inequality gives
\[
 \left|C_W\right|=\left|\overline{b_\xi u}\right|\le\left\|b_\xi\right\|_\infty\left\|u\right\|_2\le C\,\frac\varepsilon R\left\|u\right\|_2 ,
\]
and in the same way $\left|C_Z\right|\le C\left(\varepsilon/R\right)\left\|v\right\|_2$. Finally, $\left|\mathcal N\right|\le C\varepsilon^2$, because $\left|W\right|$ and $\left|Z\right|$ are bounded by $C\varepsilon$, and \eqref{PIII-eq:J} gives $\left\|\mathcal J\mathcal N\right\|_\infty\le C\varepsilon^2$.
\end{proof}

In \eqref{PIII-eq:U-pr}, the terms $A_Wu$ and $a_Zv$ are linear in $u$ and $v$, with coefficients bounded by $C/R$, and $C_W$ and $C_Z$ are bounded by $C\left(\varepsilon/R\right)\mathfrak p$, by \eqref{PIII-eq:U-pr-size}. The term $B_W\,\mathcal J\mathcal N$ is bounded by $C\varepsilon^2/R$, and this bound does not involve $\mathfrak p$, because the factors of $\mathcal N=Z^2-VW^2$ are $W$ and $Z$, and not their primitives. The identity that removes it can be seen on a model. We keep in \eqref{PIII-eq:U-pr} only the terms with derivatives of $u$ and $v$, that is, we drop the drift $b$ and the terms $A_Wu$, $B_W\,\mathcal J\mathcal N$, $C_W$, $a_Zv$ and $C_Z$, and we replace $W$ by $u_\xi$. This gives the principal part of \eqref{PIII-eq:U-pr},
\[
 u_s=-\mu\,v_\xi,\qquad v_s=-\mu V\,u_\xi,
\]
in which $\mathcal N=v_\xi^2-Vu_\xi^2$. Since $\mu$ and $V$ depend only on $s$, its solutions satisfy
\[
 \partial_s\left(u\,v_\xi\right)=u_s\,v_\xi+u\,\partial_\xi v_s=-\mu\,v_\xi^2-\mu V\,u\,u_{\xi\xi}=-\mu\,\mathcal N-\mu V\,\partial_\xi\left(u\,u_\xi\right).
\]
We apply $\mathcal J$ and divide by $\mu$. With $j=\mathcal J\left(u\,v_\xi\right)$, we obtain
\[
 \mathcal J\mathcal N=-\frac1\mu\,\partial_sj-V\left(u\,u_\xi-\overline{u\,u_\xi}\right).
\]
The functions $j$ and $u\,u_\xi$ are bounded in $L^2$ by $C\varepsilon\left\|u\right\|_2$. So $\mathcal J\mathcal N$, which is not controlled by $\mathfrak p$, is a derivative in $s$ of a quantity controlled by $\mathfrak p$, up to a term controlled by $\mathfrak p$. This allows the correction of $u$ by a multiple of $j$ in Section~\ref{PIII-sec:first} to remove it. The next lemma establishes this identity for the full system \eqref{PIII-eq:U-pr}: it identifies $\mathcal J\mathcal N$ with a transport derivative, up to a remainder $\mathcal R$, containing the contribution of the dropped terms, which is bounded by $C\left(\varepsilon/R\right)\mathfrak p$.

\begin{lemma}[The quadratic primitive]\label{PIII-lem:U-j}
Let $\tilde x$ satisfy \ref{PIII-I}, and put
\[
 j=\mathcal J\left(uZ\right) .
\]
Then $j$ is locally Lipschitz in the variables $(s,\xi)$ and satisfies, almost everywhere,
\begin{equation}\label{PIII-eq:U-j}
 D_bj=-\mu\,\mathcal J\mathcal N+\mathcal R ,
\end{equation}
where the remainder $\mathcal R$ is given by \eqref{PIII-eq:U-R} below. Moreover, there is a constant $C>0$, depending only on $x$, such that, for almost every $s\in(0,\ell)$,
\[
 \left\|j(s,\cdot)\right\|_2\le C\varepsilon\left\|u(s,\cdot)\right\|_2\qquad\text{and}\qquad\left\|\mathcal R(s,\cdot)\right\|_2\le C\,\frac{\varepsilon}{R(s)}\,\mathfrak p(s).
\]
\end{lemma}
\begin{proof}
\step{1}{The product rule.} The second equation of \eqref{PIII-eq:U-rec} reads
\[
 Z_s=-\partial_\xi\Lambda+a_ZZ,\qquad \Lambda=bZ+\mu VW,
\]
with $\Lambda$ bounded. For the Lipschitz function $u$ the product $u\,\partial_\xi\Lambda$ is the distribution $\partial_\xi\left(u\Lambda\right)-u_\xi\Lambda$. We claim that
\begin{equation}\label{PIII-eq:product}
 \partial_s\left(uZ\right)=u_sZ+u\left(-\partial_\xi\Lambda+a_ZZ\right)\qquad\text{in distributions}.
\end{equation}
Indeed, regularize in $\xi$ with a mollifier $\varphi_\epsilon$. The function $Z_\epsilon=Z*_\xi\varphi_\epsilon$ satisfies $\partial_sZ_\epsilon=-\partial_\xi\Lambda_\epsilon+a_ZZ_\epsilon$ with $\Lambda_\epsilon=\Lambda*_\xi\varphi_\epsilon$, and the right side is bounded. So $Z_\epsilon$ is Lipschitz and $\partial_s\left(uZ_\epsilon\right)=u_sZ_\epsilon+u\,\partial_sZ_\epsilon$ almost everywhere. As $\epsilon\to0$, we have $Z_\epsilon\to Z$ and $\Lambda_\epsilon\to\Lambda$ in $L^1_{\mathrm{loc}}$, and therefore
\[
 u\,\partial_\xi\Lambda_\epsilon=\partial_\xi\left(u\Lambda_\epsilon\right)-u_\xi\Lambda_\epsilon\longrightarrow\partial_\xi\left(u\Lambda\right)-u_\xi\Lambda
\]
in distributions. This proves \eqref{PIII-eq:product}.

\step{2}{The equation of $uZ$.} In \eqref{PIII-eq:product} we substitute $u_s=-bu_\xi-\mu Z+A_Wu+B_W\,\mathcal J\mathcal N+C_W$, from \eqref{PIII-eq:U-pr}, and
\[
 -u\,\partial_\xi\Lambda=-\partial_\xi\left(buZ\right)-\mu V\partial_\xi\left(uW\right)+bu_\xi Z+\mu Vu_\xi W .
\]
The terms $\mp bu_\xi Z$ cancel. Since $u_\xi=W-\bar W$,
\[
 \mu Vu_\xi W-\mu Z^2=-\mu\left(Z^2-VW^2\right)-\mu V\bar WW=-\mu\,\mathcal N-\mu V\bar WW .
\]
We obtain, in distributions,
\begin{equation}\label{PIII-eq:S1}
 \begin{split}
 \partial_s\left(uZ\right)+\partial_\xi\left(buZ\right)&=-\mu\,\mathcal N-\mu V\bar WW-\mu V\partial_\xi\left(uW\right)\\
 &\quad+\left(A_W+a_Z\right)uZ+B_WZ\,\mathcal J\mathcal N+C_WZ .
 \end{split}
\end{equation}

\step{3}{Applying $\mathcal J$.} We subtract the mean of \eqref{PIII-eq:S1} and apply $\mathcal J$, using \eqref{PIII-eq:J}. Since $uZ=j_\xi+\overline{uZ}$,
\[
 \mathcal J\partial_\xi\left(buZ\right)=buZ-\overline{buZ}=bj_\xi+b\,\overline{uZ}-\overline{buZ} .
\]
On the right side, $\mathcal J\left(\bar WW\right)=\bar Wu$, $\mathcal J\partial_\xi\left(uW\right)=uW-\overline{uW}$, $\mathcal J\left(uZ\right)=j$ and $\mathcal JZ=v$, the coefficients being functions of $s$ only. This gives \eqref{PIII-eq:U-j} in distributions, with
\begin{equation}\label{PIII-eq:U-R}
 \begin{split}
 \mathcal R&=-\mu V\bar Wu-\mu V\left(uW-\overline{uW}\right)+\left(A_W+a_Z\right)j\\
 &\quad+B_W\,\mathcal J\left(Z\,\mathcal J\mathcal N\right)+C_Wv+\overline{buZ}-b\,\overline{uZ} .
 \end{split}
\end{equation}
All the terms of \eqref{PIII-eq:U-j} other than $j_s$ are bounded on compact sets, and $j_\xi=uZ-\overline{uZ}$ is bounded. So $j$ is locally Lipschitz, and \eqref{PIII-eq:U-j} holds almost everywhere.

\step{4}{The size of $j$ and $\mathcal R$.} We use the following bounds. The fields $W$, $Z$, $u$, $v$ are bounded by $C\varepsilon$ in $L^\infty$, and $\mathcal N$, $\mathcal J\mathcal N$ by $C\varepsilon^2$. The coefficients $\mu$, $A_W+a_Z$ and $B_W$ are bounded by $C/R$, by \eqref{PIII-eq:U-pr-size} and \eqref{PIII-eq:Wbar}. By \eqref{PIII-eq:J},
\[
 \left\|j\right\|_2\le\left\|uZ\right\|_2\le C\varepsilon\left\|u\right\|_2 ,
\]
which is the first assertion. We bound the terms of $\mathcal R$ one by one.
\begin{enumerate}[label=\textup{(\alph*)},leftmargin=*]
\item Since $\left|\bar W\right|\le C\varepsilon$ and $|W|\le C\varepsilon$, the terms $\mu V\bar Wu$ and $\mu V\left(uW-\overline{uW}\right)$ are bounded in $L^2$ by $(C/R)\,\varepsilon\left\|u\right\|_2$.
\item The term $\left(A_W+a_Z\right)j$ is bounded by $(C/R)\,\varepsilon\left\|u\right\|_2$.
\item For the term $B_W\,\mathcal J\left(Z\,\mathcal J\mathcal N\right)$ we use $Z=v_\xi$ and integrate by parts:
\[
 \mathcal J\left(Z\,\mathcal J\mathcal N\right)=v\,\mathcal J\mathcal N-\overline{v\,\mathcal J\mathcal N}-\mathcal J\left(v\left(\mathcal N-\bar{\mathcal N}\right)\right).
\]
Each term on the right is bounded in $L^2$ by $C\varepsilon^2\left\|v\right\|_2$. So this term is bounded by $(C/R)\,\varepsilon^2\left\|v\right\|_2$. The direct bound $\left\|Z\,\mathcal J\mathcal N\right\|_2\le C\varepsilon^3$ would not be proportional to $\mathfrak p$.
\item For the term $C_Wv$ we have $\left|C_W\right|\le(C\varepsilon/R)\left\|u\right\|_2$ by \eqref{PIII-eq:U-pr-size}, and $\left\|v\right\|_2\le C\varepsilon$.
\item The term $\overline{buZ}-b\,\overline{uZ}$ is bounded by $C\left\|b\right\|_\infty\left\|uZ\right\|_2\le(C\varepsilon/R)\,\varepsilon\left\|u\right\|_2$.
\end{enumerate}
No derivative of $W$ or $Z$ appears.
\end{proof}

\subsection{The first cancellation}\label{PIII-sec:first}

We correct the unknown $u$ by a multiple of $j$.

\begin{definition}[Corrected primitives]\label{PIII-def:Ustar}
Put
\begin{equation}\label{PIII-eq:U-tilde}
 \tilde u=u-R'j,\qquad U_*=\begin{pmatrix}\tilde u\\ v\end{pmatrix},
\end{equation}
and
\[
 \mathsf C=\begin{pmatrix}0&1\\V&0\end{pmatrix},\qquad \mathsf D_0=\begin{pmatrix}2\chi Vw_0^2-\frac{k_2'}{k_2}&0\\0&-2\chi-\frac{k_2'}{k_2}\end{pmatrix}.
\]
The \emph{source} $F_*$ is defined by
\begin{equation}\label{PIII-eq:U-sys}
 D_bU_*+\mu\,\mathsf C\,\partial_\xi U_*=\mathsf D_0U_*+F_* .
\end{equation}
\end{definition}

The matrices $\mathsf C$ and $\mathsf D_0$ depend only on $x$. The next proposition shows that the term $\mathcal J\mathcal N$ does not enter the source, which is bounded by $C\left(\varepsilon/R\right)\mathfrak p$.

\begin{proposition}[First cancellation]\label{PIII-prop:first}
Let $\tilde x$ satisfy \ref{PIII-I}. Then $U_*$ is locally Lipschitz, and there are constants $\varepsilon_2\in(0,\varepsilon_1]$, where $\varepsilon_1$ is the constant of Lemma~\ref{PIII-lem:U-frame}, and $C>0$, depending only on $x$, such that, if $\varepsilon\le\varepsilon_2$, then, for almost every $s\in(0,\ell)$,
\begin{equation}\label{PIII-eq:U-Fstar}
 \left\|F_*(s,\cdot)\right\|_2\le C\,\frac\varepsilon{R(s)}\,\mathfrak p(s).
\end{equation}
Moreover,
\begin{equation}\label{PIII-eq:U-star}
 \bar U_*=0,\qquad \frac1C\,\mathfrak p\le\left\|U_*\right\|_2\le C\,\mathfrak p,\qquad \left\|\partial_\xi U_*\right\|_\infty\le C\varepsilon .
\end{equation}
\end{proposition}
\begin{proof}
\step{1}{The cancellation.} Since $\mu=\left(w_0+\bar W\right)/R$ by \eqref{PIII-eq:Wbar} and $\chi=R'/R$,
\begin{equation}\label{PIII-eq:cancel1}
 B_W+R'\mu=-\frac{R'}R\left(w_0+\bar W\right)+R'\,\frac{w_0+\bar W}R=0 .
\end{equation}

\step{2}{The first equation.} By the Leibniz rule, $D_b\tilde u=D_bu-R''j-R'D_bj$. Substituting \eqref{PIII-eq:U-pr} and \eqref{PIII-eq:U-j}, we obtain
\[
 D_b\tilde u=-\mu Z+A_Wu+\left(B_W+R'\mu\right)\mathcal J\mathcal N+C_W-R''j-R'\mathcal R .
\]
By \eqref{PIII-eq:cancel1} the term with $\mathcal J\mathcal N$ disappears. With $Z=v_\xi$ and $u=\tilde u+R'j$, comparison with the first row of \eqref{PIII-eq:U-sys} gives the first component of $F_*$,
\[
 F_{*,1}=\left(A_W-2\chi Vw_0^2+\frac{k_2'}{k_2}\right)\tilde u+A_WR'j+C_W-R''j-R'\mathcal R .
\]

\step{3}{The second equation.} Since $u_\xi=\tilde u_\xi+R'j_\xi=\tilde u_\xi+R'\left(uZ-\overline{uZ}\right)$, comparison of the second equation of \eqref{PIII-eq:U-pr} with the second row of \eqref{PIII-eq:U-sys} gives the second component of $F_*$,
\[
 F_{*,2}=-\mu VR'\left(uZ-\overline{uZ}\right)+\left(a_Z+2\chi+\frac{k_2'}{k_2}\right)v+C_Z .
\]

\step{4}{The size of $F_*$.} By the definitions of $A_W$, $a_W$ and $a_Z$,
\[
 A_W-2\chi Vw_0^2+\frac{k_2'}{k_2}=\frac{k_2'}{k_2}-\frac{P'}P+2\chi Vw_0\bar W,\qquad a_Z+2\chi+\frac{k_2'}{k_2}=-\left(\frac{P'}P-\frac{k_2'}{k_2}\right),
\]
and both are $O(\varepsilon/R)$ by \eqref{PIII-eq:U-h}. By Lemma~\ref{PIII-lem:U-j}, $\left\|\tilde u\right\|_2\le C\left\|u\right\|_2$, and the terms $A_WR'j$, $R''j$ and $R'\mathcal R$ are bounded by $C(\varepsilon/R)\,\mathfrak p$, since $\left|A_W\right|\le C/R$ and $\left|R'\right|\le1$, $\left|R''\right|\le C$. The constants $C_W$ and $C_Z$ are bounded by $(C\varepsilon/R)\,\mathfrak p$, by \eqref{PIII-eq:U-pr-size}. Finally, $\left\|\mu VR'\left(uZ-\overline{uZ}\right)\right\|_2\le(C/R)\,\varepsilon\left\|u\right\|_2$.

\step{5}{The properties \eqref{PIII-eq:U-star}.} The functions $u$, $v$ and $j$ have zero mean, so $\bar U_*=0$. By Lemma~\ref{PIII-lem:U-j}, $\left\|\tilde u-u\right\|_2\le C\varepsilon\left\|u\right\|_2$, which gives the equivalence of $\left\|U_*\right\|_2$ and $\mathfrak p$, after choosing $\varepsilon_2\le\varepsilon_1$ so that $C\varepsilon_2\le\frac12$. Finally,
\[
 \partial_\xi\tilde u=W-\bar W-R'\left(uZ-\overline{uZ}\right),\qquad\partial_\xi v=Z,
\]
and both are bounded by $C\varepsilon$.
\end{proof}

For the convenience of the reader, Table~\ref{PIII-tab:sizes} collects the sizes of the quantities used in this section. The quantities $\mu_0$ and $\sigma$ are defined in the next subsection.

\begin{table}[ht]
\centering
\small
\renewcommand{\arraystretch}{1.25}
\begin{tabular}{ll}
\hline
quantity & size\\
\hline
$\chi$, $\mu$, $\mu_0$, $a_W$, $a_Z$, $A_W$, $B_W$, $k_2'/k_2$ & $O(1/R)$ in $L^\infty$\\
$R'$, $R''$, $V$, $w_0$, $\chi/\mu$ & $O(1)$ in $L^\infty$\\
$W$, $Z$, $u$, $v$ & $O(\varepsilon)$ in $L^\infty$\\
$\mathcal N$, $\mathcal J\mathcal N$, $\sigma_\xi$ & $O(\varepsilon^2)$ in $L^\infty$\\
$b$, $b_\xi$, $P'/P-k_2'/k_2$, $A_W-2\chi Vw_0^2+k_2'/k_2$, $a_Z+2\chi+k_2'/k_2$ & $O(\varepsilon/R)$ in $L^\infty$\\
$\bar W$ and $\mu-\mu_0$ & $O(\varepsilon\,\mathfrak p)$ and $O(\varepsilon\,\mathfrak p/R)$\\
$j$, $\tilde u-u$ & $O(\varepsilon)\left\|u\right\|_2$ in $L^2$\\
$C_W$, $C_Z$, $\mathcal R$, $F_*$ & $O(\varepsilon/R)\,\mathfrak p$ in $L^2$\\
\hline
\end{tabular}
\caption{Sizes of the quantities of Section~\ref{PIII-sec:C2-uniqueness}. The constants are uniform on the open meridian, and the $L^2$ norms are sectional.}
\label{PIII-tab:sizes}
\end{table}

\subsection{The second cancellation: a change of angle}\label{PIII-sec:second}

The system \eqref{PIII-eq:U-sys} still contains the drift $b$, which by \eqref{PIII-eq:U-h} contains the quadratic primitive $\chi\,\mathcal J\mathcal N$. We remove it by a change of angle built from the same function $j$.

\begin{definition}[The corrected angle]\label{PIII-def:zeta}
Put
\begin{equation}\label{PIII-eq:U-sigma}
 \sigma=\frac \chi\mu\,j,\qquad \zeta=\xi+\sigma(s,\xi),\qquad \mu_0=\frac1{Rk_2},
\end{equation}
and let $\widehat U$ be the function $U_*$ in the variables $(s,\zeta)$, that is, $\widehat U\left(s,\zeta(s,\xi)\right)=U_*(s,\xi)$. The remainders $R_\sigma$ and $\widehat F$ are defined by
\begin{equation}\label{PIII-eq:U-drift}
 b+D_b\sigma=-2\chi Vw_0u+R_\sigma
\end{equation}
and
\begin{equation}\label{PIII-eq:U-ref}
 \partial_s\widehat U+\mu_0\,\mathsf C\,\partial_\zeta\widehat U=\mathsf D_0\widehat U+\widehat F .
\end{equation}
\end{definition}

The number $\mu_0$ is the value of $\mu$ when $\tilde x=x$, and $\mu-\mu_0=\bar W/R$ by \eqref{PIII-eq:Wbar}. In the angle $\zeta$ the drift disappears, $\mu$ is replaced by $\mu_0$, and the system has coefficients that depend only on $x$, up to a source bounded by $C\varepsilon/R$ times the unknown.

\begin{proposition}[Second cancellation]\label{PIII-prop:second}
Let $\tilde x$ satisfy \ref{PIII-I}. Then there is $\varepsilon_3\in(0,\varepsilon_2]$, depending only on $x$, such that the following hold for $\varepsilon\le\varepsilon_3$:
\begin{enumerate}[label=\textup{(\roman*)}]
\item The function $\sigma$ is locally Lipschitz, and
\[
 \left\|\sigma_\xi\right\|_\infty\le C\varepsilon^2\le\frac12,\qquad\left\|\sigma_\xi(s,\cdot)\right\|_2\le C\varepsilon\,\mathfrak p(s).
\]
In particular, $\zeta$ is a Lipschitz angle of period $2\pi$, the Jacobian $1+\sigma_\xi$ lies in $\left[\frac12,2\right]$, and $(s,\xi)\mapsto(s,\zeta)$ is bi-Lipschitz on compact strips.
\item The drift $b+D_b\sigma$ of the new angle and the remainder $R_\sigma$ satisfy
\begin{equation}\label{PIII-eq:U-drift-est}
 \left\|R_\sigma\right\|_2\le C\,\frac\varepsilon R\,\mathfrak p,\qquad \left\|b+D_b\sigma\right\|_2\le\frac CR\,\mathfrak p .
\end{equation}
\item The function $\widehat U$ is locally Lipschitz, and
\begin{equation}\label{PIII-eq:U-ref-est}
 \left\|\widehat F(s,\cdot)\right\|_{L^2_\zeta}\le C\,\frac{\varepsilon}{R(s)}\left\|\widehat U(s,\cdot)\right\|_{L^2_\zeta}\qquad\text{for almost every }s\in(0,\ell) .
\end{equation}
\item The mean of $\widehat U$ in $\zeta$ is small:
\begin{equation}\label{PIII-eq:U-zero}
 \left|\frac1{2\pi}\int_0^{2\pi}\widehat U\,d\zeta\right|\le C\varepsilon^2\left\|\widehat U(s,\cdot)\right\|_{L^2_\zeta} .
\end{equation}
\end{enumerate}
\end{proposition}
\begin{proof}
\step{1}{The size of $\sigma$.} By \eqref{PIII-eq:Wbar}, $\chi/\mu=R'/\left(w_0+\bar W\right)=R'P/(2\pi)$, which is bounded and locally Lipschitz. So $\sigma$ is locally Lipschitz, like $j$. Moreover,
\[
 \sigma_\xi=\frac \chi\mu\left(uZ-\overline{uZ}\right),
\]
so $\left\|\sigma_\xi\right\|_\infty\le C\varepsilon^2$. Since removing the mean is a contraction in $L^2$,
\[
 \left\|\sigma_\xi(s,\cdot)\right\|_2\le C\left\|Z(s,\cdot)\right\|_\infty\left\|u(s,\cdot)\right\|_2\le C\varepsilon\,\mathfrak p(s).
\]
We choose $\varepsilon_3$ so that $C\varepsilon_3^2\le\frac12$. Then $\frac12\le\zeta_\xi=1+\sigma_\xi\le2$, and (i) follows. The map $(s,\xi)\mapsto(s,\zeta)$ need not extend to the poles.

\step{2}{The cancellation in the drift.} By the Leibniz rule and \eqref{PIII-eq:U-j},
\[
 D_b\sigma=\left(\frac \chi\mu\right)'j+\frac \chi\mu\,D_bj=-\chi\,\mathcal J\mathcal N+\left(\frac \chi\mu\right)'j+\frac \chi\mu\,\mathcal R .
\]
Here the factor $\chi/\mu$ multiplies $-\mu\,\mathcal J\mathcal N$ and gives $-\chi\,\mathcal J\mathcal N$. Adding $b=\chi\,\mathcal J\mathcal N-2\chi Vw_0u$ from \eqref{PIII-eq:U-h}, the quadratic primitive cancels, and comparison with \eqref{PIII-eq:U-drift} gives
\[
 R_\sigma=\left(\frac \chi\mu\right)'j+\frac \chi\mu\,\mathcal R .
\]
Since $\left(\chi/\mu\right)'=\left(R''P+R'P'\right)/(2\pi)=O(1/R)$, Lemma~\ref{PIII-lem:U-j} gives $\left\|R_\sigma\right\|_2\le C(\varepsilon/R)\,\mathfrak p$. Finally, $\left\|2\chi Vw_0u\right\|_2\le(C/R)\left\|u\right\|_2$. This proves (ii).

\step{3}{The system in the new angle.} Since $U_*$ is Lipschitz and $(s,\xi)\mapsto(s,\zeta)$ is bi-Lipschitz, $\widehat U$ is Lipschitz, and the chain rule \ref{PIII-C2} gives, almost everywhere,
\[
 \partial_\xi U_*=\left(1+\sigma_\xi\right)\partial_\zeta\widehat U,\qquad \partial_sU_*=\partial_s\widehat U+\sigma_s\,\partial_\zeta\widehat U .
\]
Hence
\[
 D_bU_*=\partial_s\widehat U+\left(\sigma_s+b\left(1+\sigma_\xi\right)\right)\partial_\zeta\widehat U=\partial_s\widehat U+\left(b+D_b\sigma\right)\partial_\zeta\widehat U .
\]
Substituting in \eqref{PIII-eq:U-sys} and writing $\mu\left(1+\sigma_\xi\right)=\mu_0+\left(\mu-\mu_0\right)+\mu\sigma_\xi$, comparison with \eqref{PIII-eq:U-ref} gives
\[
 \widehat F=F_*-\left(b+D_b\sigma\right)\partial_\zeta\widehat U-\left(\mu-\mu_0+\mu\sigma_\xi\right)\mathsf C\,\partial_\zeta\widehat U .
\]

\step{4}{The size of $\widehat F$.} Since the Jacobian $1+\sigma_\xi$ lies in $\left[\frac12,2\right]$, the sectional $L^2$ norms in $\xi$ and in $\zeta$ are equivalent. In particular, $\left\|\widehat U(s,\cdot)\right\|_{L^2_\zeta}$ is equivalent to $\mathfrak p(s)$, by \eqref{PIII-eq:U-star}. Also by \eqref{PIII-eq:U-star},
\[
 \left\|\partial_\zeta\widehat U\right\|_\infty=\left\|\left(1+\sigma_\xi\right)^{-1}\partial_\xi U_*\right\|_\infty\le C\varepsilon .
\]
We bound the three terms of $\widehat F$ in $L^2$.
\begin{enumerate}[label=\textup{(\alph*)},leftmargin=*]
\item $\left\|F_*\right\|_2\le C(\varepsilon/R)\,\mathfrak p$, by \eqref{PIII-eq:U-Fstar}.
\item The advective term is bounded by $\left\|b+D_b\sigma\right\|_2\,C\varepsilon\le C(\varepsilon/R)\,\mathfrak p$, by \eqref{PIII-eq:U-drift-est}. Here the drift is measured in $L^2$ and $\partial_\zeta\widehat U$ in $L^\infty$.
\item In the last term, $\left|\mu-\mu_0\right|=\left|\bar W\right|/R\le C\varepsilon\,\mathfrak p/R$ by \eqref{PIII-eq:U-mean}, and $\left\|\partial_\zeta\widehat U\right\|_2\le C\varepsilon$. This is the point at which the bound \eqref{PIII-eq:U-mean} on the angular mean, and hence Lemma~\ref{PIII-lem:U-frame}, is indispensable in the estimate of the source: the bound $\left|\bar W\right|\le C\varepsilon$ alone would give a term of size $\varepsilon^2/R$, which is not proportional to $\mathfrak p$. The part with $\sigma_\xi$ is bounded by $\mu\left\|\sigma_\xi\right\|_2\,C\varepsilon\le C\left(\varepsilon^2/R\right)\mathfrak p$, by (i).
\end{enumerate}
This proves (iii).

\step{5}{The mean.} By the change of variables $\zeta=\xi+\sigma$ and $\bar U_*=0$,
\[
 \int_0^{2\pi}\widehat U\,d\zeta=\int_0^{2\pi}U_*\left(1+\sigma_\xi\right)d\xi=\int_0^{2\pi}U_*\,\sigma_\xi\,d\xi ,
\]
and $\left\|\sigma_\xi\right\|_\infty\le C\varepsilon^2$ gives (iv).
\end{proof}

In \eqref{PIII-eq:U-ref} the left side and the matrix $\mathsf D_0$ are those of $x$, and the competitor enters only through the source $\widehat F$. By \eqref{PIII-eq:U-ref-est}, the sectional $L^2$ norm of $\widehat F$ is bounded by $C\varepsilon/R$ times that of $\widehat U$ itself, without derivatives of $\widehat U$. The derivative $\partial_\zeta\widehat U$ occurs in $\widehat F$, but only multiplied by factors that are bounded in $L^2$ by $C\,\mathfrak p/R$, and it is estimated in $L^\infty$ by $C\varepsilon$. This is the estimate required by the absorption in Section~\ref{PIII-sec:outline}.

\subsection{The polar form and the conclusion}\label{PIII-sec:polar}

We now pass to the reciprocal variable $\varsigma$ of \eqref{A-eq:reciprocal}, which by \ref{PIII-H1} maps the open meridian onto $\R$, and to the Fourier modes in $\zeta$. For the spheres of Theorem~\ref{A1-thm:C2}, $a=a_\eta(\varsigma)$, and neither $\varsigma$ nor $a$ depends on $\lambda$ or on $\delta$ (Section~\ref{PII-sec:affine}).

For an integer $m$, the Fourier mode $e^{im\zeta}$ of the left side of \eqref{PIII-eq:U-ref} involves the matrix $-im\mu_0\,\mathsf C+\mathsf D_0$. The next lemma conjugates it to the first-order form of the mode operator.

\begin{lemma}[Conjugation]\label{PIII-lem:conj}
Put
\[
 \mathcal L=\begin{pmatrix}\dfrac1{R^2k_2^3}&0\\[2mm]0&\dfrac i{R^2k_2}\end{pmatrix},\qquad J_a=\begin{pmatrix}0&1\\-a&0\end{pmatrix}.
\]
Then, for every integer $m$,
\begin{equation}\label{PIII-eq:U-conj}
 -im\mu_0\,\mathsf C+\mathsf D_0=\mathcal L'\mathcal L^{-1}+\frac{k_2}R\,\mathcal L\,mJ_a\,\mathcal L^{-1} .
\end{equation}
\end{lemma}
\begin{proof}
Let $\mathcal L_{11}$ and $\mathcal L_{22}$ be the diagonal entries of $\mathcal L$. Off the diagonal, the right side has the entries
\[
 \frac{k_2}R\,m\,\frac{\mathcal L_{11}}{\mathcal L_{22}}=-\frac{im}{Rk_2}=-im\mu_0\qquad\text{and}\qquad
 -\frac{k_2}R\,ma\,\frac{\mathcal L_{22}}{\mathcal L_{11}}=-\frac{im\,a\,k_2^3}R=-im\mu_0V,
\]
where we used $V=ak_2^4$ from \eqref{PIII-eq:ref1}. These are the entries of $-im\mu_0\,\mathsf C$. On the diagonal, $R'/R=\chi$ gives
\[
 \frac{\mathcal L_{22}'}{\mathcal L_{22}}=-2\chi-\frac{k_2'}{k_2},\qquad \frac{\mathcal L_{11}'}{\mathcal L_{11}}=-2\chi-3\frac{k_2'}{k_2} .
\]
By \eqref{PIII-eq:ref2}, $-2\chi-2k_2'/k_2=2\chi V/k_2^2=2\chi Vw_0^2$. So $\mathcal L_{11}'/\mathcal L_{11}=2\chi Vw_0^2-k_2'/k_2$, and the diagonal of $\mathcal L'\mathcal L^{-1}$ is $\mathsf D_0$.
\end{proof}

The conjugation by $\mathcal L$ and the reciprocal variable $\varsigma$ of \eqref{A-eq:reciprocal} turn the unknown $\widehat U$ into the polar variables.

\begin{definition}[Polar variables]\label{PIII-def:Y}
For $\varepsilon\le\varepsilon_3$, as functions of $(\varsigma,\zeta)\in\R\times\mathbb S^1$, put
\[
 Y=\mathcal L^{-1}\widehat U,\qquad F=\frac{ds}{d\varsigma}\,\mathcal L^{-1}\widehat F=\frac R{k_2}\,\mathcal L^{-1}\widehat F,
\]
with Fourier coefficients in $\zeta$
\[
 Y_m(\varsigma)=\frac1{2\pi}\int_0^{2\pi}e^{-im\zeta}\,Y\,d\zeta,\qquad F_m(\varsigma)=\frac1{2\pi}\int_0^{2\pi}e^{-im\zeta}\,F\,d\zeta .
\]
\end{definition}

The following proposition records what has been shown so far. The spectral gap has not yet been used.

\begin{proposition}[Reduction to the modal equations]\label{PIII-prop:reduction}
Let $\tilde x$ satisfy \ref{PIII-I}, and let $\varepsilon\le\varepsilon_3$. Then the following hold, where $\varepsilon_3$ and $C$ depend only on $x$, and not on the constant $c$ of \eqref{PIII-eq:U-gap-a}:
\begin{enumerate}[label=\textup{(\roman*)}]
\item The fields $Y$ and $F$ belong to $L^2\left(\R\times\mathbb S^1,d\varsigma\,d\zeta\right)$, and for almost every $\varsigma$
\[
 \left\|F(\varsigma,\cdot)\right\|_{L^2_\zeta}\le C\varepsilon\left\|Y(\varsigma,\cdot)\right\|_{L^2_\zeta} .
\]
\item For every integer $m$, in the sense of distributions on $\R$,
\begin{equation}\label{PIII-eq:U-polar}
 \partial_\varsigma Y_m=m\begin{pmatrix}0&1\\-a&0\end{pmatrix}Y_m+F_m .
\end{equation}
\item The following two estimates hold:
\begin{equation}\label{PIII-eq:U-global}
 \begin{aligned}
 \left(\sum_m\left\|F_m\right\|^2_{L^2(d\varsigma)}\right)^{1/2}&\le C\varepsilon\left(\sum_m\left\|Y_m\right\|^2_{L^2(d\varsigma)}\right)^{1/2},\\
 \left\|Y_0\right\|_{L^2(d\varsigma)}&\le C\varepsilon^2\left(\sum_m\left\|Y_m\right\|^2_{L^2(d\varsigma)}\right)^{1/2}.
 \end{aligned}
\end{equation}
\item If $Y=0$, then $S=S_0$ almost everywhere.
\end{enumerate}
No condition at the poles is imposed.
\end{proposition}
\begin{proof}
\step{1}{The modal equations in $s$.} Let $\widehat U_m(s)$ and $\widehat F_m(s)$ be the Fourier coefficients in $\zeta$ of $\widehat U$ and $\widehat F$. The coefficient $\widehat U_m$ is locally Lipschitz. By Fubini's theorem, for almost every $s$ the derivative $\partial_s\widehat U(s,\zeta)$ exists and \eqref{PIII-eq:U-ref} holds for almost every $\zeta$. The difference quotients in $s$ are bounded by the local Lipschitz constant, so dominated convergence gives
\[
 \widehat U_m'(s)=\frac1{2\pi}\int_0^{2\pi}e^{-im\zeta}\,\partial_s\widehat U\,d\zeta\qquad\text{for almost every }s .
\]
Integration by parts on the circle, valid for the Lipschitz function $\widehat U(s,\cdot)$, gives $\frac1{2\pi}\int e^{-im\zeta}\,\partial_\zeta\widehat U\,d\zeta=im\,\widehat U_m$. Since $\mu_0$, $\mathsf C$ and $\mathsf D_0$ depend only on $s$, \eqref{PIII-eq:U-ref} gives
\[
 \widehat U_m'=\left(-im\mu_0\,\mathsf C+\mathsf D_0\right)\widehat U_m+\widehat F_m\qquad\text{for almost every }s .
\]

\step{2}{The polar form.} The matrix $\mathcal L(s)$ is smooth and invertible on the open meridian, and $Y_m=\mathcal L^{-1}\widehat U_m$. By Step~1 and Lemma~\ref{PIII-lem:conj},
\[
 Y_m'=-\mathcal L^{-1}\mathcal L'\mathcal L^{-1}\widehat U_m+\mathcal L^{-1}\widehat U_m'=\frac{k_2}R\,mJ_a\,Y_m+\mathcal L^{-1}\widehat F_m .
\]
Multiplying by $ds/d\varsigma=R/k_2$, from \eqref{PIII-eq:ref1}, gives \eqref{PIII-eq:U-polar} for almost every $\varsigma$. It holds in distributions on $\R$ because $Y_m$ is locally absolutely continuous. This proves (ii), once (i) is known.

\step{3}{The weights at the poles.} The function $k_2$ is bounded above and has a positive minimum, and the entries of $\mathcal L^{-1}$ are $R^2k_2^3$ and $-iR^2k_2$. Hence, on every section,
\[
 \frac1C\,R^2\left\|\widehat U\right\|_{L^2_\zeta}\le\left\|Y\right\|_{L^2_\zeta}\le C\,R^2\left\|\widehat U\right\|_{L^2_\zeta} .
\]
Since $d\varsigma=\left(k_2/R\right)ds$ and $\widehat U$ is bounded,
\[
 \left\|Y\right\|^2_{L^2(d\varsigma\,d\zeta)}\le C\iint R^4\left|\widehat U\right|^2\frac{k_2}R\,ds\,d\zeta\le C\iint R^3\left|\widehat U\right|^2ds\,d\zeta<\infty .
\]
For the source, \eqref{PIII-eq:U-ref-est} and the factor $ds/d\varsigma=R/k_2$ give
\[
 \left\|F\right\|_{L^2_\zeta}\le C\,\frac R{k_2}\,R^2\,\frac\varepsilon R\left\|\widehat U\right\|_{L^2_\zeta}\le C\varepsilon\left\|Y\right\|_{L^2_\zeta}
\]
on almost every section. The factor $R$ from the change of variable compensates the factor $1/R$ of the source. This proves (i).

\step{4}{The global estimates.} By Parseval's identity on almost every section and integration in $\varsigma$,
\[
 \left\|Y\right\|^2_{L^2(d\varsigma\,d\zeta)}=2\pi\sum_m\left\|Y_m\right\|^2_{L^2(d\varsigma)},
\]
and similarly for $F$. So the first estimate of \eqref{PIII-eq:U-global} follows from (i). For the second, $\widehat U_0$ is the mean of $\widehat U$ in $\zeta$, so \eqref{PIII-eq:U-zero} and Step~3 give $\left|Y_0(\varsigma)\right|\le C\varepsilon^2\left\|Y(\varsigma,\cdot)\right\|_{L^2_\zeta}$, and we integrate in $\varsigma$. In particular, $Y_m,F_m\in L^2(\R)$.

\step{5}{Recovering $S$.} Let $Y=0$. Then $\widehat U=0$, so $U_*=0$ and $\tilde u=v=0$. Hence $Z=v_\xi=0$, so $j=\mathcal J\left(uZ\right)=0$ and $u=\tilde u+R'j=0$. Thus $W$ is constant in the angle, and \eqref{PIII-eq:U-mean} gives $W=\bar W=0$. Therefore, $h_{12}=0$ and $h_{22}=k_2$ almost everywhere, and the Gauss equation in \eqref{PIII-eq:U-gc} gives $h_{11}=-V/k_2=k_1$ almost everywhere. This proves (iv).
\end{proof}

The next remark compares the polar equations with the linearized problem.

\begin{remark}[Consistency with the linearized problem]\label{PIII-rem:linear}
The left side of \eqref{PIII-eq:U-ref} can be checked independently of the cancellations: it is the linearization of the Gauss--Codazzi system \eqref{PIII-eq:U-gc} at $S_0$. To do this, we expand every quantity in powers of the components $h_{11}-k_1$, $h_{12}$ and $\tau$ of $S-S_0$, and we discard the terms of degree at least $2$, which we call quadratic. The Gauss equation gives $h_{11}-k_1=-k_1\tau/k_2$, and, using $k_2'=\chi\left(k_1-k_2\right)$, the Codazzi equations become
\[
 \partial_sh_{12}=\frac{\partial_\theta\left(h_{11}-k_1\right)}R-2\chi h_{12},\qquad \partial_s\tau=\frac{\partial_\theta h_{12}}R-\chi\left(1+\frac{k_1}{k_2}\right)\tau .
\]
Formally, $W=-\tau/k_2^2$ and $Z=h_{12}/k_2$, while $j$ and $\sigma$ are quadratic. The angles $\xi$ and $\zeta$ differ from $\theta$ by terms of degree $1$, and $\widehat U$ is itself of degree $1$, so this difference changes $\widehat U$ only by quadratic terms. Hence, in a Fourier mode $m\ne0$, the components of $\widehat U$ are $\hat u_m=-\tau_m/\left(im\,k_2^2\right)$ and $\hat v_m=\left(h_{12}\right)_m/\left(im\,k_2\right)$. Substituting the linearized equations, and using $k_2'/k_2=\chi\left(k_1/k_2-1\right)$, $Vw_0^2=-k_1/k_2$ and $\mu_0=1/(Rk_2)$, one finds
\begin{gather*}
 \hat u_m'+im\mu_0\hat v_m=\chi\left(1-\frac{3k_1}{k_2}\right)\hat u_m=\left(2\chi Vw_0^2-\frac{k_2'}{k_2}\right)\hat u_m,\\
 \hat v_m'+im\mu_0V\hat u_m=\left(-2\chi-\frac{k_2'}{k_2}\right)\hat v_m ,
\end{gather*}
which is \eqref{PIII-eq:U-ref} with $\widehat F=0$. Every term of $\widehat F$ is a product of two quantities that vanish at $S_0$ (Table~\ref{PIII-tab:sizes}), as it must be.

Since $\widehat F=0$ at this level, Definition~\ref{PIII-def:Y} gives $F_m=0$ in \eqref{PIII-eq:U-polar}. Writing $Y_m=\left(Q_m,B_m\right)$, where $Q_m=R^2k_2^3\hat u_m$, the equations \eqref{PIII-eq:U-polar} become $\partial_\varsigma Q_m=mB_m$ and $\partial_\varsigma B_m=-maQ_m$, so $H_mQ_m=0$, with $H_m=-\partial_\varsigma^2-m^2a$. Thus, at the linear level, the reduction leads to the operators that Proposition~\ref{A-prop:infinitesimal} obtains independently from the modal equations of Cohn-Vossen. This check concerns the linear part only: the cancellations of Propositions~\ref{PIII-prop:first} and~\ref{PIII-prop:second} concern the quadratic terms, which the linearization does not see.
\end{remark}

The spectral gap enters through the next lemma, which inverts the modal equations \eqref{PIII-eq:U-polar} uniformly in the frequency.

\begin{lemma}[Uniform polar inverse]\label{PIII-lem:U-inverse}
Let $a$ be a bounded real function on $\R$ that satisfies \eqref{PIII-eq:U-gap-a} with a constant $c\in(0,1]$, and put $A_0=\max\left\{\sup a,0\right\}$. Let $m\ne0$ be an integer and $F_m\in L^2\left(\R;\C^2\right)$. Then every solution $Y_m\in L^2\left(\R;\C^2\right)$ of \eqref{PIII-eq:U-polar} in the sense of distributions satisfies
\[
 \left\|Y_m\right\|_{L^2}\le\frac{C_0}c\left\|F_m\right\|_{L^2},
\]
where $C_0$ depends only on $A_0$. In particular, it does not depend on $m$.
\end{lemma}
\begin{proof}
In this proof a prime denotes $d/d\varsigma$, $n=|m|$, and $C_0$ denotes constants that depend only on $A_0$. We write
\[
 Y_m=\begin{pmatrix}Q\\ B\end{pmatrix},\qquad F_m=\begin{pmatrix}F_1\\ F_2\end{pmatrix},\qquad H_m=-\partial_\varsigma^2-m^2a .
\]
Since $a$ is bounded, $H_m$ is self-adjoint in $L^2(\R)$ with domain $H^2(\R)$, and by hypothesis $\left|E\right|\ge cn$ for every $E\in\operatorname{spec}H_m$.

\step{1}{A scalar equation.} The system \eqref{PIII-eq:U-polar} reads $Q'=mB+F_1$ and $B'=-maQ+F_2$ in distributions. Differentiating the first equation and substituting the second, we obtain
\begin{equation}\label{PIII-eq:scalar}
 H_mQ=-mF_2-\partial_\varsigma F_1 ,
\end{equation}
where the right side is a distribution in $H^{-1}(\R)$.

\step{2}{A positive comparison operator.} Since $a\le A_0$, we have $H_m\ge-A_0m^2$. So
\[
 T_m=H_m+\left(A_0+1\right)m^2
\]
is a positive self-adjoint operator with form domain $H^1(\R)$, and
\[
 \left\|T_m^{1/2}\psi\right\|_2^2\ge\left\|\psi'\right\|_2^2+m^2\left\|\psi\right\|_2^2\qquad\text{for }\psi\in H^1(\R).
\]
Hence $\left\|m\,T_m^{-1/2}\right\|_{2\to2}\le1$ and $\left\|\partial_\varsigma T_m^{-1/2}\right\|_{2\to2}\le1$. By duality, $T_m^{-1/2}\partial_\varsigma$, defined on $C_c^\infty$, extends to an operator on $L^2$ of norm at most $1$. Put
\[
 A_m=-m\,T_m^{-1/2}F_2-T_m^{-1/2}\partial_\varsigma F_1\in L^2,\qquad \left\|A_m\right\|_2\le\left\|F_2\right\|_2+\left\|F_1\right\|_2 .
\]

\step{3}{Two spectral multipliers.} Consider the functions
\[
 g_m(E)=\frac{\left(E+\left(A_0+1\right)m^2\right)^{1/2}}E,\qquad \tilde g_m(E)=\frac{E+\left(A_0+1\right)m^2}E
\]
on $\operatorname{spec}H_m\subset\left[-A_0m^2,\infty\right)$. For $\left|E\right|\le\left(A_0+1\right)m^2$ the numerators are at most $\left(2\left(A_0+1\right)\right)^{1/2}n$ and $2\left(A_0+1\right)n^2$, and $\left|E\right|\ge cn$. For $E>\left(A_0+1\right)m^2$ both functions are at most $2\le2/c$. Hence
\[
 \sup_{\operatorname{spec}H_m}\left|g_m\right|\le\frac{C_0}c,\qquad\sup_{\operatorname{spec}H_m}\left|\tilde g_m\right|\le\frac{C_0\,n}c .
\]

\step{4}{A solution with bounds.} Define $Q^\sharp=g_m\left(H_m\right)A_m$ by the functional calculus. Then
\[
 \left\|Q^\sharp\right\|_2\le\frac{C_0}c\left\|A_m\right\|_2 .
\]
Moreover, $T_m^{1/2}Q^\sharp=\tilde g_m\left(H_m\right)A_m$ lies in $L^2$, so that
\[
 \left\|\partial_\varsigma Q^\sharp\right\|_2\le\left\|\partial_\varsigma T_m^{-1/2}\right\|_{2\to2}\left\|\tilde g_m\left(H_m\right)A_m\right\|_2\le\frac{C_0\,n}c\left\|A_m\right\|_2 .
\]
For $\psi\in C_c^\infty(\R)$, since $E\,g_m(E)=\left(E+\left(A_0+1\right)m^2\right)^{1/2}$, the functional calculus gives
\[
 \ip{Q^\sharp}{H_m\psi}=\ip{A_m}{T_m^{1/2}\psi} ,
\]
and by the definition of $A_m$ and duality the right side is the pairing of $-mF_2-\partial_\varsigma F_1$ with $\psi$. Thus $Q^\sharp$ solves \eqref{PIII-eq:scalar} in distributions.

\step{5}{Uniqueness.} The difference $Q-Q^\sharp$ lies in $L^2$ and solves $H_m\left(Q-Q^\sharp\right)=0$ in distributions. Hence $\left(Q-Q^\sharp\right)''=-m^2a\left(Q-Q^\sharp\right)\in L^2$, so $Q-Q^\sharp$ lies in the domain of $H_m$. Since $0\notin\operatorname{spec}H_m$, it vanishes. Therefore, $Q=Q^\sharp$, and by Steps~2 and~4
\[
 \left\|Q\right\|_2+\frac1n\left\|Q'\right\|_2\le\frac{C_0}c\left\|F_m\right\|_2 .
\]

\step{6}{The second component.} From $mB=Q'-F_1$ we get $\left\|B\right\|_2\le n^{-1}\left\|Q'\right\|_2+\left\|F_1\right\|_2\le\left(C_0/c\right)\left\|F_m\right\|_2$, since $c\le1$.
\end{proof}

We can now prove the main result of this section.

\begin{proof}[Proof of Theorem~\ref{PIII-thm:C11-uniqueness}]
Let $\varepsilon\le\min\left\{\varepsilon_3,\frac12\min k_2\right\}$, and write $\left\|\cdot\right\|$ for the norm of $L^2(d\varsigma)$.

\step{1}{Absorption.} By Proposition~\ref{PIII-prop:reduction}, the coefficients $Y_m$ and $F_m$ lie in $L^2(\R)$ and satisfy \eqref{PIII-eq:U-polar}. Lemma~\ref{PIII-lem:U-inverse}, applied to every $m\ne0$, and the two estimates \eqref{PIII-eq:U-global} give
\begin{align*}
 \left(\sum_m\left\|Y_m\right\|^2\right)^{1/2}&\le\left(\sum_{m\ne0}\left\|Y_m\right\|^2\right)^{1/2}+\left\|Y_0\right\|\\
 &\le\frac{C_0}c\left(\sum_m\left\|F_m\right\|^2\right)^{1/2}+C\varepsilon^2\left(\sum_m\left\|Y_m\right\|^2\right)^{1/2}\\
 &\le\left(\frac{C_0C}c\,\varepsilon+C\varepsilon^2\right)\left(\sum_m\left\|Y_m\right\|^2\right)^{1/2}.
\end{align*}
The sums are finite by Proposition~\ref{PIII-prop:reduction}(i). We choose $\varepsilon_0\le\min\left\{\varepsilon_3,\frac12\min k_2\right\}$, so that \ref{PIII-I} holds, and so small that the factor on the right is less than $1$ for $\varepsilon<\varepsilon_0$. Then $Y=0$.

\step{2}{Congruence.} By Proposition~\ref{PIII-prop:reduction}(iv), $S=S_0$ almost everywhere. So the second fundamental forms of $\tilde x$ and $x$ agree almost everywhere on the open cylinder, which is connected, and Lemma~\ref{PIII-lem:C11-GC}(ii) gives $\tilde x=A\circ x+\mathsf d$ and $\tilde N=AN$ there, with $A\in O(3)$. By continuity this holds on the whole sphere. Since $\sup\left|\tilde N-N\right|<2$, the last assertion of Lemma~\ref{PIII-lem:C11-GC}(ii) gives $A\in SO(3)$.
\end{proof}

The choice of $\varepsilon_0$ in Step~1 shows that $\varepsilon_0$ can be taken proportional to $c$, since $c\le1$.

\begin{remark}[Parameters without a linear gap]\label{PIII-rem:U-loss-two}
Let $1<\eta=(p/q)^2<3$ with $p$ and $q$ coprime positive integers and $p-q$ odd, for instance $\eta=9/4$.

Lemma~\ref{PIII-lem:U-inverse} fails for this $\eta$. Indeed, by Proposition~\ref{A-thm:gap-class}(iii), along the modes $m=(2l+1)q$ the operator $H_m$ has an eigenvalue $E_m=-q/p+O\left(m^{-2}\right)$. Let $Q_m$ be a normalized eigenfunction, and put
\[
 B_m=\frac{Q_m'}m,\qquad F_{1,m}=0,\qquad F_{2,m}=-\frac{E_mQ_m}m .
\]
Then $Y_m=\left(Q_m,B_m\right)\in L^2$ solves \eqref{PIII-eq:U-polar}, with $\left\|Y_m\right\|_{L^2}\ge1$ and $\left\|F_m\right\|_{L^2}=\left|E_m\right|/m=O\left(m^{-1}\right)$. So no bound $\left\|Y_m\right\|\le C\left\|F_m\right\|$ uniform in $m$ can hold for general sources. The proof of this section treats the source $\widehat F$ of \eqref{PIII-eq:U-ref} only through its size, and so it does not extend to these parameters.
\end{remark}

\section{Limits of the method and questions}\label{A1-sec:open}

The argument of Section~\ref{PIII-sec:C2-uniqueness} gives local uniqueness only: whether every isometric immersion of class $C^2$ of the metric of a sphere of Theorem~\ref{A1-thm:C2} is congruent to that sphere is open. We record three further limits of the method, and then two questions.

The argument requires the principal curvature $k_2$ along the parallels to be positive and bounded away from zero, hypothesis \ref{PIII-H2}. The reason is structural: the reciprocal coordinate $y$ of Proposition~\ref{PIII-prop:C2-reciprocal}, whose derivative in $\theta$ is the normal curvature of $\tilde x$ along the parallels, is a change of variables only because this curvature is at least $\frac12\min k_2>0$. Since $k_2=z'/R$ up to sign, the condition says that the meridian is a graph over the axis. It excludes every surface of revolution with a parallel, other than a pole, along which the normal is parallel to the axis, for instance the corrugated surfaces of \cite{Sabitov1973}.

The only spectral information the argument uses is the uniform gap \eqref{PIII-eq:U-gap-a}, which enters only through Lemma~\ref{PIII-lem:U-inverse}, with the constant $C_0/c$. Hence the proof of Theorem~\ref{PIII-thm:C11-uniqueness} gives uniqueness for
\[
 \left\|S-S_0\right\|_{L^\infty}<\varepsilon_0=\frac c{C_x},
\]
where we may take $C_x\ge1$ depending only on bounds for $R'$, $R''$, $V$, $k_2$, $1/k_2$ and $A_0$. The smallness conditions that do not involve the gap (Proposition~\ref{PIII-prop:reduction}) are accounted for by $C_x$, because $c\le1$. For the spheres of Theorem~\ref{A1-thm:C2}, with $\sqrt\eta=p/q$, every constant $c$ in \eqref{PIII-eq:U-gap} is at most $2/q$ (Remark~\ref{A-rem:arith-test}), so this threshold satisfies $\varepsilon_0\le2/q$. This is a statement about the method. Whether the neighborhoods of uniqueness themselves shrink as $q\to\infty$ is open.

Finally, the argument uses that the shape operators are bounded and close in $L^\infty$. It says nothing about families of isometric immersions that are bounded in $C^{1,1}$ and continuous only in the $C^1$ topology, nor about immersions of class $C^{1,\alpha}$, $\alpha<1$. For small $\alpha$, the global $h$-principle \cite[Theorem~1.1, p.~36]{CaoSzekelyhidi} (see also \cite[Corollary~2]{CDS2012}), applied to the strictly short immersions $(1-\gamma)x$, $0<\gamma<1$, gives isometric immersions of $g$ of class $C^{1,\alpha}$ that are arbitrarily $C^0$-close to $x$ and not congruent to it. They are not known to be $C^{1,\alpha}$-close to $x$, and whether local uniqueness holds in $C^{1,\alpha}$ for some $\alpha<1$ is open.

The following questions arise from the spheres and from the criterion of this paper.

\begin{question}[Parameters without a linear gap]\label{A1-q:nogap}
Let $1<\eta<3$ be such that $0$ is not an eigenvalue of any $H_n(\eta)$, $n\ge1$, but the linear gap \eqref{PIII-eq:U-gap} fails. Do the conclusions of Theorem~\ref{A1-thm:C2} hold for the spheres $\Sigma_{\eta,\lambda,\delta}$?
\end{question}

Examples are $\Sigma_\eta$ with $\sqrt\eta=\left(1+\sqrt5\right)/2$, and $\Sigma_{9/4}$. By Proposition~\ref{A-prop:infinitesimal} these spheres are infinitesimally rigid. For $\Sigma_{9/4}$ the polar inverse of Lemma~\ref{PIII-lem:U-inverse} fails (Remark~\ref{PIII-rem:U-loss-two}). For irrational $\eta$, Lemma~\ref{A-lem:PT} and \eqref{A-eq:exact} show that the eigenvalues of $H_n(\eta)$ near $0$ are
\[
 2n\,t_{n,j}-\frac1{\sqrt\eta}+o(1),\qquad t_{n,j}=1+2j-n\left(\sqrt\eta-1\right).
\]
So the gap is bounded below, though not linear, exactly when $1/\sqrt\eta$ is not a limit of numbers $2n\,t_{n,j}$ along a sequence of modes with $n\to\infty$. The finitely many remaining modes have no zero eigenvalue, because no mode is resonant when $\eta$ is irrational. Parameters with a resonant mode, parameters $\eta=(p/q)^2$ with $p$ and $q$ coprime and $p-q$ odd, and parameters with irrational $\eta$ are each dense in $(1,3)$, so the criterion by itself yields no open interval of nonconvex parameters.

\begin{question}[Real-analytic flexible spheres]\label{A1-q:resonant}
Does there exist a real-analytic sphere in $\R^3$ that admits a nontrivial flex? In particular, let $0$ be an eigenvalue of $H_n(\eta)$ for some $n$, as for $\Sigma_2$ with $n=2$. Do the spheres $\Sigma_{\eta,\lambda,\delta}$ admit a nontrivial flex?
\end{question}

By Proposition~\ref{A-prop:infinitesimal} these spheres are real-analytic, nonconvex and not infinitesimally rigid, so they are natural candidates. A positive answer would give a real-analytic counterexample to Euler's rigidity problem. By Proposition~\ref{A-prop:pell} this question concerns every rational $\eta$ with $\sqrt\eta$ irrational.

Finally, the explicit spectrum is used only to verify the gap. For the spheres of Proposition~\ref{A-prop:gap-general}, the linear gap holds if and only if $\Theta/\pi=\mathsf A/\mathsf B$ with positive integers $\mathsf A$ and $\mathsf B$, where $\mathsf B$ is odd, and no mode is resonant. Corollary~\ref{A-cor:gap-general} then gives local uniqueness for profiles that are not explicitly solvable. Two points remain open. First, under the arithmetic condition only finitely many modes can be resonant, but their number is not explicit, so for a given profile outside the family $\Sigma_{\eta,\lambda,\delta}$ the absence of resonant modes has to be verified separately. Second, Proposition~\ref{A-prop:gap-general} does not cover potentials that are positive on several intervals, nor zeros of $a$ of higher order, and we do not know the form of the criterion in these cases.

\appendix

\section{The Gauss--Codazzi equations in class \texorpdfstring{$C^{1,1}$}{C1,1}}\label{PIII-sec:C11}

We record the Gauss and Codazzi equations and the congruence theorem in class $C^{1,1}$, in the form used in Section~\ref{PIII-sec:C2-uniqueness}. They are known: see Mardare \cite[Theorem~9, p.~1685]{Mardare2005} for the existence, and uniqueness up to rigid motions, of an immersion of class $W^{2,p}$, $p>2$, with prescribed fundamental forms satisfying these equations, Chen and Li \cite[Theorem~5.2, p.~1988, and Step~1 of its proof, p.~1990]{ChenLi2018} for the direction from an immersion to the equations, in any dimension and codimension, and Hartman and Wintner \cite[pp.~759--761]{HartmanWintner1950} for immersions of class $C^2$ of a metric of class $C^1$. In a local chart let $\Gamma^k_{ij}$ be the Christoffel symbols of $g$, and put
\[
 \mathcal R_g=g_{1l}\left(\partial_1\Gamma^l_{22}-\partial_2\Gamma^l_{21}+\Gamma^l_{1m}\Gamma^m_{22}-\Gamma^l_{2m}\Gamma^m_{21}\right),
\]
the component $\ip{R(\partial_1,\partial_2)\partial_2}{\partial_1}$ of its curvature tensor.

\begin{lemma}[Gauss--Codazzi and congruence in class $C^{1,1}$; cf.\ {\cite[Theorem~9, p.~1685, and steps~(i) and~(v) of its proof, pp.~1686--1687 and 1690--1691]{Mardare2005}}]\label{PIII-lem:C11-GC}
Let $g$ be a smooth metric on a surface and $\tilde x$ an isometric immersion of $g$ of class $C^{1,1}$, with unit normal $\tilde N$, second fundamental form $\widetilde{\II}_{ij}=\ip{\partial_i\partial_j\tilde x}{\tilde N}\in L^\infty$ and shape operator $\tilde S=g^{-1}\widetilde{\II}$.
\begin{enumerate}[label=\textup{(\roman*)}]
\item In every chart, the Codazzi equation
\[
 \partial_i\widetilde{\II}_{jk}-\partial_j\widetilde{\II}_{ik}=\Gamma^l_{ik}\widetilde{\II}_{jl}-\Gamma^l_{jk}\widetilde{\II}_{il}
\]
holds in the sense of distributions, and the Gauss equation
\[
 \det\widetilde{\II}_{ij}=\mathcal R_g
\]
holds almost everywhere. In particular, $\det\tilde S=K$ almost everywhere.
\item Let $x$ be a second isometric immersion of $g$ of class $C^{1,1}$, with unit normal $N$ and second fundamental form $\II$, on a connected surface, and assume that $\widetilde{\II}=\II$ almost everywhere. Then
\[
 \tilde x=A\circ x+\mathsf d\qquad\text{and}\qquad\tilde N=AN
\]
for some $A\in O(3)$ and $\mathsf d\in\R^3$. If the normals are compatible with the same orientation, or if the surface is closed and $\sup\left|\tilde N-N\right|<2$, then $A\in SO(3)$.
\end{enumerate}
\end{lemma}

\begin{proof}
In a chart, the frame $E=\left(\partial_1\tilde x,\partial_2\tilde x,\tilde N\right)$ is Lipschitz and invertible, with Lipschitz inverse. Products of Lipschitz functions can be differentiated almost everywhere by the Leibniz rule. Differentiating $g_{ij}=\ip{\partial_i\tilde x}{\partial_j\tilde x}$, $\ip{\tilde N}{\tilde N}=1$ and $\ip{\tilde N}{\partial_j\tilde x}=0$ therefore gives the Gauss--Weingarten formulas
\[
 \partial_iE=E\Gamma_i\qquad\text{almost everywhere},
\]
where the matrix $\Gamma_i\in L^\infty$ is built from the Christoffel symbols of $g$, which are smooth, and from $\widetilde{\II}$, which is bounded \cite[Eq.~(26), p.~1686]{Mardare2005}.

(i) Since $\partial_j\partial_iE=\partial_i\partial_jE$ in distributions, and the product of a Lipschitz function with the distributional derivative of a bounded function obeys the Leibniz rule, the Gauss--Weingarten formulas give
\[
 \partial_j\Gamma_i-\partial_i\Gamma_j+\left[\Gamma_j,\Gamma_i\right]=0
\]
in distributions. The entries of this identity are the Codazzi equations and the Gauss equation \cite[step~(i), pp.~1686--1687]{Mardare2005}. The Gauss equation contains derivatives only of the Christoffel symbols of $g$, and products of entries of $\widetilde{\II}$. It is therefore an identity between bounded functions, and it holds almost everywhere.

(ii) The frames $E$ and $E_0$ of $\tilde x$ and $x$ in a chart satisfy $\partial_iE=E\Gamma_i$ and $\partial_iE_0=E_0\Gamma_i$ almost everywhere with the same $\Gamma_i$, so the Lipschitz function $EE_0^{-1}$ is constant on the chart \cite[step~(v), pp.~1690--1691]{Mardare2005}. It maps $\partial_ix$ to $\partial_i\tilde x$ and $N$ to $\tilde N$, so it does not depend on the chart, and it is a constant matrix $A$ on the connected surface. Both frames are adapted to the same metric, so $A\in O(3)$. Then $\tilde N=AN$ and $\partial_i\left(\tilde x-Ax\right)=0$, so that $\tilde x=A\circ x+\mathsf d$.

If the normals induce the same orientation, then $\det A=\det E/\det E_0>0$. Now let the surface be closed and suppose that $\det A=-1$. Then $-A\in SO(3)$ fixes a unit vector $v$, so $Av=-v$. The function $\ip xv$ has a maximum on the closed surface, and at such a point $N=\pm v$. There $\tilde N=AN=-N$, and $\left|\tilde N-N\right|=2$. So $\sup\left|\tilde N-N\right|<2$ implies $\det A=1$.
\end{proof}

\section*{Funding}
Hil\'ario Alencar is partially supported by CNPq, Brazil (grant 303118/2022-9) and by CAPES, Brazil (Finance Code 001). Greg\'orio Silva Neto is partially supported by CNPq, Brazil (grant 306189/2023-2) and by CAPES, Brazil (Finance Code 001). 

\section*{Data availability}
No data sets were generated or analyzed in this work, and no step of any proof relies on numerical computation.

\section*{Conflict of interest}
The authors declare that they have no conflict of interest.

\section*{AI disclosure}
Generative AI tools were used for language editing, for the reorganization of the manuscript, for critical reading of drafts, and for the preparation of the figures under the authors' guidance. The authors take full responsibility for the content of this article, including all statements and proofs.


\begin{thebibliography}{99}
\bibitem{Alexandrov1938} A.~D.~Alexandrov, \emph{On a class of closed surfaces}, Mat. Sb. \textbf{4(46)} (1938), 69--77 (Russian).
\bibitem{AlmgrenRivin1998} F.~J.~Almgren~Jr. and I.~Rivin, \emph{The mean curvature integral is invariant under bending}, in: The Epstein Birthday Schrift, Geom. Topol. Monogr. \textbf{1}, Geom. Topol. Publ., Coventry, 1998, 1--21.
\bibitem{Anderson2024} M.~T.~Anderson, \emph{The Bartnik quasi-local mass conjectures}, Beijing J. Pure Appl. Math. \textbf{1} (2024), 405--454.
\bibitem{BGQR2026} H.~Banks, M.~Ghomi, H.~Qiu and M.~Raffaelli, \emph{A counterexample to Nirenberg's conjecture on closed asymptotic curves}, preprint, 2026, \href{https://arxiv.org/abs/2610.13848v2}{arXiv:2610.13848v2}.
\bibitem{Blaschke1912} W.~Blaschke, \emph{Ein Beweis f\"ur die Unverbiegbarkeit geschlossener konvexer Fl\"achen}, Nachr. Ges. Wiss. G\"ottingen, Math.-Phys. Kl. (1912), 607--610.
\bibitem{Bleecker1997} D.~Bleecker, \emph{Isometric deformations of compact hypersurfaces}, Geom. Dedicata \textbf{64} (1997), 193--227.
\bibitem{Borisov2004} Yu.~F.~Borisov, \emph{Irregular $C^{1,\beta}$-surfaces with an analytic metric}, Sibirsk. Mat. Zh. \textbf{45} (2004), no.~1, 25--61 (Russian); English transl.: Siberian Math. J. \textbf{45} (2004), 19--52.
\bibitem{BourginDuffin1939} D.~G.~Bourgin and R.~Duffin, \emph{The Dirichlet problem for the vibrating string equation}, Bull. Amer. Math. Soc. \textbf{45} (1939), no.~12, 851--858. \href{https://doi.org/10.1090/S0002-9904-1939-07103-6}{doi:10.1090/S0002-9904-1939-07103-6}.
\bibitem{CaoSzekelyhidi} W.~Cao and L.~Sz\'ekelyhidi~Jr., \emph{Global Nash--Kuiper theorem for compact manifolds}, J. Differential Geom. \textbf{122} (2022), no.~1, 35--68. \href{https://doi.org/10.4310/jdg/1668186787}{doi:10.4310/jdg/1668186787}.
\bibitem{ChenLi2018} G.-Q.~G.~Chen and S.~Li, \emph{Global weak rigidity of the Gauss--Codazzi--Ricci equations and isometric immersions of Riemannian manifolds with lower regularity}, J. Geom. Anal. \textbf{28} (2018), 1957--2007. \href{https://doi.org/10.1007/s12220-017-9893-1}{doi:10.1007/s12220-017-9893-1}.
\bibitem{ChenSlemrodWang2011} G.-Q.~Chen, M.~Slemrod and D.~Wang, \emph{A fluid dynamic formulation of the isometric embedding problem in differential geometry}, Quart. Appl. Math. \textbf{68} (2010), no.~1, 73--80. \href{https://doi.org/10.1090/S0033-569X-09-01142-1}{doi:10.1090/S0033-569X-09-01142-1}.
\bibitem{CohnVossen1927} S.~Cohn-Vossen, \emph{Zwei S\"atze \"uber die Starrheit der Eifl\"achen}, Nachr. Ges. Wiss. G\"ottingen, Math.-Phys. Kl. (1927), 125--134.
\bibitem{CohnVossen} S.~Cohn-Vossen, \emph{Unstarre geschlossene Fl\"achen}, Math. Ann. \textbf{102} (1930), 10--29.
\bibitem{Connelly} R.~Connelly, \emph{A counterexample to the rigidity conjecture for polyhedra}, Inst. Hautes \'Etudes Sci. Publ. Math. \textbf{47} (1977), 333--338. \href{https://doi.org/10.1007/BF02684342}{doi:10.1007/BF02684342}.
\bibitem{ConnellySabitovWalz1997} R.~Connelly, I.~Sabitov and A.~Walz, \emph{The bellows conjecture}, Beitr\"age Algebra Geom. \textbf{38} (1997), no.~1, 1--10.
\bibitem{CDS2012} S.~Conti, C.~De~Lellis and L.~Sz\'ekelyhidi~Jr., \emph{$h$-principle and rigidity for $C^{1,\alpha}$ isometric embeddings}, in: Nonlinear Partial Differential Equations, Abel Symp. \textbf{7}, Springer, Heidelberg, 2012, 83--116. \href{https://doi.org/10.1007/978-3-642-25361-4_5}{doi:10.1007/978-3-642-25361-4\_5}.
\bibitem{CDSErrata} S.~Conti, C.~De~Lellis and L.~Sz\'ekelyhidi~Jr., \emph{Errata on ``$h$-principle and rigidity for $C^{1,\alpha}$ isometric embeddings''}, available at \url{https://www.math.ias.edu/delellis/sites/math.ias.edu.delellis/files/Errata-iso.pdf}.
\bibitem{Efimov1948} N.~V.~Efimov, \emph{Qualitative questions of the theory of deformations of surfaces}, Uspekhi Mat. Nauk \textbf{3} (1948), no.~2(24), 47--158 (Russian).
\bibitem{Euler} L.~Euler, \emph{Opera postuma mathematica et physica}, Tomus~I, P.~H.~Fuss and N.~Fuss (eds.), Petropoli, 1862; Geometria, \S97, pp.~494--496.
\bibitem{Flugge} S.~Fl\"ugge, \emph{Practical Quantum Mechanics}, Grundlehren Math. Wiss. \textbf{177}--\textbf{178}, Springer-Verlag, Berlin, 1971; reprinted in Classics in Mathematics, Springer, Berlin, 1999.
\bibitem{Ghomi} M.~Ghomi, \emph{Open problems in geometry of curves and surfaces}, preprint, Georgia Institute of Technology, 2019 (last revised September 2, 2019), available at \url{https://ghomi.math.gatech.edu/Papers/op.pdf}.
\bibitem{GQRZ2026} M.~Ghomi, H.~Qiu, M.~Raffaelli and Y.~Zhang, \emph{Nonrigidity of smooth tight surfaces}, preprint, 2026, \href{https://arxiv.org/abs/2611.17269}{arXiv:2611.17269v1}.
\bibitem{Gluck1975} H.~Gluck, \emph{Almost all simply connected closed surfaces are rigid}, in: Geometric Topology (L.~C.~Glaser and T.~B.~Rushing, eds.), Lecture Notes in Math. \textbf{438}, Springer, Berlin, 1975, 225--239. \href{https://doi.org/10.1007/BFb0066118}{doi:10.1007/BFb0066118}.
\bibitem{Hamilton1982} R.~S.~Hamilton, \emph{The inverse function theorem of Nash and Moser}, Bull. Amer. Math. Soc. (N.S.) \textbf{7} (1982), no.~1, 65--222.
\bibitem{HanHong2006} Q.~Han and J.-X.~Hong, \emph{Isometric Embedding of Riemannian Manifolds in Euclidean Spaces}, Math. Surveys Monogr. \textbf{130}, Amer. Math. Soc., Providence, RI, 2006. \href{https://doi.org/10.1090/surv/130}{doi:10.1090/surv/130}.
\bibitem{HanKhuri2011} Q.~Han and M.~Khuri, \emph{Rigidity in the class of orientable compact surfaces of minimal total absolute curvature}, Differential Geom. Appl. \textbf{29} (2011), no.~4, 463--472. \href{https://doi.org/10.1016/j.difgeo.2011.04.035}{doi:10.1016/j.difgeo.2011.04.035}.
\bibitem{HardyWright} G.~H.~Hardy and E.~M.~Wright, \emph{An Introduction to the Theory of Numbers}, 4th ed., Clarendon Press, Oxford, 1960.
\bibitem{HartmanWintner1950} P.~Hartman and A.~Wintner, \emph{On the fundamental equations of differential geometry}, Amer. J. Math. \textbf{72} (1950), no.~4, 757--774. \href{https://doi.org/10.2307/2372293}{doi:10.2307/2372293}.
\bibitem{HelfferRobert1984} B.~Helffer and D.~Robert, \emph{Puits de potentiel g\'en\'eralis\'es et asymptotique semi-classique}, Ann. Inst. H. Poincar\'e Phys. Th\'eor. \textbf{41} (1984), no.~3, 291--331.
\bibitem{Herglotz1943} G.~Herglotz, \emph{\"Uber die Starrheit der Eifl\"achen}, Abh. Math. Sem. Hansischen Univ. \textbf{15} (1943), 127--129.
\bibitem{Hu2026} B.~Hu, \emph{Smooth isometric bending of a closed sphere}, preprint, Hexagon, version~1 (2026), \href{https://hexagonmath.org/2611.00534v1}{hexagon:2611.00534v1}.
\bibitem{IKS1995} I.~Ivanova-Karatopraklieva and I.~Kh.~Sabitov, \emph{Bending of surfaces. Part~II}, J. Math. Sci. \textbf{74} (1995), no.~3, 997--1043. \href{https://doi.org/10.1007/BF02362831}{doi:10.1007/BF02362831}.
\bibitem{John1941} F.~John, \emph{The Dirichlet problem for a hyperbolic equation}, Amer. J. Math. \textbf{63} (1941), no.~1, 141--154. \href{https://doi.org/10.2307/2371285}{doi:10.2307/2371285}.
\bibitem{Kuiper} N.~H.~Kuiper, \emph{On $C^1$-isometric imbeddings. I}, Nederl. Akad. Wetensch. Proc. Ser. A \textbf{58} = Indag. Math. \textbf{17} (1955), 545--556; \emph{II}, ibid., 683--689.
\bibitem{LandauLifshitz} L.~D.~Landau and E.~M.~Lifshitz, \emph{Quantum Mechanics: Non-Relativistic Theory}, Course of Theoretical Physics \textbf{3}, 3rd ed., Pergamon Press, Oxford, 1977.
\bibitem{Liebmann1900} H.~Liebmann, \emph{Ueber die Verbiegung der geschlossenen Fl\"achen positiver Kr\"ummung}, Math. Ann. \textbf{53} (1900), 81--112.
\bibitem{Liebmann1901} H.~Liebmann, \emph{Neuer Beweis des Satzes, dass eine geschlossene convexe Fl\"ache sich nicht verbiegen l\"asst}, Math. Ann. \textbf{54} (1901), 505--517.
\bibitem{Mardare2005} S.~Mardare, \emph{On Pfaff systems with $L^p$ coefficients and their applications in differential geometry}, J. Math. Pures Appl. (9) \textbf{84} (2005), 1659--1692. \href{https://doi.org/10.1016/j.matpur.2005.08.002}{doi:10.1016/j.matpur.2005.08.002}.
\bibitem{Maxwell} J.~C.~Maxwell, \emph{On the transformation of surfaces by bending}, Trans. Cambridge Philos. Soc. \textbf{9} (1856), Part~IV, 445--470.
\bibitem{MinagawaRado1953} T.~Minagawa and T.~Rad\'o, \emph{On the infinitesimal rigidity of surfaces of revolution}, Math. Z. \textbf{59} (1953), no.~2, 151--163.
\bibitem{Nash} J.~Nash, \emph{$C^1$ isometric imbeddings}, Ann. of Math. (2) \textbf{60} (1954), no.~3, 383--396. \href{https://doi.org/10.2307/1969840}{doi:10.2307/1969840}.
\bibitem{Nirenberg1963} L.~Nirenberg, \emph{Rigidity of a class of closed surfaces}, in: Nonlinear Problems (Proc. Sympos., Madison, Wis., 1962), Univ. of Wisconsin Press, Madison, 1963, 177--193.
\bibitem{Olver1974} F.~W.~J.~Olver, \emph{Asymptotics and Special Functions}, Academic Press, New York, 1974; reprinted by A~K~Peters, Natick, MA, 1997.
\bibitem{Pogorelov1951} A.~V.~Pogorelov, \emph{Unique determination of general convex surfaces}, Dokl. Akad. Nauk SSSR \textbf{79} (1951), no.~5, 739--742 (Russian).
\bibitem{Pogorelov} A.~V.~Pogorelov, \emph{Extrinsic Geometry of Convex Surfaces}, Transl. Math. Monogr. \textbf{35}, Amer. Math. Soc., Providence, RI, 1973. \href{https://doi.org/10.1090/mmono/035}{doi:10.1090/mmono/035}.
\bibitem{PoschlTeller} G.~P\"oschl and E.~Teller, \emph{Bemerkungen zur Quantenmechanik des anharmonischen Oszillators}, Z. Physik \textbf{83} (1933), 143--151. \href{https://doi.org/10.1007/BF01331132}{doi:10.1007/BF01331132}.
\bibitem{Poznyak1957} E.~G.~Poznyak, \emph{An example of a closed surface with a singular point, possessing a countable fundamental system of infinitesimal bendings}, Uspekhi Mat. Nauk \textbf{12} (1957), no.~3, 363--367 (Russian).
\bibitem{Poznyak1959} E.~G.~Poznyak, \emph{Relation between first- and second-order nonrigidities for surfaces of revolution}, Uspekhi Mat. Nauk \textbf{14} (1959), no.~6, 179--184 (Russian).
\bibitem{Rembs1952} E.~Rembs, \emph{Zur Verbiegung von Fl\"achen im Gro{\ss}en}, Math. Z. \textbf{56} (1952), no.~3, 271--279.
\bibitem{Reshetnyak1962} Yu.~G.~Reshetnyak, \emph{On nonrigid surfaces of revolution}, Sibirsk. Mat. Zh. \textbf{3} (1962), no.~4, 591--604 (Russian).
\bibitem{RodriguezRosenberg2000} L.~Rodr\'iguez and H.~Rosenberg, \emph{Rigidity of certain polyhedra in $\mathbb R^3$}, Comment. Math. Helv. \textbf{75} (2000), no.~3, 478--503. \href{https://doi.org/10.1007/s000140050137}{doi:10.1007/s000140050137}.
\bibitem{SaEarpToubiana2002} R.~Sa~Earp and E.~Toubiana, \emph{Discrete and nondiscrete isometric deformations of surfaces in $\mathbb R^3$}, Sibirsk. Mat. Zh. \textbf{43} (2002), no.~4, 887--893 (Russian); English transl.: Siberian Math. J. \textbf{43} (2002), no.~4, 714--718. \href{https://doi.org/10.1023/A:1016384521524}{doi:10.1023/A:1016384521524}.
\bibitem{Sabitov1973} I.~Kh.~Sabitov, \emph{The rigidity of ``corrugated'' surfaces of revolution}, Mat. Zametki \textbf{14} (1973), no.~4, 517--522 (Russian); English transl.: Math. Notes \textbf{14} (1973), 854--857.
\bibitem{Sabitov1992} I.~Kh.~Sabitov, \emph{Local theory of bendings of surfaces}, in: Geometry III, Encyclopaedia Math. Sci. \textbf{48}, Springer, Berlin, 1992, 179--250. \href{https://doi.org/10.1007/978-3-662-02751-6_3}{doi:10.1007/978-3-662-02751-6\_3}.
\bibitem{Sabitov2013} I.~Kh.~Sabitov, \emph{Infinitesimal and global rigidity and inflexibility of surfaces of revolution with flattening at the poles}, Sb. Math. \textbf{204} (2013), no.~10, 1516--1547. \href{https://doi.org/10.1070/SM2013v204n10ABEH004347}{doi:10.1070/SM2013v204n10ABEH004347}.
\bibitem{Sabitov2014} I.~Kh.~Sabitov, \emph{Second-order infinitesimal bendings of surfaces of revolution with flattening at the poles}, Sb. Math. \textbf{205} (2014), no.~12, 1787--1814. \href{https://doi.org/10.1070/SM2014v205n12ABEH004440}{doi:10.1070/SM2014v205n12ABEH004440}.
\bibitem{Sabitov2023} I.~Kh.~Sabitov, \emph{Infinitesimal sliding bendings of compact surfaces and Euler's conjecture}, Siberian Math. J. \textbf{64} (2023), no.~5, 1213--1228. \href{https://doi.org/10.1134/S0037446623050130}{doi:10.1134/S0037446623050130}.
\bibitem{Sabitov2024} I.~Kh.~Sabitov, \emph{On a Berger problem}, Math. Notes \textbf{116} (2024), no.~4, 745--749. \href{https://doi.org/10.1134/S0001434624090311}{doi:10.1134/S0001434624090311}.
\bibitem{Stoker1968} J.~J.~Stoker, \emph{Geometrical problems concerning polyhedra in the large}, Comm. Pure Appl. Math. \textbf{21} (1968), no.~2, 119--168. \href{https://doi.org/10.1002/cpa.3160210203}{doi:10.1002/cpa.3160210203}.
\bibitem{Trotsenko1980} D.~A.~Trotsenko, \emph{Nonrigid analytic surfaces of revolution}, Sibirsk. Mat. Zh. \textbf{21} (1980), no.~5, 100--108 (Russian); English transl.: Siberian Math. J. \textbf{21} (1980), no.~5, 718--724. \href{https://doi.org/10.1007/BF00973888}{doi:10.1007/BF00973888}.
\bibitem{Yafaev2011} D.~R.~Yafaev, \emph{The semiclassical limit of eigenfunctions of the Schr\"odinger equation and the Bohr--Sommerfeld quantization condition, revisited}, St. Petersburg Math. J. \textbf{22} (2011), no.~6, 1051--1067; also in Algebra i Analiz \textbf{22} (2010), no.~6, 270--291. \href{https://doi.org/10.1090/S1061-0022-2011-01183-5}{doi:10.1090/S1061-0022-2011-01183-5}.
\bibitem{Yau1982} S.-T.~Yau, \emph{Problem section}, in: Seminar on Differential Geometry (S.-T.~Yau, ed.), Ann. of Math. Stud. \textbf{102}, Princeton Univ. Press, Princeton, NJ, 1982, 669--706. \href{https://doi.org/10.1515/9781400881918-035}{doi:10.1515/9781400881918-035}.
\end{thebibliography}
\end{document}